\documentclass[a4paper, 10pt, twoside, notitlepage]{amsart}
\usepackage[utf8]{inputenc}
\usepackage{amscd}
\usepackage{epsfig}
\usepackage{amsmath,amsthm,amssymb}
\usepackage{mathtools}
\usepackage{graphicx}
\usepackage{subfigure}
\usepackage{mathrsfs}
\usepackage{epstopdf}
\usepackage{xcolor}
\usepackage{booktabs}
\usepackage{ifpdf}
\usepackage{cite}
\usepackage{dsfont}
\definecolor{myblue}{rgb}{0.2,0,0.9}
\definecolor{blue-violet}{rgb}{0.54, 0.17, 0.89}
\usepackage[shortlabels]{enumitem}
\setlist[enumerate]{label={\upshape(\roman*)}}
\usepackage{algorithm,algorithmic}

\let\oldthebibliography\thebibliography
\renewcommand{\thebibliography}[1]{%
	\oldthebibliography{DRBMdB24}%
}

\usepackage{pgfplots}
\usepgfplotslibrary{groupplots}
\pgfplotsset{compat=1.12}

\usepackage{tikz}
\usepackage{tikz-cd}
\usetikzlibrary{arrows,intersections}
\usepackage{boldline}
\usepackage{multirow}

\usepackage{varioref}
\usepackage{xr-hyper}
\usepackage{hyperref}
\hypersetup{
colorlinks,linkcolor=blue,citecolor=blue,filecolor=red,urlcolor=blue}

\DeclareFontFamily{U}{mathx}{}
\DeclareFontShape{U}{mathx}{m}{n}{<-> mathx10}{}
\DeclareSymbolFont{mathx}{U}{mathx}{m}{n}
\DeclareMathAccent{\widehat}{0}{mathx}{"70}
\DeclareMathAccent{\widecheck}{0}{mathx}{"71}

\usepackage{etoolbox}
\makeatletter
\patchcmd{\thebibliography}
{\settowidth\labelwidth{\@biblabel{#1}}}
{\settowidth\labelwidth{\@biblabel{ABCD14}}}
{}{}
\makeatother

\def\R{\mathbb{R}}

\def\ud{\mathrm{d}}
\definecolor{myblue}{rgb}{0.2,0,0.9}
\definecolor{blue_violet}{rgb}{0.54, 0.17, 0.89}
\definecolor{darkgreen}{rgb}{0,0.35,0}

\allowdisplaybreaks

\makeatletter
\DeclareRobustCommand*\cal{\@fontswitch\relax\mathcal}
\makeatother

\makeatletter
\newcommand{\labeltext}[3][]{%
\@bsphack%
\csname phantomsection\endcsname
\def\tst{#1}%
\def\labelmarkup{\emph}
\def\refmarkup{}%
\ifx\tst\empty\def\@currentlabel{\refmarkup{#2}}{\label{#3}}%
\else\def\@currentlabel{\refmarkup{#1}}{\label{#3}}\fi%
\@esphack%
\labelmarkup{#2}
}
\makeatother

\numberwithin{equation}{section}

\newtheorem{theorem}{Theorem}[section]

\newtheorem{definition}[theorem]{Definition}
\newtheorem{corollary}[theorem]{Corollary}

\newtheorem{proposition}[theorem]{Proposition}

\newtheorem{remark}[theorem]{Remark}
\newtheorem{assumption}[theorem]{Assumption}

\DeclareMathOperator*{\argmin}{arg\,min}

\DeclareMathOperator{\BUC}{BUC}

\DeclareMathOperator{\prox}{prox}

\usepackage{xparse}
\makeatletter
\RenewDocumentCommand{\title}{om}{%
\IfNoValueTF{#1}
{\gdef\shorttitle{}}
{\gdef\shorttitle{#1}}%
\gdef\@title{#2}%
}
\makeatother

\mathtoolsset{showonlyrefs}
\makeatletter
\def\@tocline#1#2#3#4#5#6#7{\relax
\ifnum #1>\c@tocdepth 
\else
\par \addpenalty\@secpenalty\addvspace{#2}%
\begingroup \hyphenpenalty\@M
\@ifempty{#4}{%
	\@tempdima\csname r@tocindent\number#1\endcsname\relax
}{%
	\@tempdima#4\relax
}%
\parindent\z@ \leftskip#3\relax \advance\leftskip\@tempdima\relax
\rightskip\@pnumwidth plus4em \parfillskip-\@pnumwidth
#5\leavevmode\hskip-\@tempdima
\ifcase #1
\or\or \hskip 2em \or \hskip 2em \else \hskip 3em \fi%
#6\nobreak\relax
\hfill\hbox to\@pnumwidth{\@tocpagenum{#7}}\par
\nobreak
\endgroup
\fi}
\makeatother

\title[Error analysis of PINNs for HJB equations]{Error analysis of PINNs for HJB equations via forward-backward splitting}

\author[S.\ Cipriani]{Samuele Cipriani}
\address{Department of Mathematics, ETH Zurich, Switzerland}
\email{scipriani@student.ethz.ch}

\author[P.\ Schmocker]{Philipp Schmocker}
\address{Department of Mathematics, ETH Zurich, Switzerland}
\email{philipp.schmocker@math.ethz.ch}

\thanks{\textit{MSC2020 Subject Classification:} primary 49L12, 65M12, 65M15; secondary 68T07, 93E20}

\date{\today}

\begin{document}

\begin{abstract}
	We combine physics-informed neural networks (PINNs) with for-ward-backward (FB) splitting to solve Hamilton--Jacobi--Bellman (HJB) equations in stochastic optimal control. We establish consistency using universal approximation in weighted Sobolev spaces and derive quantitative rates assuming spectral Barron regularity. Under suitable ellipticity and regularity conditions, we obtain $L^2$-stability estimates bounding the approximation error by the PDE residual, terminal mismatch, and Hamiltonian minimization error. We extend consistency and stability to viscosity solutions via suitable recovery sequences. By analyzing stochastic gradient descent with inexact Hamiltonian minimization, we derive a total error bound accounting for network approximation, optimization, gradient bias, and generalization. Numerical experiments illustrate the accuracy of the method on three stochastic control problems.
\end{abstract}

\vspace{-1.em}
\maketitle

\vspace{-2.0em}
\begin{small}
	\hypersetup{linkcolor=black}
	\tableofcontents
\end{small}
\vspace{-2.2em}

\section{Introduction}

Hamilton--Jacobi--Bellman (HJB) equations play a central role in stochastic optimal control. The dynamic programming principle characterizes the value function of a controlled diffusion as a classical or viscosity solution of a non-linear partial differential equation (PDE), see, e.g., \cite{fleming06,pham09,touzi13}. Classical numerical methods, including finite differences, finite elements, semi-Lagrangian schemes and policy iteration, typically suffer from the curse of dimensionality. This has motivated neural-network methods such as the deep Galerkin method~\cite{sirignano18}, the deep Ritz method~\cite{e18}, physics-informed neural networks (PINNs)~\cite{raissi19}, and deep backward dynamic programming~\cite{hure20}. For neural approaches specifically targeting HJB equations and stochastic optimal control, see~\cite{nakamura20,grohs21,nusken21,zhou21,cohen25,kim25,blessing26,wang26}.

In this paper, we use PINNs to approximate solutions of HJB equations by minimizing the PDE residual and terminal error over a neural-network class. This strong-form formulation can be viewed as a non-linear residual-minimization or collocation method in which classical trial spaces are replaced by neural networks. Its precursors include least-squares discretizations and neural-network collocation methods~\cite{bochev09,dissanayake94,lagaris98}, while variational PINNs connect neural trial spaces with Galerkin and Petrov--Galerkin formulations~\cite{kharazmi21}. The mesh-free formulation and direct residual sampling make PINNs particularly attractive for high-dimensional equations and unbounded state spaces.

The mathematical analysis of PINNs encompasses approximation and consistency~\cite{shin20,derycklanthaler21,deryck22generic,doumeche25}, stability and generalization~\cite{deryck22kolmogorov,mishra23,siegel23,gazoulis25}, and abstract error frameworks based on continuity and stability or coercivity of the PDE~\cite{zeinhofer25}. For HJB equations, recent results include residual-based error bounds~\cite{liu26} and convergence on unbounded domains~\cite{nakano26}, with an additional source of error from optimization. PINN losses may exhibit imbalanced gradients and poor conditioning inherited from the differential operator~\cite{wang21gradient,wang22,deryck24precond,rathore24}, while convergence of training dynamics has been established in suitable overparameterized regimes~\cite{gao23,jiang26}. Moreover, approximation power and small sampled residuals alone need not ensure convergence to the relevant PDE solution. Stability, sampling and, for non-smooth Hamilton--Jacobi equations, selection of the viscosity solution are essential~\cite{jimenez26,ling26}. We refer to~\cite{deryckmishra24} for a comprehensive review.

For HJB equations, an additional difficulty arises because residual evaluation involves pointwise minimization over the control variable. When the minimizing control is unavailable explicitly, this minimization must itself be approximated at each collocation point and training step. One approach is to approximate the feedback by an additional neural network, as in actor-critic and neural policy-iteration methods~\cite{zhou21,cai25,cohen25,kim25,dupret26}. We instead combine PINNs with forward-backward (FB) splitting and approximate the Hamiltonian minimization directly at the collocation points. The resulting proximal formulation naturally accommodates inner objectives consisting of a smooth convex part and a possibly non-smooth term encoding control constraints or sparsity penalties.

Our first contribution concerns consistency of PINN approximations on $[0,T]\times\R^d$. We establish continuity of the HJB residual and terminal trace in a weighted Sobolev space and combine these estimates with universal approximation results. We quantify the residual error induced by FB splitting and identify conditions under which the residual, terminal and Hamiltonian minimization errors vanish. For HJB equations with control-affine drift, quadratic control costs and constant non-degenerate diffusion, we establish short-horizon regularity in anisotropic spectral Barron spaces and derive approximation rates of order $\mathcal{O}(N^{-1/2})$ for shallow cosine and hyperbolic tangent networks with $N$ neurons. These rates accommodate quadratic growth of the Hamiltonian in the gradient and imply PINN loss decay of order $\mathcal{O}(N^{-1})$. We extend consistency from classical to viscosity solutions through recovery sequences of regular functions with vanishing residual and terminal errors and derive quantitative estimates under recovery and approximation rates.

Our second contribution is an $L^2$-stability theory for HJB equations. Under suitable ellipticity and regularity assumptions, we bound the solution error by the HJB residual, terminal mismatch and Hamiltonian minimization error, providing an a posteriori estimate that converts small continuous PINN losses into small solution errors. The weighted formulation accommodates unbounded state spaces and is naturally compatible with probability distributions used for collocation sampling. We identify settings in which the required Hamiltonian linearization satisfies the stability assumptions, including control-independent diffusion and a class of equations with control-dependent diffusion. The recovery-sequence formulation extends stability to viscosity solutions. For control-independent diffusion, we construct suitable recovery sequences by regularization and mollification.

Our third contribution concerns stochastic gradient descent (SGD) with inexact Hamiltonian minimization. Using FB iterates, we construct an inexact envelope gradient without differentiating through the inner optimization. We quantify the Hamiltonian value and envelope gradient errors, and derive an explicit bound for the resulting stochastic gradient bias. For uniformly strongly convex quadratic inner objectives with suitable uniform bounds, these errors decay geometrically with the number of FB iterations. Under a Polyak--\L{}ojasiewicz condition and suitable smoothness and variance assumptions, we establish convergence estimates for biased SGD applied to the empirical PINN loss. Combining these estimates with PDE stability and statistical generalization yields a total approximation error bound separating neural-network approximation, SGD optimization, mini-batch variance, FB-induced gradient bias and generalization. In particular, the inner Hamiltonian solver contributes a separate additive error. Finally, numerical experiments for HJB equations with drift control, control-dependent diffusion and uncertain volatility illustrate the accuracy of the proposed approach across different dimensions.

\subsection{Outline}

In Section~\ref{sec:ex_uniq}, we recall existence and uniqueness results for classical and viscosity solutions of HJB equations. In Section~\ref{sec:cons}, we establish PINN consistency and derive quantitative approximation rates under Barron regularity assumptions. In Section~\ref{sec:stab}, we establish $L^2$-stability estimates for classical and viscosity solutions. In Section~\ref{sec:SGD}, we analyze biased SGD with approximate Hamiltonian minimization via forward-backward splitting and derive a total approximation error bound. In Section~\ref{sec:numerical_experiments}, we illustrate the proposed approach on stochastic control benchmarks. Finally, Appendices~\ref{app:pinn_barron_rate}--\ref{app:numerical_setup} contain auxiliary results.

\subsection{Notation}
\label{subsec:notation}

As usual, $\mathbb{N} := \lbrace 1,2,\ldots \rbrace$ and $\mathbb{N}_0 := \mathbb{N} \cup \lbrace 0 \rbrace$ denote the sets of natural numbers. Throughout, $T > 0$ denotes the time horizon, $d \in \mathbb{N}$ the state dimension, $m,n \in \mathbb{N}$ the control and Brownian dimensions, respectively, and $Q_T := (0,T) \times \mathbb{R}^d$ the space-time domain. For $\Sigma,\Xi \in \mathbb{R}^{d \times d}$, we write $\Sigma:\Xi := \operatorname{tr}(\Sigma^\top \Xi)$ for the Frobenius inner product, $\vert \Sigma \vert_F := (\Sigma:\Sigma)^{1/2}$ for the Frobenius norm, and $I_d$ for the identity matrix. Moreover, $\mathbb{S}^d$ denotes the space of symmetric $d \times d$ matrices, equipped with the order $\Sigma \leq \Xi :\Leftrightarrow \Xi-\Sigma \in \mathbb{S}^d_+$, while $\mathbb{S}^d_+$ (resp., $\mathbb{S}^d_{++}$) represents the cone of non-negative (resp., positive) definite matrices. In addition, we use $\vert \cdot \vert$ for the Euclidean norm, while $\Vert \cdot \Vert_\infty$ denotes the (essential) supremum norm.

For a sufficiently regular function $v$, we write $\partial_t v$ for its time derivative and $D_x^j v$ for its $j$-th spatial derivative, with $D_x v$ denoting the column gradient and $D_x^2 v$ the Hessian, where the derivatives are understood in the weak sense whenever necessary. For a matrix-valued function $\Sigma$, we write $\operatorname{div}_x \Sigma := \big( \sum_{j=1}^d \partial_{x_j} \Sigma_{ij} \big)_{i=1}^d$.

We denote by $\BUC(\R^d)$ the space of bounded uniformly continuous functions, by $C^k(\R^d)$ (resp., $C^k_b(\R^d)$) the space of (bounded) $k$-times continuously differentiable functions (with bounded derivatives up to order $k$), and by $C^{1,2}(Q_T)$ (resp., $C^{1,2}_b(Q_T)$) the corresponding parabolic space of functions $v$ for which $v$, $\partial_t v$, $D_xv$ and $D_x^2v$ are continuous (and bounded). Moreover, the space $C^\infty_c([0,T] \times \mathbb{R}^d)$ consists of restrictions of smooth compactly supported functions on $\mathbb{R} \times \mathbb{R}^d$. For a probability density function $\rho: \mathbb{R}^d \rightarrow [0,\infty)$ and $p \in [1,\infty)$, we define
\begin{equation*}
	L_\rho^p(\mathbb{R}^d) := L^p(\mathbb{R}^d,\mathcal{L}(\mathbb{R}^d),\rho(x) \, \ud x),
	\qquad
	L_\rho^p(Q_T) := L^p(Q_T,\mathcal{L}(Q_T),T^{-1} \rho(x) \, \ud t \, \ud x),
\end{equation*}
where $\mathcal{L}(\mathbb{R}^d)$ and $\mathcal{L}(Q_T)$ denote the Lebesgue $\sigma$-algebras. For vector- and matrix-valued functions, the $L_\rho^p$-norms are defined using the Euclidean norm of their entries. If $\rho$ is bounded away from zero on compacts, we define the weighted Sobolev space
\begin{equation*}
	H_\rho^{1,2}(Q_T) := \left\lbrace v \in L_\rho^2(Q_T): \partial_t v,D_x v,D_x^2 v \in L_\rho^2(Q_T) \right\rbrace,
\end{equation*}
equipped with the norm
\begin{equation*}
	\Vert v \Vert_{H_\rho^{1,2}(Q_T)}^2 := \Vert v \Vert_{L_\rho^2(Q_T)}^2 + \Vert \partial_t v \Vert_{L_\rho^2(Q_T)}^2 + \Vert D_x v \Vert_{L_\rho^2(Q_T)}^2 + \Vert D_x^2 v \Vert_{L_\rho^2(Q_T)}^2.
\end{equation*}
We denote by $\widehat{v}(\xi) := \int_{\mathbb{R}^d} e^{-\mathrm{i}x^\top\xi} v(x) \, \ud x$ the Fourier transform of $v \in L^1(\mathbb{R}^d;\mathbb{C})$ and extend it to tempered distributions $\mathcal{S}'(\mathbb{R}^d;\mathbb{C})$ by duality.

\section{Existence and uniqueness of solutions}
\label{sec:ex_uniq}

Hamilton--Jacobi--Bellman (HJB) equations arise naturally from the dynamic programming principle in stochastic optimal control and characterize the corresponding value functions. While viscosity solution theory establishes existence and uniqueness even for degenerate diffusion coefficients (see \cite{lions83,crandall92,fleming06,pham09,touzi13}), stronger regularity and uniform ellipticity assumptions yield classical solutions (see \cite{krylov80,fleming06}). We briefly recall the main theoretical results.

On $Q_T := (0,T) \times \mathbb{R}^d$, we consider HJB equations of the form
\begin{equation}
	\label{eq:HJB}
	\left\lbrace
	\begin{aligned}
		\partial_t u(t,x) + H(t,x,D_x u(t,x),D_x^2 u(t,x)) & = 0, & (t,x) & \in Q_T,\\
		u(T,x) & = g(x), & x & \in \mathbb{R}^d,
	\end{aligned}
	\right.
\end{equation}
where $A \subseteq \mathbb{R}^m$ denotes the control set, $b^a(t,x) \in \mathbb{R}^d$ the drift coefficient, $\sigma^a(t,x) \in \mathbb{R}^{d \times n}$ the diffusion coefficient, $\Sigma^a(t,x) := \sigma^a(t,x)\sigma^a(t,x)^\top$ the diffusion matrix, $f^a(t,x) \in \mathbb{R}$ the running cost, $g(x) \in \mathbb{R}$ the terminal cost, and
\begin{equation*}
	H(t,x,p,M) := \inf_{a \in A} \left\lbrace b^a(t,x) \cdot p + \frac{1}{2} \Sigma^a(t,x):M + f^a(t,x) \right\rbrace
\end{equation*}
the Hamiltonian. If $\Sigma^a$ is independent of the control, equation~\eqref{eq:HJB} is semilinear. Control dependence of $\Sigma^a$ generally leads to a fully non-linear equation.

On a probability space $(\Omega,\mathcal{F},\mathbb{P})$ supporting an $n$-dimensional Brownian motion $W$, equipped with the usual augmentation of its natural filtration $(\mathcal{F}_t)_{t\in[0,T]}$, we consider the controlled diffusion
\begin{equation*}
	\begin{aligned}
		\ud X_s^{t,x,\alpha} & = b^{\alpha_s}(s,X_s^{t,x,\alpha}) \, \ud s + \sigma^{\alpha_s}(s,X_s^{t,x,\alpha}) \, \ud W_s, \\
		X_t^{t,x,\alpha} & = x,
	\end{aligned}
\end{equation*}
where $\alpha = (\alpha_s)_{s \in [t,T]}$ is a progressively measurable $A$-valued control. The corresponding value function is given by
\begin{equation}
	\label{eq:value_function}
	V(t,x) := \inf_{\alpha \in \mathcal{A}_t} \mathbb{E}\left[\int_t^T f^{\alpha_s}(s,X_s^{t,x,\alpha}) \, \ud s + g(X_T^{t,x,\alpha})\right],
\end{equation}
where $\mathcal{A}_t$ denotes the set of progressively measurable $A$-valued controls on $[t,T]$. Under suitable assumptions, the dynamic programming principle implies that
\begin{equation*}
	V(t,x) = \inf_{\alpha \in \mathcal{A}_t} \mathbb{E}\left[\int_t^s f^{\alpha_r}(r,X_r^{t,x,\alpha}) \, \ud r + V(s,X_s^{t,x,\alpha})\right], \qquad s \in [t,T].
\end{equation*}
This relation leads to the viscosity characterization of $V$ through~\eqref{eq:HJB}, while a comparison principle ensures uniqueness in a suitable class of functions.

\begin{definition}[Viscosity solution]
	A function $u \in C^0([0,T] \times \mathbb{R}^d)$ is called a \emph{viscosity subsolution} of~\eqref{eq:HJB} if $u(T) \leq g$ and, for every $\phi \in C^{1,2}(Q_T)$ and every local maximizer $(t,x) \in Q_T$ of $u - \phi$ with $u(t,x) = \phi(t,x)$, it holds that
	\begin{equation}
		\label{eq:visc}
		\partial_t \phi(t,x) + H(t,x,D_x \phi(t,x),D_x^2 \phi(t,x)) \geq 0.
	\end{equation}
	Similarly, $u$ is called a \emph{viscosity supersolution} of~\eqref{eq:HJB} if $u(T) \geq g$ and, for every $\phi \in C^{1,2}(Q_T)$ and every local minimizer $(t,x) \in Q_T$ of $u - \phi$ with $u(t,x) = \phi(t,x)$, the reverse inequality in~\eqref{eq:visc} holds. Finally, $u$ is called a \emph{viscosity solution} of~\eqref{eq:HJB} if it is both a viscosity subsolution and a viscosity supersolution.
\end{definition}

The following conditions ensure the existence and uniqueness of viscosity solutions without imposing any non-degeneracy assumption on the diffusion matrix.

\begin{assumption}
	\label{ass:ex_uniq}
	Let the following conditions hold:
	\begin{enumerate}
		\item \label{ass:ex_uniq1} $A \subseteq \mathbb{R}^m$ is non-empty and compact.
		\item \label{ass:ex_uniq2} The functions $(t,x,a) \mapsto b^a(t,x)$ and $(t,x,a) \mapsto \sigma^a(t,x)$ are continuous and uniformly bounded on $[0,T] \times \mathbb{R}^d \times A$.
		\item \label{ass:ex_uniq3} There exist $L_b,L_\sigma > 0$ such that
		\begin{equation*}
			\begin{aligned}
				\vert b^a(t,x) - b^a(s,y) \vert & \leq L_b(\vert t - s \vert + \vert x - y \vert),\\
				\vert \sigma^a(t,x) - \sigma^a(s,y) \vert_F & \leq L_\sigma(\vert t - s \vert + \vert x - y \vert),
			\end{aligned}
		\end{equation*}
		for all $s,t \in [0,T]$, $x,y \in \mathbb{R}^d$ and $a \in A$.
		\item \label{ass:ex_uniq4} The function $(t,x,a) \mapsto f^a(t,x)$ is continuous and uniformly bounded on $[0,T] \times \mathbb{R}^d \times A$, and $(t,x) \mapsto f^a(t,x)$ is uniformly continuous on $[0,T] \times \mathbb{R}^d$, uniformly in $a \in A$.
		\item \label{ass:ex_uniq5} $g \in \BUC(\mathbb{R}^d)$.
	\end{enumerate}
\end{assumption}

\begin{theorem}[Existence and uniqueness of viscosity solutions]
	\label{thm:ex_uniq}
	Let Assumption~\ref{ass:ex_uniq} hold. Then, the HJB equation~\eqref{eq:HJB} admits a unique viscosity solution $u \in \BUC([0,T] \times \mathbb{R}^d)$, coinciding with the value function $V$ defined in~\eqref{eq:value_function}.
\end{theorem}
\begin{proof}
    Standard SDE estimates and the dynamic programming principle ensure boundedness and uniform continuity of $V$. By \cite[Theorem~7.4]{touzi13} applied to the negated costs, $V$ is a viscosity solution. Uniqueness follows from whole-space comparison~\cite[Theorem~2.1 and Remark~2.2 (iii)]{dalio06} applied to $-H$.
\end{proof}

While viscosity solutions provide a general solution concept for possibly degenerate HJB equations, they need not possess the differentiability required for pointwise evaluation of the PDE residual. Under additional regularity and uniform ellipticity assumptions, the value function is a classical solution of~\eqref{eq:HJB}.

\begin{assumption}
	\label{ass:class_sol}
	Let Assumption~\ref{ass:ex_uniq} and the following conditions hold:
	\begin{enumerate}
		\item \label{ass:class_sol1} The functions $(t,x,a) \!\mapsto\! \Sigma^a(t,x)$, $(t,x,a) \!\mapsto\! b^a(t,x)$ and $(t,x,a) \!\mapsto\! f^a(t,x)$, together with their partial derivatives $\partial_t$, $\partial_{x_i}$ and $\partial_{x_i x_j}$, are continuous and uniformly bounded on $[0,T] \times \mathbb{R}^d \times A$, for all $i,j \in \lbrace 1,\ldots,d \rbrace$.
		\item \label{ass:class_sol2} There exists $\lambda > 0$ such that for every $(t,x,a) \in [0,T] \times \mathbb{R}^d \times A$, we have
		\begin{equation*}
			\lambda I_d \leq \Sigma^a(t,x).
		\end{equation*}
		\item \label{ass:class_sol3} $g \in C_b^3(\mathbb{R}^d)$.
	\end{enumerate}
\end{assumption}

\begin{theorem}[Existence and uniqueness of classical solutions]
	\label{thm:class_sol}
	Let Assumption~\ref{ass:class_sol} hold. Then, the HJB equation~\eqref{eq:HJB} admits a unique bounded classical solution $u \in C_b^{1,2}([0,T] \times \mathbb{R}^d)$, coinciding with the value function $V$ defined in~\eqref{eq:value_function}.
\end{theorem}
\begin{proof}
	By \cite[Theorem~IV.4.2]{fleming06}, the HJB equation~\eqref{eq:HJB} admits a unique classical solution $u \in C_b^{1,2}([0,T] \times \mathbb{R}^d)$. Since $u$ is also a bounded uniformly continuous viscosity solution, it coincides with $V$ by Theorem~\ref{thm:ex_uniq}.
\end{proof}

\section{Consistency}
\label{sec:cons}

In this section, we combine continuity estimates for the HJB residual
\begin{equation}
	\label{eq:hjb_residual}
	\mathcal{R}(v) := \partial_t v + H(\cdot,\cdot,D_x v,D_x^2 v), \qquad v \in H_\rho^{1,2}(Q_T),
\end{equation}
and the terminal trace with universal approximation results in weighted Sobolev spaces to obtain PINN consistency. Moreover, we account for the additional error arising from approximate Hamiltonian minimization via forward-backward splitting. First, we consider classical solutions and subsequently extend the results to viscosity solutions via recovery sequences. Under additional Barron regularity assumptions, we also obtain quantitative approximation rates.

\subsection{Classical solutions}

First, we establish continuity of the HJB residual with respect to the weighted Sobolev norm under the following assumptions.

\begin{assumption}
	\label{ass:weighted_consistency}
	Let Assumption~\ref{ass:ex_uniq}~\ref{ass:ex_uniq1}--\ref{ass:ex_uniq4} and the following conditions hold:
	\begin{enumerate}
		\item \label{ass:weighted_consistency1} There exists some $\Lambda > 0$ such that
		\begin{equation*}
			0 \leq \Sigma^a(t,x) \leq \Lambda I_d,
		\end{equation*}
		for all $(t,x,a) \in [0,T] \times \mathbb{R}^d \times A$.
		\item \label{ass:weighted_consistency2} The weight function $\rho \in C^0(\mathbb{R}^d;(0,\infty))$ satisfies
		\begin{equation*}
			\int_{\mathbb{R}^d} \rho(x) \, \ud x = 1.
		\end{equation*}
	\end{enumerate}
\end{assumption}

\begin{theorem}[Continuity of the residual and terminal trace]
	\label{thm:continuity}
	Let Assumption~\ref{ass:weighted_consistency} hold. Then, for every $v,z \in H_\rho^{1,2}(Q_T)$, we have
	\begin{equation*}
		\begin{aligned}
			\Vert \mathcal{R}(v)-\mathcal{R}(z) \Vert_{L^2_\rho(Q_T)} & \leq C_{\mathrm{app}} \Vert v-z \Vert_{H_\rho^{1,2}(Q_T)},\\
			\Vert v(T)-z(T) \Vert_{L^2_\rho(\mathbb{R}^d)} & \leq C_{\mathrm{tr}} \Vert v-z \Vert_{H_\rho^{1,2}(Q_T)},
		\end{aligned}
	\end{equation*}
	where $C_{\mathrm{app}} := 1+B+\sqrt{d}\Lambda/2$ with $B := \sup_{a \in A} \Vert b^a \Vert_\infty$ and $C_{\mathrm{tr}} := \sqrt{1+T^2/3}$.
\end{theorem}
\begin{proof}
	By definition of $\mathcal{R}$ and the Lipschitz continuity of $H$ in $(p,M)$, we obtain
	\begin{equation*}
		\begin{aligned}
			\vert \mathcal{R}(v)-\mathcal{R}(z) \vert
			& \leq \vert \partial_t v-\partial_t z \vert + \sup_{a \in A} \left\vert b^a \cdot (D_x v-D_x z) + \frac{1}{2} \Sigma^a:(D_x^2 v-D_x^2 z) \right\vert\\
			& \leq \vert \partial_t v-\partial_t z \vert + B \vert D_x v-D_x z \vert + \frac{\sqrt{d}\Lambda}{2} \vert D_x^2 v-D_x^2 z \vert_F.
		\end{aligned}
	\end{equation*}
	Taking the $L^2_\rho(Q_T)$-norm and applying the triangle inequality yields
	\begin{equation*}
		\Vert \mathcal{R}(v)-\mathcal{R}(z) \Vert_{L^2_\rho(Q_T)} \leq C_{\mathrm{app}} \Vert v-z \Vert_{H_\rho^{1,2}(Q_T)}.
	\end{equation*}
	Moreover, for $w := v-z$, the continuous embedding $H_\rho^{1,2}(Q_T) \hookrightarrow H^1(0,T;L_\rho^2(\mathbb{R}^d))$ and integration by parts yield $T \cdot w(T) - 0 \cdot w(0) = \int_0^T (w(t)+t\partial_t w(t)) \, \ud t$. Hence, by the triangle inequality for Bochner integrals and the Cauchy--Schwarz inequality, we have
	\begin{equation*}
		\Vert w(T) \Vert_{L^2_\rho(\mathbb{R}^d)} \leq \sqrt{1+T^2/3} \Vert w \Vert_{H_\rho^{1,2}(Q_T)},
	\end{equation*}
	which completes the proof.
\end{proof}

For an activation function $\sigma \in C^0(\mathbb{R})$, $N \in \mathbb{N}$ and $\theta \in \Theta_N := \mathbb{R}^{p_N}$ with $p_N := 1+N(d+3)$, we consider shallow neural networks of the form
\begin{equation}
	\label{eq:def_nn}
	[0,T] \times \mathbb{R}^d \ni (t,x) \quad \mapsto \quad u^\theta(t,x) := \sum_{n=1}^N w_n \sigma\left( a_n^\top (t,x) + b_n \right) + c \in \mathbb{R},
\end{equation}
where $\theta := ((w_n,a_n,b_n)_{n=1}^N,c) \in \Theta_N$, with $w_n,b_n,c \in \mathbb{R}$ and $a_n \in \mathbb{R}^{d+1}$. We denote by $\mathcal{NN}^\sigma_{[0,T] \times \mathbb{R}^d} := \bigcup_{N \in \mathbb{N}} \lbrace u^\theta: \theta \in \Theta_N \rbrace$ the corresponding set of neural networks.

In order to avoid exact Hamiltonian minimization when evaluating the HJB residual, we consider its approximation via forward-backward (FB) splitting (see also~\cite{reisinger24} for a related approach to non-smooth mean-field control problems). For $u^\theta \in H_\rho^{1,2}(Q_T)$, we fix measurable representatives of the weak derivatives and define the inner objective for a.e.~$z := (t,x) \in Q_T$ by
\begin{equation*}
	h_\theta(z,a) := b^a(z) \cdot D_x u^\theta(z) + \frac{1}{2} \Sigma^a(z):D_x^2 u^\theta(z) + f^a(z), \qquad a \in A.
\end{equation*}
Whenever a measurable Hamiltonian minimizer $a_\theta^\star(z) \in \argmin_{a \in A} h_\theta(z,a)$ exists, we have
\begin{equation*}
	\mathcal{R}(u^\theta)(z) = \partial_t u^\theta(z) + h_\theta(z,a_\theta^\star(z)).
\end{equation*}
Under Assumption~\ref{ass:weighted_consistency}, the existence of such a measurable minimizer follows from the measurable maximum theorem, compactness of $A$ and the measurability of $h_\theta$ in $z$ and continuity in $a$.

For a non-empty, closed and convex set $A \subseteq \mathbb{R}^m$, we denote by $\iota_A$ its convex indicator function, given by
\begin{equation*}
	\iota_A(a) := \begin{cases} 0, & a \in A, \\ +\infty, & a \notin A. \end{cases}
\end{equation*}
Moreover, for a proper, convex and lower semicontinuous function $G:\mathbb{R}^m \rightarrow (-\infty,\infty]$ and $\gamma > 0$, we define its proximal operator by
\begin{equation*}
	\prox_{\gamma G}(a) := \argmin_{\widetilde{a} \in \mathbb{R}^m} \left\lbrace G(\widetilde{a}) + \frac{1}{2\gamma} \vert a-\widetilde{a} \vert^2 \right\rbrace, \qquad a \in \mathbb{R}^m.
\end{equation*}
The proximal operator is single-valued and non-expansive. In particular, $\prox_{\gamma\iota_A} = \Pi_A$, where $\Pi_A$ denotes the Euclidean projection onto $A$ (see, e.g., \cite{bauschke17}).

\begin{assumption}
	\label{ass:fb_splitting}
	Let $u^\theta \in H_\rho^{1,2}(Q_T)$ and suppose that $A$ is non-empty, closed and convex, and that $h_\theta$ is jointly measurable on $Q_T\times A$. For a.e.~$z \in Q_T$, suppose that $h_\theta(z,\cdot)$ admits a minimizer over $A$ and that its extension $\bar{h}_\theta(z,\cdot)$ by $+\infty$ outside $A$ admits a splitting
	\begin{equation*}
		\bar{h}_\theta(z,\cdot) = F_{\theta,z}+G_{\theta,z},
	\end{equation*}
	where $F_{\theta,z}:\mathbb{R}^m \rightarrow \mathbb{R}$ is convex and differentiable with $L_F$-Lipschitz continuous gradient and $G_{\theta,z}:\mathbb{R}^m \rightarrow (-\infty,\infty]$ is proper, convex and lower semicontinuous. Suppose that $L_F > 0$ can be chosen independently of $z$ and that the mappings
	\begin{equation*}
		(z,a) \mapsto \nabla_a F_{\theta,z}(a), \qquad (z,a) \mapsto \prox_{\gamma G_{\theta,z}}(a)
	\end{equation*}
	are measurable for every $\gamma > 0$.
\end{assumption}

For $0 < \gamma < 2/L_F$ and a measurable initialization $a_{\theta,0}^{\mathrm{FB}}:Q_T \rightarrow A$, we consider the FB iteration
\begin{equation}
	\label{eq:pinn_fb_iteration}
	a_{\theta,\ell+1}^{\mathrm{FB}}(z) := \prox_{\gamma G_{\theta,z}}\left( a_{\theta,\ell}^{\mathrm{FB}}(z) - \gamma \nabla_a F_{\theta,z}\big( a_{\theta,\ell}^{\mathrm{FB}}(z) \big) \right), \qquad \ell \in \mathbb{N}_0.
\end{equation}
Under Assumption~\ref{ass:fb_splitting}, the iterates remain in $A$ and converge to a Hamiltonian minimizer for a.e.~$z \in Q_T$ (see \cite{bauschke17}). The pointwise limit provides a measurable choice of $a_\theta^\star$ up to a null set. We define the approximate HJB residual by
\begin{equation}
	\label{eq:pinn_fb_residual}
	\mathcal{R}_\ell^{\mathrm{FB}}(u^\theta)(z) := \partial_t u^\theta(z) + h_\theta\big( z,a_{\theta,\ell}^{\mathrm{FB}}(z) \big)
\end{equation}
and the corresponding Hamiltonian minimization error by
\begin{equation}
	\label{eq:pinn_fb_residual_error}
	\Delta_\ell(\theta) := \Vert h_\theta(\cdot,a_{\theta,\ell}^{\mathrm{FB}})-h_\theta(\cdot,a_\theta^\star) \Vert_{L^2_\rho(Q_T)}.
\end{equation}
In particular, whenever $\mathcal{R}(u^\theta) \in L^2_\rho(Q_T)$ and $\Delta_\ell(\theta) < \infty$, we have
\begin{equation}
	\label{eq:pinn_fb_residual_difference}
	\Vert \mathcal{R}_\ell^{\mathrm{FB}}(u^\theta)-\mathcal{R}(u^\theta) \Vert_{L^2_\rho(Q_T)} = \Delta_\ell(\theta).
\end{equation}
If, moreover, there exists some $\delta_\ell \geq 0$ such that for a.e.~$z \in Q_T$, we have
\begin{equation}
	\label{eq:pinn_fb_value_error}
	0 \leq h_\theta(z,a_{\theta,\ell}^{\mathrm{FB}}(z))-h_\theta(z,a_\theta^\star(z)) \leq \delta_\ell,
\end{equation}
then $\Delta_\ell(\theta) \leq \delta_\ell$. The dependence of $\delta_\ell$ on $\theta$ is suppressed in the notation.

Combining Theorem~\ref{thm:continuity} with universal approximation results in weighted Sobolev spaces yields the following consistency result, also accounting for the error arising from approximate Hamiltonian minimization.

\begin{corollary}[PINN consistency for classical solutions]
	\label{cor:pinn_consistency_classical}
	Let Assumptions~\ref{ass:class_sol} and~\ref{ass:weighted_consistency} hold and suppose that $\sigma \in C_b^2(\mathbb{R})$ is non-constant. Then, for every $\varepsilon > 0$, there exists some $u^\theta \in \mathcal{NN}^\sigma_{[0,T] \times \mathbb{R}^d}$ such that
	\begin{equation*}
		\Vert \mathcal{R}(u^\theta) \Vert_{L^2_\rho(Q_T)} + \Vert u^\theta(T)-g \Vert_{L^2_\rho(\mathbb{R}^d)} < \varepsilon.
	\end{equation*}
	If this $u^\theta$ also satisfies Assumption~\ref{ass:fb_splitting} and the Hamiltonian minimization error satisfies~\eqref{eq:pinn_fb_value_error}, then
	\begin{equation*}
		\Vert \mathcal{R}_\ell^{\mathrm{FB}}(u^\theta) \Vert_{L^2_\rho(Q_T)} + \Vert u^\theta(T)-g \Vert_{L^2_\rho(\mathbb{R}^d)} < \varepsilon+\delta_\ell.
	\end{equation*}
\end{corollary}
\begin{proof}
	By Theorem~\ref{thm:class_sol}, we have $u \in C_b^{1,2}([0,T] \times \mathbb{R}^d) \subseteq H_\rho^{1,2}(Q_T)$. Since $\mathcal{R}(u) = 0$ and $u(T) = g$, we obtain from Theorem~\ref{thm:continuity} that
	\begin{equation}
		\label{eq:cor:pinn_consistency_classical:proof1}
		\Vert \mathcal{R}(u^\theta) \Vert_{L^2_\rho(Q_T)} + \Vert u^\theta(T)-g \Vert_{L^2_\rho(\mathbb{R}^d)} \leq (C_{\mathrm{app}}+C_{\mathrm{tr}}) \Vert u^\theta-u \Vert_{H_\rho^{1,2}(Q_T)}.
	\end{equation}
	By spatial cutoffs, local equivalence of weighted and unweighted norms, reflection at the time endpoints and mollification, $C^\infty_c([0,T] \times \mathbb{R}^d)$ is dense in $H_\rho^{1,2}(Q_T)$ (see also \cite[Section~5.3]{evans2010partial}). Applying \cite[Theorem~4]{hornik91} to smooth compactly supported extensions with the finite measure $T^{-1}\mathbf{1}_{Q_T}\rho(x)\,\ud t\,\ud x$ yields simultaneous $L^2$-approximation of the function and all derivatives of total order at most two. Thus, there exists $u^\theta \in \mathcal{NN}^\sigma_{[0,T] \times \mathbb{R}^d}$ with
	\begin{equation}
		\label{eq:cor:pinn_consistency_classical:proof2}
		\Vert u^\theta-u \Vert_{H_\rho^{1,2}(Q_T)} < \frac{\varepsilon}{C_{\mathrm{app}}+C_{\mathrm{tr}}}.
	\end{equation}
	Combining~\eqref{eq:cor:pinn_consistency_classical:proof1} and~\eqref{eq:cor:pinn_consistency_classical:proof2} yields the first assertion. The second assertion follows from~\eqref{eq:pinn_fb_residual_difference}, the triangle inequality and $\Delta_\ell(\theta) \leq \delta_\ell$.
\end{proof}

\begin{remark}[Unbounded activation functions]
	\label{rem:pinn_consistency_classical}
	The assertions of Corollary~\ref{cor:pinn_consistency_classical} remain valid for non-polynomial activation functions $\sigma \in C^2(\mathbb{R})$ satisfying
	\begin{equation*}
		\lim_{s \rightarrow \pm\infty} \frac{\vert \sigma^{(j)}(s) \vert}{(1+\vert s \vert)^\gamma} = 0, \qquad \text{for all } j \in \lbrace 0,1,2 \rbrace,
	\end{equation*}
	for some $\gamma > 0$, provided that
	\begin{equation*}
		\int_{\mathbb{R}^d} (1+\vert x \vert)^{2\gamma} \rho(x) \, \ud x < \infty.
	\end{equation*}
	Indeed, apply \cite[Theorem~2.7]{neufeld26} directly with $U=Q_T$, $k=2$ and $X=H_\rho^{1,2}(Q_T)$. To verify the required continuity of the restriction, observe for $v\in C_b^2(\mathbb R^{d+1})$ that
	\begin{equation*}
		\Vert v|_{Q_T}\Vert_{H_\rho^{1,2}(Q_T)} \leq C_{d,T,\gamma}\left(\int_{\mathbb R^d}(1+\vert x\vert)^{2\gamma}\rho(x)\,\ud x\right)^{1/2}\max_{\vert\alpha\vert\leq2}\sup_{z\in\mathbb R^{d+1}}\frac{\vert\partial^\alpha v(z)\vert}{(1+\vert z\vert)^\gamma}.
	\end{equation*}
	Moreover, its range contains $C^\infty_c([0,T]\times\mathbb R^d)$, which is dense in $H_\rho^{1,2}(Q_T)$.
\end{remark}

\begin{remark}[Convergence and rates of FB splitting]
	\label{rem:fb_rates}
	Let Assumptions~\ref{ass:weighted_consistency} and~\ref{ass:fb_splitting} hold. By boundedness of the coefficients, we have
	\begin{equation*}
		0 \leq h_\theta(\cdot,a_{\theta,\ell}^{\mathrm{FB}})-h_\theta(\cdot,a_\theta^\star)
		\leq 2B \vert D_x u^\theta \vert + \sqrt{d}\Lambda \vert D_x^2 u^\theta \vert_F + 2\sup_{a \in A}\Vert f^a \Vert_\infty.
	\end{equation*}
	Since the right-hand side belongs to $L^2_\rho(Q_T)$, convergence of the FB iterates to a Hamiltonian minimizer and dominated convergence yield $\lim_{\ell \rightarrow \infty} \Delta_\ell(\theta) = 0$. 
	
	Moreover, for $0 < \gamma \leq 1/L_F$, the standard convergence estimate for FB splitting with gradient Lipschitz bound $1/\gamma$ (see \cite[Theorem~10.21]{beck17}) yields
	\begin{equation*}
		0 \leq h_\theta(z,a_{\theta,\ell}^{\mathrm{FB}}(z))-h_\theta(z,a_\theta^\star(z))
		\leq \frac{\vert a_{\theta,0}^{\mathrm{FB}}(z)-a_\theta^\star(z) \vert^2}{2\gamma\ell}, \qquad \ell \in \mathbb{N}.
	\end{equation*}
	Hence, by compactness of $A$, one may choose
	\begin{equation*}
		\delta_\ell := \frac{\operatorname{diam}(A)^2}{2\gamma\ell},
	\end{equation*}
	yielding $\Delta_\ell(\theta) = \mathcal{O}(\ell^{-1})$. If a common step size $\gamma$ can be chosen independently of $\theta$, then this estimate holds uniformly over the corresponding parameter region. Under strong convexity of the smooth part, geometric convergence rates can be obtained (see, e.g., \cite[Theorem~10.29]{beck17}).
	
	In particular, if Assumption~\ref{ass:fb_splitting} holds for a subclass of neural networks containing arbitrarily accurate approximations of $u$ in $H_\rho^{1,2}(Q_T)$, then the residual, terminal and Hamiltonian minimization errors can simultaneously be made arbitrarily small by increasing the network width and the number of FB iterations.
\end{remark}

To obtain quantitative approximation rates, we introduce spectral Barron spaces. For $\alpha \geq 0$, the \emph{spectral Barron space} $\mathcal{B}^\alpha(\mathbb{R}^d)$ consists of all tempered distributions $v \in \mathcal{S}'(\mathbb{R}^d;\mathbb{C})$ whose Fourier transform $\widehat{v}$ is represented by a locally integrable function satisfying
\begin{equation*}
	\Vert v \Vert_{\mathcal{B}^\alpha(\mathbb{R}^d)} := \int_{\mathbb{R}^d} (1+\vert \xi \vert^\alpha) \vert \widehat{v}(\xi) \vert \, \ud \xi < \infty.
\end{equation*}
Similarly, for $\alpha,\beta \geq 0$, the \emph{anisotropic spectral Barron space} $\mathcal{B}^{\alpha,\beta}(\mathbb{R}^{d+1})$ consists of all tempered distributions $v \in \mathcal{S}'(\mathbb{R}^{d+1};\mathbb{C})$ whose Fourier transform is represented by a locally integrable function satisfying
\begin{equation*}
	\Vert v \Vert_{\mathcal{B}^{\alpha,\beta}(\mathbb{R}^{d+1})} := \int_{\mathbb{R}} \int_{\mathbb{R}^d} (1+\vert \tau \vert^\alpha+\vert \xi \vert^\beta) \vert \widehat{v}(\tau,\xi) \vert \, \ud \xi \, \ud \tau < \infty.
\end{equation*}
We denote by $\mathcal{B}^{\alpha,\beta}(Q_T)$ the corresponding restriction space equipped with the norm
\begin{equation}
	\label{eq:def_barron_restriction}
	\Vert v \Vert_{\mathcal{B}^{\alpha,\beta}(Q_T)} := \inf \left\lbrace \Vert V \Vert_{\mathcal{B}^{\alpha,\beta}(\mathbb{R}^{d+1})}: V \in \mathcal{B}^{\alpha,\beta}(\mathbb{R}^{d+1}), \, V\vert_{Q_T} = v \right\rbrace.
\end{equation}
These anisotropic spaces allow us to quantify temporal and spatial Fourier regularity separately and are particularly suited to parabolic equations (see \cite{choi26}).

We consider HJB equations arising from stochastic optimal control with control-affine drift and quadratic control costs. In contrast to the preceding setting, we allow for an unbounded control set and a Hamiltonian with quadratic growth in the gradient. Here we study the reduced PDE. A stochastic control representation on an unbounded control set would require an appropriate admissibility condition on the controls. To formulate a short-horizon regularity condition, we assume that the coefficients are defined on a fixed interval $[0,\overline{T}]$.

\begin{assumption}
	\label{ass:barron_hjb}
	Let $\overline{T} > 0$ and $k \in \lbrace 2,3 \rbrace$. For $0 < T \leq \overline{T}$, suppose that the HJB equation is of the form
	\begin{equation}
		\label{eq:barron_hjb}
		\left\lbrace
		\begin{aligned}
			\partial_t u(t,x) + \frac{1}{2} \overline{\Sigma}:D_x^2 u(t,x) + b(t,x)^\top D_x u(t,x) + f_0(t,x) & \\[-0.1cm]
			\qquad + \inf_{a \in \mathbb{R}^m} \left\lbrace a^\top G(t,x)^\top D_x u(t,x) + \frac{1}{2} a^\top R(t,x)a \right\rbrace & = 0,\\[0.1cm]
			u(T,x) & = g(x),
		\end{aligned}
		\right.
	\end{equation}
	where $\overline{\Sigma}\in\mathbb{S}^d_{++}$ is constant, $G(t,x)\in\mathbb{R}^{d\times m}$ and $R(t,x)\in\mathbb{S}^m_{++}$ for any $(t,x)\in[0,\overline T]\times\mathbb R^d$. For
	\begin{equation*}
		S(t,x) := -\frac{1}{2} G(t,x)R(t,x)^{-1}G(t,x)^\top,
	\end{equation*}
	assume $g \in \mathcal{B}^{2k+2}(\mathbb{R}^d)$ and $f_0,b_i,S_{ij} \in C^k([0,\overline{T}];\mathcal{B}^{2k+1}(\mathbb{R}^d))$ for all $i,j \in \lbrace 1,\ldots,d \rbrace$.
\end{assumption}

By explicit minimization in~\eqref{eq:barron_hjb}, we obtain the semilinear PDE
\begin{equation*}
	\partial_t u + \frac{1}{2} \overline{\Sigma}:D_x^2 u + b^\top D_x u + f_0 + (D_x u)^\top S D_x u = 0.
\end{equation*}
By boundedness of the coefficients, the residual belongs to $L_\rho^2(Q_T)$ for any $v \in H_\rho^{1,2}(Q_T)$ with $D_xv \in L_\rho^4(Q_T;\mathbb{R}^d)$.

The regularity conditions in Assumption~\ref{ass:barron_hjb} allow us to combine short-horizon spatial Barron estimates with temporal regularity of the HJB equation. In particular, we obtain $\mathcal{B}^{1,2}(Q_T)$-regularity for $k=2$ and $\mathcal{B}^{2,4}(Q_T)$-regularity for $k=3$.

\begin{corollary}[Quantitative PINN consistency on short horizons]
	\label{cor:pinn_barron_rate}
	Let Assumptions~\ref{ass:barron_hjb} and~\ref{ass:weighted_consistency}~\ref{ass:weighted_consistency2} hold. Then, there exists some $T_{0,k} \in (0,\overline{T}]$ (depending only on $\overline T$, $d$, $\overline{\Sigma}$, $k$, $g$, $f_0$, $b$ and $S$) such that the HJB equation~\eqref{eq:barron_hjb} admits a classical solution $u \in \mathcal{B}^{k-1,2k-2}(Q_T)$ for any fixed $T \in (0,T_{0,k}]$.
	
	Moreover, suppose that either $k=2$ and $\sigma = \cos$, or $k=3$ and $\sigma = \tanh$ with
	\begin{equation*}
		\int_{\mathbb{R}^d} (1+\vert x \vert)^4 \rho(x) \, \ud x < \infty.
	\end{equation*}
	Then, there exists a constant $C_T > 0$ (depending on the data and $\rho$) such that for every $N \in \mathbb{N}$ there exists some $u^{\theta_N} \in \mathcal{NN}^\sigma_{[0,T] \times \mathbb{R}^d}$ with $N$ neurons satisfying
	\begin{equation*}
		\Vert u^{\theta_N}-u \Vert_{H_\rho^{1,2}(Q_T)} + \Vert \mathcal{R}(u^{\theta_N}) \Vert_{L^2_\rho(Q_T)} + \Vert u^{\theta_N}(T)-g \Vert_{L^2_\rho(\mathbb{R}^d)} \leq \frac{C_T}{\sqrt{N}}.
	\end{equation*}
\end{corollary}
\begin{proof}
	See Appendix~\ref{app:pinn_barron_rate}.
\end{proof}

In particular, Corollary~\ref{cor:pinn_barron_rate} yields a convergence rate of order $\mathcal{O}(N^{-1})$ for the theoretical PINN loss. The quadratic structure in~\eqref{eq:barron_hjb} is not essential for the Barron regularity argument. Indeed, the algebra property of spectral Barron spaces allows the argument to be extended to Hamiltonians that are polynomial in the gradient, with coefficients of corresponding Barron regularity. The admissible horizon then depends additionally on the polynomial degree and the coefficient norms.

\begin{remark}[Quantitative consistency with FB splitting]
	\label{rem:pinn_barron_fb_rate}
	Suppose that a sequence of neural networks $(u^{\theta_N})_{N \in \mathbb{N}}$, with $\theta_N \in \Theta_N$, satisfies
	\begin{equation*}
		\Vert \mathcal{R}(u^{\theta_N}) \Vert_{L^2_\rho(Q_T)} + \Vert u^{\theta_N}(T)-g \Vert_{L^2_\rho(\mathbb{R}^d)} = \mathcal{O}(N^{-s})
	\end{equation*}
	for some $s > 0$, and that $\Delta_\ell(\theta_N) = \mathcal{O}(\ell^{-r})$ for some $r > 0$, uniformly in $N$. Then, by~\eqref{eq:pinn_fb_residual_difference} and the triangle inequality, we have
	\begin{equation*}
		\Vert \mathcal{R}_\ell^{\mathrm{FB}}(u^{\theta_N}) \Vert_{L^2_\rho(Q_T)} + \Vert u^{\theta_N}(T)-g \Vert_{L^2_\rho(\mathbb{R}^d)}
		= \mathcal{O}(N^{-s}+\ell^{-r}).
	\end{equation*}
	In particular, choosing $\ell_N \geq N^{s/r}$ preserves the neural network approximation rate.
	
	For the unconstrained quadratic Hamiltonian in Assumption~\ref{ass:barron_hjb}, suppose that $G$ and $R$ are measurable and that there exist some $0 < \mu \leq L$ such that
	\begin{equation*}
		\mu I_m \leq R(t,x) \leq LI_m, \qquad (t,x) \in Q_T.
	\end{equation*}
	For $0 < \gamma < 2/L$, the FB iteration with $F_{\theta_N,z} = h_{\theta_N}(z,\cdot)$ and $G_{\theta_N,z} = 0$ yields
	\begin{equation*}
		\vert a_{\theta_N,\ell}^{\mathrm{FB}}(z)-a_{\theta_N}^\star(z) \vert
		\leq \varrho^\ell \vert a_{\theta_N,0}^{\mathrm{FB}}(z)-a_{\theta_N}^\star(z) \vert,
	\end{equation*}
	where $\varrho := \max\lbrace \vert 1-\gamma\mu \vert,\vert 1-\gamma L \vert \rbrace < 1$. Consequently,
	\begin{equation*}
		\Delta_\ell(\theta_N) \leq \frac{L}{2}\varrho^{2\ell}
		\Vert a_{\theta_N,0}^{\mathrm{FB}}-a_{\theta_N}^\star \Vert_{L^4_\rho(Q_T;\mathbb{R}^m)}^2.
	\end{equation*}
	If the initial control errors are uniformly bounded in $L^4_\rho(Q_T;\mathbb{R}^m)$, then $\Delta_\ell(\theta_N) = \mathcal{O}(\varrho^{2\ell})$ uniformly in $N$. Thus, for the Barron approximations from Corollary~\ref{cor:pinn_barron_rate}, we obtain
	\begin{equation*}
		\Vert \mathcal{R}_\ell^{\mathrm{FB}}(u^{\theta_N}) \Vert_{L^2_\rho(Q_T)} + \Vert u^{\theta_N}(T)-g \Vert_{L^2_\rho(\mathbb{R}^d)}
		= \mathcal{O}(N^{-1/2}+\varrho^{2\ell}).
	\end{equation*}
	In particular, for $\varrho \in (0,1)$, choosing $\ell_N \geq \log(N)/(4\log(\varrho^{-1}))$ preserves the Barron approximation rate and, consequently, the rate of order $\mathcal{O}(N^{-1})$ for the PINN loss formed using the approximate FB residual. If $\varrho=0$, one FB iteration suffices.
	
	For instance, for $a_{\theta_N,0}^{\mathrm{FB}} = 0$, the identity $a_{\theta_N}^\star = -R^{-1}G^\top D_x u^{\theta_N}$, the bound $R \geq \mu I_m$ and the definition of $S$ yield
    \begin{equation*}
    	\vert a_{\theta_N}^\star \vert^2 \leq \frac{1}{\mu}(D_x u^{\theta_N})^\top GR^{-1}G^\top D_x u^{\theta_N} \leq \frac{2\Vert S\Vert_\infty}{\mu}\vert D_x u^{\theta_N}\vert^2.
    \end{equation*}
    Hence, the uniform $L^4_\rho(Q_T;\mathbb{R}^d)$-bounds on the gradients of the Barron approximations in Appendix~\ref{app:pinn_barron_rate} yield the required uniform bound on the initial control errors.
\end{remark}

\subsection{Viscosity solutions}

To extend the consistency results to viscosity solutions, we introduce the following recovery sequence assumption. Its validity for control-independent diffusion matrices under additional regularity and uniform ellipticity assumptions is established in Proposition~\ref{prop:mollification}.

\begin{assumption}
	\label{ass:recovery}
	Let Assumption~\ref{ass:weighted_consistency} hold and let $u$ be a viscosity solution of~\eqref{eq:HJB}. Suppose that there exists a sequence $(u_k)_{k \in \mathbb{N}} \subseteq H_\rho^{1,2}(Q_T)$ satisfying
	\begin{enumerate}
		\item\label{rec:state} $\lim_{k \rightarrow \infty} \Vert u_k-u \Vert_{L^2_\rho(Q_T)} = 0$.
		\item\label{rec:residual} $\lim_{k \rightarrow \infty} \Vert \mathcal{R}(u_k) \Vert_{L^2_\rho(Q_T)} = 0$.
		\item\label{rec:terminal} $\lim_{k \rightarrow \infty} \Vert u_k(T)-g \Vert_{L^2_\rho(\mathbb{R}^d)} = 0$.
	\end{enumerate}
\end{assumption}

\begin{theorem}[Consistency via recovery sequences]
	\label{thm:visc_consistency}
	Let Assumption~\ref{ass:recovery} hold. Then, for every $z \in H_\rho^{1,2}(Q_T)$ and $k \in \mathbb{N}$, we have
	\begin{equation*}
		\begin{aligned}
			\Vert \mathcal{R}(z) \Vert_{L^2_\rho(Q_T)} & \leq C_{\mathrm{app}} \Vert z-u_k \Vert_{H_\rho^{1,2}(Q_T)} + \Vert \mathcal{R}(u_k) \Vert_{L^2_\rho(Q_T)},\\
			\Vert z(T)-g \Vert_{L^2_\rho(\mathbb{R}^d)} & \leq C_{\mathrm{tr}} \Vert z-u_k \Vert_{H_\rho^{1,2}(Q_T)} + \Vert u_k(T)-g \Vert_{L^2_\rho(\mathbb{R}^d)},
		\end{aligned}
	\end{equation*}
	where $C_{\mathrm{app}}$ and $C_{\mathrm{tr}}$ are as in Theorem~\ref{thm:continuity}.
\end{theorem}
\begin{proof}
	By the triangle inequality and Theorem~\ref{thm:continuity}, we obtain
	\begin{equation*}
		\begin{aligned}
			\Vert \mathcal{R}(z) \Vert_{L^2_\rho(Q_T)}
			& \leq \Vert \mathcal{R}(z)-\mathcal{R}(u_k) \Vert_{L^2_\rho(Q_T)} + \Vert \mathcal{R}(u_k) \Vert_{L^2_\rho(Q_T)}\\
			& \leq C_{\mathrm{app}} \Vert z-u_k \Vert_{H_\rho^{1,2}(Q_T)} + \Vert \mathcal{R}(u_k) \Vert_{L^2_\rho(Q_T)},\\
			\Vert z(T)-g \Vert_{L^2_\rho(\mathbb{R}^d)}
			& \leq \Vert z(T)-u_k(T) \Vert_{L^2_\rho(\mathbb{R}^d)} + \Vert u_k(T)-g \Vert_{L^2_\rho(\mathbb{R}^d)}\\
			& \leq C_{\mathrm{tr}} \Vert z-u_k \Vert_{H_\rho^{1,2}(Q_T)} + \Vert u_k(T)-g \Vert_{L^2_\rho(\mathbb{R}^d)},
		\end{aligned}
	\end{equation*}
	which completes the proof.
\end{proof}

\begin{corollary}[PINN consistency for viscosity solutions]
	\label{cor:pinn_consistency}
	Let Assumption~\ref{ass:recovery} hold and suppose that $\sigma \in C_b^2(\mathbb{R})$ is non-constant. Then, for every $\varepsilon > 0$, there exists some $u^\theta \in \mathcal{NN}^\sigma_{[0,T] \times \mathbb{R}^d}$ such that
	\begin{equation*}
		\Vert \mathcal{R}(u^\theta) \Vert_{L^2_\rho(Q_T)} + \Vert u^\theta(T)-g \Vert_{L^2_\rho(\mathbb{R}^d)} < \varepsilon.
	\end{equation*}
	If this $u^\theta$ also satisfies Assumption~\ref{ass:fb_splitting} and the Hamiltonian minimization error satisfies~\eqref{eq:pinn_fb_value_error}, then
	\begin{equation*}
		\Vert \mathcal{R}_\ell^{\mathrm{FB}}(u^\theta) \Vert_{L^2_\rho(Q_T)} + \Vert u^\theta(T)-g \Vert_{L^2_\rho(\mathbb{R}^d)} < \varepsilon+\delta_\ell.
	\end{equation*}
\end{corollary}
\begin{proof}
	Fix $\varepsilon > 0$. By Theorem~\ref{thm:visc_consistency}, we have
	\begin{equation}
		\label{eq:cor:pinn_consistency:proof1}
		\begin{aligned}
			& \Vert \mathcal{R}(u^\theta) \Vert_{L^2_\rho(Q_T)} + \Vert u^\theta(T)-g \Vert_{L^2_\rho(\mathbb{R}^d)}\\
			& \leq (C_{\mathrm{app}}+C_{\mathrm{tr}}) \Vert u^\theta-u_k \Vert_{H_\rho^{1,2}(Q_T)} + \Vert \mathcal{R}(u_k) \Vert_{L^2_\rho(Q_T)} + \Vert u_k(T)-g \Vert_{L^2_\rho(\mathbb{R}^d)}
		\end{aligned}
	\end{equation}
	for any $k \in \mathbb{N}$. By Assumption~\ref{ass:recovery}, there exists some $k \in \mathbb{N}$ such that
	\begin{equation}
		\label{eq:cor:pinn_consistency:proof2}
		\Vert \mathcal{R}(u_k) \Vert_{L^2_\rho(Q_T)} + \Vert u_k(T)-g \Vert_{L^2_\rho(\mathbb{R}^d)} < \frac{\varepsilon}{2}.
	\end{equation}
	Moreover, as in the proof of Corollary~\ref{cor:pinn_consistency_classical}, there exists $u^\theta \in \mathcal{NN}^\sigma_{[0,T] \times \mathbb{R}^d}$ with
	\begin{equation}
		\label{eq:cor:pinn_consistency:proof3}
		\Vert u^\theta-u_k \Vert_{H_\rho^{1,2}(Q_T)} < \frac{\varepsilon}{2(C_{\mathrm{app}}+C_{\mathrm{tr}})}.
	\end{equation}
	Combining~\eqref{eq:cor:pinn_consistency:proof1}--\eqref{eq:cor:pinn_consistency:proof3} yields the first assertion. The second part follows from~\eqref{eq:pinn_fb_residual_difference}, the triangle inequality and $\Delta_\ell(\theta) \leq \delta_\ell$.
\end{proof}

Corollary~\ref{cor:pinn_consistency} remains valid for non-polynomial activation functions $\sigma \in C^2(\mathbb{R})$ satisfying the growth and weight conditions of Remark~\ref{rem:pinn_consistency_classical}. If Assumption~\ref{ass:fb_splitting} holds for a subclass of neural networks containing arbitrarily accurate approximations of the recovery functions in $H_\rho^{1,2}(Q_T)$, then, by Remark~\ref{rem:fb_rates}, the residual, terminal and Hamiltonian minimization errors can simultaneously be made arbitrarily small.

\begin{remark}[Quantitative consistency via recovery sequences]
	\label{rem:pinn_visc_consistency_rate}
	Suppose that the recovery sequence satisfies
	\begin{equation*}
		\Vert \mathcal{R}(u_k) \Vert_{L^2_\rho(Q_T)} + \Vert u_k(T)-g \Vert_{L^2_\rho(\mathbb{R}^d)}
		\leq C_{\mathrm{rec}}k^{-\alpha}
	\end{equation*}
	for all $k \in \mathbb{N}$ and some $C_{\mathrm{rec}},\alpha > 0$. Moreover, suppose that, for every $N,k \in \mathbb{N}$, there exists a neural network $u^{\theta_{N,k}}$ with $\theta_{N,k} \in \Theta_N$ satisfying
	\begin{equation*}
		\Vert u^{\theta_{N,k}}-u_k \Vert_{H_\rho^{1,2}(Q_T)}
		\leq C_{\mathrm{NN}}k^\beta N^{-s}
	\end{equation*}
	for some $C_{\mathrm{NN}},s>0$ and $\beta\geq 0$, independent of $N$ and $k$. Such estimates may follow from quantitative Barron norm bounds on the recovery sequence. If Assumption~\ref{ass:fb_splitting} holds for the corresponding networks and the Hamiltonian minimization errors satisfy $\Delta_\ell(\theta_{N,k})=\mathcal{O}(\ell^{-r})$ for some $r>0$, uniformly in $N$ and $k$, then
	\begin{equation*}
		\Vert \mathcal{R}_\ell^{\mathrm{FB}}(u^{\theta_{N,k}}) \Vert_{L^2_\rho(Q_T)}
		+\Vert u^{\theta_{N,k}}(T)-g \Vert_{L^2_\rho(\mathbb{R}^d)}
		= \mathcal{O}(k^{-\alpha}+k^\beta N^{-s}+\ell^{-r}).
	\end{equation*}
	Similarly, under geometric convergence of the Hamiltonian minimization errors, i.e., $\Delta_\ell(\theta_{N,k}) = \mathcal{O}(\varrho^\ell)$ for some $\varrho \in (0,1)$ uniformly in $N$ and $k$, the corresponding consistency error is of order $\mathcal{O}(k^{-\alpha}+k^\beta N^{-s}+\varrho^\ell)$.
\end{remark}

\section{Stability}
\label{sec:stab}

Having established consistency of PINN approximations, we now derive $L^2$-stability estimates that bound the approximation error in terms of the residual, terminal and Hamiltonian minimization errors. These estimates ensure that consistent PINN approximations converge to the solution of~\eqref{eq:HJB} under suitable ellipticity and regularity assumptions. As in Section~\ref{sec:cons}, we first consider classical solutions and subsequently extend the results to viscosity solutions via recovery sequences.

\subsection{Classical solutions}

First, we establish $L^2$-stability under uniform ellipticity and additional regularity assumptions on the weight function.

\begin{assumption}
	\label{ass:weighted_stability}
	Let Assumption~\ref{ass:weighted_consistency} and the following conditions hold:
	\begin{enumerate}
		\item \label{ass:weighted_stability1} There exists some $\lambda > 0$ such that
		\begin{equation*}
			\lambda I_d \leq \Sigma^a(t,x),
		\end{equation*}
		for all $(t,x,a) \in [0,T] \times \mathbb{R}^d \times A$.
		\item \label{ass:weighted_stability2} The weight function $\rho$ belongs to $C^1(\mathbb{R}^d;(0,\infty))$ and satisfies
		\begin{equation*}
			\Vert D_x \log \rho \Vert_\infty \leq M_\rho
		\end{equation*}
		for some $M_\rho \geq 0$, e.g., $\rho(x):=\frac{\Gamma(q)}{\pi^{d/2}\Gamma(q-d/2)}(1+\vert x\vert^2)^{-q}$ with $q>d/2$.
	\end{enumerate}
\end{assumption}

Let Assumption~\ref{ass:weighted_stability} hold and fix $v,z \in H_\rho^{1,2}(Q_T)$. By compactness of $A$ and continuity of the coefficients, there exist measurable minimizers $a_v,a_z: Q_T \rightarrow A$ of the Hamiltonian at $(D_x v,D_x^2 v)$ and $(D_x z,D_x^2 z)$, respectively. Setting $w := v-z$ and $\Delta H := H(\cdot,\cdot,D_x v,D_x^2 v) - H(\cdot,\cdot,D_x z,D_x^2 z)$, we obtain
\begin{equation*}
	b^{a_v} \cdot D_x w + \tfrac{1}{2} \Sigma^{a_v}:D_x^2 w
	\leq \Delta H
	\leq b^{a_z} \cdot D_x w + \tfrac{1}{2} \Sigma^{a_z}:D_x^2 w.
\end{equation*}
Hence, there exists a measurable function $\gamma:Q_T \rightarrow [0,1]$ such that
\begin{equation*}
	\widehat{b} := \gamma b^{a_z} + (1-\gamma)b^{a_v}, \qquad
	\widehat{\Sigma} := \gamma \Sigma^{a_z} + (1-\gamma)\Sigma^{a_v}
\end{equation*}
satisfy
\begin{equation}
	\label{eq:hamiltonian_linearization}
	\Delta H = \widehat{b} \cdot D_x w + \frac{1}{2} \widehat{\Sigma}:D_x^2 w
\end{equation}
a.e.~on $Q_T$. More generally, any pair of measurable functions $(\widehat{b},\widehat{\Sigma})$ satisfying~\eqref{eq:hamiltonian_linearization}, $\Vert \widehat{b} \Vert_\infty \leq B := \sup_{a \in A} \Vert b^a \Vert_\infty$ and $\lambda I_d \leq \widehat{\Sigma} \leq \Lambda I_d$ is called a \emph{linearization of the Hamiltonian (between $v$ and $z$)}. The following stability result requires additional regularity of the effective diffusion matrix $\widehat{\Sigma}$.

\begin{theorem}[$L^2$-stability]
	\label{thm:weighted_stability}
	Let Assumption~\ref{ass:weighted_stability} hold and let $v,z \in H_\rho^{1,2}(Q_T)$. Suppose that there exists a linearization $(\widehat{b},\widehat{\Sigma})$ of the Hamiltonian between $v$ and $z$ such that
	\begin{equation}
		\label{eq:linearization_condition}
		\Vert \operatorname{div}_x \widehat{\Sigma} \Vert_\infty \leq D
	\end{equation}
	for some $D \geq 0$. Then, we have
	\begin{equation*}
		\Vert v-z \Vert_{L^2_\rho(Q_T)} \leq C_{\mathrm{stab}} \left( \Vert \mathcal{R}(v)-\mathcal{R}(z) \Vert_{L^2_\rho(Q_T)} + \Vert v(T)-z(T) \Vert_{L^2_\rho(\mathbb{R}^d)} \right),
	\end{equation*}
	where $C_{\mathrm{stab}} := \max(1,\sqrt{T})\exp\big( \frac{T}{2} \big( 1 + \frac{(2B+D+\Lambda M_\rho)^2}{4\lambda} \big) \big)$.
\end{theorem}
\begin{proof}
	Let $w := v-z$ and $h := \mathcal{R}(v)-\mathcal{R}(z)$. By~\eqref{eq:hamiltonian_linearization}, we have
	\begin{equation}
		\label{eq:linearized_hjb}
		\partial_t w + \widehat{b} \cdot D_x w + \frac{1}{2} \widehat{\Sigma}:D_x^2 w = h.
	\end{equation}
	Since $w \in H_\rho^{1,2}(Q_T) \hookrightarrow H^1(0,T;L^2_\rho(\mathbb{R}^d))$, the map $t \mapsto \Vert w(t) \Vert_{L^2_\rho(\mathbb{R}^d)}^2$ is absolutely continuous. Multiplying~\eqref{eq:linearized_hjb} by $w(t) \rho$, integrating over $\mathbb{R}^d$ and applying integration by parts (justified by smooth approximation and compactly supported cutoffs under the given regularity and integrability assumptions), we obtain
	\begin{equation*}
		\begin{aligned}
			\frac{1}{2} \frac{\ud}{\ud t} \Vert w(t) \Vert_{L^2_\rho(\mathbb{R}^d)}^2
			& = \int_{\mathbb{R}^d} w(t) \left( h(t) - \widehat{b} \cdot D_x w(t) - \frac{1}{2} \widehat{\Sigma}:D_x^2 w(t) \right) \rho \, \ud x\\
			& = \int_{\mathbb{R}^d} w(t) h(t) \rho \, \ud x
			+ \frac{1}{2} \int_{\mathbb{R}^d} D_x w(t)^\top \widehat{\Sigma} D_x w(t) \rho \, \ud x\\
			& \qquad - \int_{\mathbb{R}^d} w(t) \left( \widehat{b} - \frac{1}{2} \operatorname{div}_x \widehat{\Sigma} - \frac{1}{2} \widehat{\Sigma} D_x \log \rho \right) \cdot D_x w(t) \rho \, \ud x,
		\end{aligned}
	\end{equation*}
	for a.e.~$t \in (0,T)$. For $K := B + \frac{1}{2} D + \frac{1}{2} \Lambda M_\rho$, uniform ellipticity, the Cauchy--Schwarz inequality and Young's inequality yield
	\begin{equation*}
		\begin{aligned}
			\frac{1}{2} \frac{\ud}{\ud t} \Vert w(t) \Vert_{L^2_\rho(\mathbb{R}^d)}^2
			& \geq - \Vert w(t) \Vert_{L^2_\rho(\mathbb{R}^d)} \Vert h(t) \Vert_{L^2_\rho(\mathbb{R}^d)} + \frac{\lambda}{2} \Vert D_x w(t) \Vert_{L^2_\rho(\mathbb{R}^d)}^2\\
			& \qquad - K \Vert w(t) \Vert_{L^2_\rho(\mathbb{R}^d)} \Vert D_x w(t) \Vert_{L^2_\rho(\mathbb{R}^d)}\\
			& \geq - \frac{1}{2} \left( 1 + \frac{K^2}{\lambda} \right) \Vert w(t) \Vert_{L^2_\rho(\mathbb{R}^d)}^2 - \frac{1}{2} \Vert h(t) \Vert_{L^2_\rho(\mathbb{R}^d)}^2.
		\end{aligned}
	\end{equation*}
	For $C := 1+K^2/\lambda$, we apply Gronwall's inequality backward from $T$ to obtain
	\begin{equation*}
		\Vert w(t) \Vert_{L^2_\rho(\mathbb{R}^d)}^2 \leq e^{C(T-t)} \Vert w(T) \Vert_{L^2_\rho(\mathbb{R}^d)}^2 + \int_t^T e^{C(s-t)} \Vert h(s) \Vert_{L^2_\rho(\mathbb{R}^d)}^2 \, \ud s.
	\end{equation*}
	Averaging over $t \in [0,T]$ with respect to $T^{-1} \ud t$ yields
	\begin{equation*}
		\Vert w \Vert_{L^2_\rho(Q_T)}^2 \leq e^{CT} \left( \Vert w(T) \Vert_{L^2_\rho(\mathbb{R}^d)}^2 + T \Vert h \Vert_{L^2_\rho(Q_T)}^2 \right),
	\end{equation*}
	which completes the proof.
\end{proof}

Theorem~\ref{thm:weighted_stability} yields the following PINN stability result, also accounting for the error arising from approximate Hamiltonian minimization.

\begin{corollary}[PINN stability for classical solutions]
	\label{cor:pinn_stability_fb}
	Let Assumptions~\ref{ass:class_sol} and~\ref{ass:weighted_stability} hold and let $u$ be the classical solution of~\eqref{eq:HJB}. Then, for every PINN approximation $u^\theta \in H_\rho^{1,2}(Q_T)$ for which the linearization condition~\eqref{eq:linearization_condition} holds between $u^\theta$ and $u$, we have
	\begin{equation*}
		\Vert u^\theta-u \Vert_{L^2_\rho(Q_T)} \leq C_{\mathrm{stab}} \left( \Vert \mathcal{R}(u^\theta) \Vert_{L^2_\rho(Q_T)} + \Vert u^\theta(T)-g \Vert_{L^2_\rho(\mathbb{R}^d)} \right).
	\end{equation*}
	If, moreover, Assumption~\ref{ass:fb_splitting} holds for $u^\theta$, then, for every $\ell \in \mathbb{N}_0$, we have
	\begin{equation*}
		\Vert u^\theta-u \Vert_{L^2_\rho(Q_T)} \leq C_{\mathrm{stab}} \left( \Vert \mathcal{R}_\ell^{\mathrm{FB}}(u^\theta) \Vert_{L^2_\rho(Q_T)} + \Vert u^\theta(T)-g \Vert_{L^2_\rho(\mathbb{R}^d)} + \Delta_\ell(\theta) \right).
	\end{equation*}
	In particular, if the Hamiltonian minimization error satisfies~\eqref{eq:pinn_fb_value_error}, then
	\begin{equation*}
		\Vert u^\theta-u \Vert_{L^2_\rho(Q_T)} \leq C_{\mathrm{stab}} \left( \Vert \mathcal{R}_\ell^{\mathrm{FB}}(u^\theta) \Vert_{L^2_\rho(Q_T)} + \Vert u^\theta(T)-g \Vert_{L^2_\rho(\mathbb{R}^d)} + \delta_\ell \right).
	\end{equation*}
\end{corollary}
\begin{proof}
	By Theorem~\ref{thm:class_sol}, we have $u \in C_b^{1,2}([0,T] \times \mathbb{R}^d) \subseteq H_\rho^{1,2}(Q_T)$. Since $\mathcal{R}(u) = 0$ and $u(T) = g$, the first estimate follows from Theorem~\ref{thm:weighted_stability}. Under Assumption~\ref{ass:fb_splitting}, Remark~\ref{rem:fb_rates} ensures that $\Delta_\ell(\theta) < \infty$. The second estimate follows from~\eqref{eq:pinn_fb_residual_difference} and the triangle inequality, while the last estimate follows from $\Delta_\ell(\theta) \leq \delta_\ell$.
\end{proof}

\begin{remark}[Sufficient conditions for PINN stability]
	\label{rem:admissible_settings}
	We distinguish two settings in which the linearization condition~\eqref{eq:linearization_condition} can be verified.
	\begin{enumerate}
		\item\label{case:independent} \emph{Control-independent diffusion.} If $\Sigma^a = \overline{\Sigma}$ for all $a \in A$, then we may choose $\widehat{\Sigma} = \overline{\Sigma}$, independently of $v$ and $z$. Hence, it suffices that $\Vert \operatorname{div}_x \overline{\Sigma} \Vert_\infty < \infty$, as ensured by Assumption~\ref{ass:class_sol}~\ref{ass:class_sol1}.
		\item\label{case:dependent} \emph{Control-dependent diffusion.} For the control-affine diffusion matrices and quadratic costs considered in Appendix~\ref{app:controlled_diffusion}, the linearization condition~\eqref{eq:linearization_condition} can be verified uniformly over the constrained approximation class $\mathcal{N}_M$ under the conditions specified therein. In particular, the corresponding stability constant $C_{\mathrm{stab}}$ is independent of the network width.
	\end{enumerate}
	Note that the linearization condition~\eqref{eq:linearization_condition} concerns the exact Hamiltonian, even when the HJB residual is evaluated via FB splitting. In particular, approximate Hamiltonian minimization does not require additional spatial regularity of the FB iterates or their associated diffusion matrices.
\end{remark}

\subsection{Viscosity solutions}

As in Section~\ref{sec:cons}, we use the recovery sequence from Assumption~\ref{ass:recovery} to extend the stability results to viscosity solutions.

\begin{theorem}[$L^2$-stability for viscosity solutions]
	\label{thm:visc_stability}
	Let Assumptions~\ref{ass:weighted_stability} and~\ref{ass:recovery} hold. Then, for every $z \in H_\rho^{1,2}(Q_T)$ for which the linearization condition~\eqref{eq:linearization_condition} holds between $z$ and $u_k$ with a constant $D$ independent of $k \in \mathbb{N}$, we have
	\begin{equation*}
		\Vert u-z \Vert_{L^2_\rho(Q_T)} \leq C_{\mathrm{stab}} \left( \Vert \mathcal{R}(z) \Vert_{L^2_\rho(Q_T)} + \Vert z(T)-g \Vert_{L^2_\rho(\mathbb{R}^d)} \right).
	\end{equation*}
\end{theorem}
\begin{proof}
	By the triangle inequality and Theorem~\ref{thm:weighted_stability}, we obtain
	\begin{equation*}
		\begin{aligned}
			& \Vert u-z \Vert_{L^2_\rho(Q_T)} \leq \Vert u-u_k \Vert_{L^2_\rho(Q_T)} + \Vert u_k-z \Vert_{L^2_\rho(Q_T)}\\
			& \leq \Vert u-u_k \Vert_{L^2_\rho(Q_T)} + C_{\mathrm{stab}} \left( \Vert \mathcal{R}(z)-\mathcal{R}(u_k) \Vert_{L^2_\rho(Q_T)} + \Vert z(T)-u_k(T) \Vert_{L^2_\rho(\mathbb{R}^d)} \right).
		\end{aligned}
	\end{equation*}
	Since $C_{\mathrm{stab}}$ is independent of $k$, letting $k \rightarrow \infty$ and using Assumption~\ref{ass:recovery} completes the proof.
\end{proof}

\begin{corollary}[PINN stability for viscosity solutions]
	\label{cor:pinn_stability}
	Let Assumptions~\ref{ass:weighted_stability} and~\ref{ass:recovery} hold. Then, for every PINN approximation $u^\theta \in H_\rho^{1,2}(Q_T)$ for which the linearization condition~\eqref{eq:linearization_condition} holds between $u^\theta$ and $u_k$ with a constant $D$ independent of $k \in \mathbb{N}$, we have
	\begin{equation*}
		\Vert u^\theta-u \Vert_{L^2_\rho(Q_T)} \leq C_{\mathrm{stab}} \left( \Vert \mathcal{R}(u^\theta) \Vert_{L^2_\rho(Q_T)} + \Vert u^\theta(T)-g \Vert_{L^2_\rho(\mathbb{R}^d)} \right).
	\end{equation*}
	If, moreover, Assumption~\ref{ass:fb_splitting} holds for $u^\theta$, then for every $\ell \in \mathbb{N}_0$, we have
	\begin{equation*}
		\Vert u^\theta-u \Vert_{L^2_\rho(Q_T)} \leq C_{\mathrm{stab}} \left( \Vert \mathcal{R}_\ell^{\mathrm{FB}}(u^\theta) \Vert_{L^2_\rho(Q_T)} + \Vert u^\theta(T)-g \Vert_{L^2_\rho(\mathbb{R}^d)} + \Delta_\ell(\theta) \right).
	\end{equation*}
	In particular, if the Hamiltonian minimization error satisfies~\eqref{eq:pinn_fb_value_error}, then
	\begin{equation*}
		\Vert u^\theta-u \Vert_{L^2_\rho(Q_T)} \leq C_{\mathrm{stab}} \left( \Vert \mathcal{R}_\ell^{\mathrm{FB}}(u^\theta) \Vert_{L^2_\rho(Q_T)} + \Vert u^\theta(T)-g \Vert_{L^2_\rho(\mathbb{R}^d)} + \delta_\ell \right).
	\end{equation*}
\end{corollary}
\begin{proof}
	The first estimate follows from Theorem~\ref{thm:visc_stability} with $z = u^\theta$. The remaining estimates follow as in the proof of Corollary~\ref{cor:pinn_stability_fb}.
\end{proof}

The following result verifies Assumption~\ref{ass:recovery} for control-independent diffusion matrices, establishing PINN consistency and stability for the unique viscosity solution of Theorem~\ref{thm:ex_uniq} under additional regularity and uniform ellipticity assumptions.

\begin{proposition}[Recovery sequence by mollification]
	\label{prop:mollification}
	Let Assumptions~\ref{ass:ex_uniq} and~\ref{ass:weighted_stability} hold and suppose that $\Sigma^a = \overline{\Sigma}$ for all $a \in A$, where $\overline{\Sigma}$ satisfies the regularity conditions of Assumption~\ref{ass:class_sol}~\ref{ass:class_sol1}. Then, the unique bounded uniformly continuous viscosity solution $u$ of~\eqref{eq:HJB} admits a recovery sequence satisfying Assumption~\ref{ass:recovery}. Condition~\eqref{eq:linearization_condition} holds between every $z \in H_\rho^{1,2}(Q_T)$ and $u_k$, with $D := \Vert \operatorname{div}_x \overline{\Sigma} \Vert_\infty$ independent of $z$ and $k$.
\end{proposition}
\begin{proof}
	See Appendix~\ref{app:mollification}.
\end{proof}

Let $(u^{\theta_N})_{N \in \mathbb{N}}$ be a sequence of PINN approximations satisfying the hypotheses of Corollary~\ref{cor:pinn_stability_fb} or Corollary~\ref{cor:pinn_stability}, with a stability constant $C_{\mathrm{stab}}$ independent of $N$. Moreover, suppose that Assumption~\ref{ass:fb_splitting} holds for every $u^{\theta_N}$. If there exists a sequence $(\ell_N)_{N \in \mathbb{N}} \subseteq \mathbb{N}_0$ such that
\begin{equation*}
	\lim_{N \rightarrow \infty} \left( \Vert \mathcal{R}_{\ell_N}^{\mathrm{FB}}(u^{\theta_N}) \Vert_{L^2_\rho(Q_T)} + \Vert u^{\theta_N}(T)-g \Vert_{L^2_\rho(\mathbb{R}^d)} + \Delta_{\ell_N}(\theta_N) \right) = 0,
\end{equation*}
then
\begin{equation*}
	\lim_{N \rightarrow \infty} \Vert u^{\theta_N}-u \Vert_{L^2_\rho(Q_T)} = 0.
\end{equation*}
Corollaries~\ref{cor:pinn_consistency_classical} and~\ref{cor:pinn_consistency}, together with Remark~\ref{rem:fb_rates}, ensure the existence of consistent PINN approximations under suitable compatibility conditions between the approximating network class and the FB splitting and linearization conditions. Quantitative residual and terminal error bounds yield corresponding convergence rates in $L^2_\rho(Q_T)$ whenever the stability hypotheses hold uniformly over the approximants. For instance, if
\begin{equation*}
	\Vert \mathcal{R}(u^{\theta_N}) \Vert_{L^2_\rho(Q_T)} + \Vert u^{\theta_N}(T)-g \Vert_{L^2_\rho(\mathbb{R}^d)} = \mathcal{O}(N^{-s}), \qquad
	\Delta_\ell(\theta_N) = \mathcal{O}(\ell^{-r})
\end{equation*}
for some $s,r > 0$, with the second estimate uniform in $N$, then
\begin{equation*}
	\Vert \mathcal{R}_\ell^{\mathrm{FB}}(u^{\theta_N}) \Vert_{L^2_\rho(Q_T)} + \Vert u^{\theta_N}(T)-g \Vert_{L^2_\rho(\mathbb{R}^d)} + \Delta_\ell(\theta_N)
	= \mathcal{O}(N^{-s}+\ell^{-r}).
\end{equation*}
Consequently, choosing $\ell_N \geq N^{s/r}$ preserves the rate $\mathcal{O}(N^{-s})$ in the FB stability bound. The exact residual estimate already gives $\Vert u^{\theta_N}-u \Vert_{L^2_\rho(Q_T)} = \mathcal{O}(N^{-s})$, independently of the number of FB iterations.

The unconstrained quadratic model of Corollary~\ref{cor:pinn_barron_rate} lies outside the compact-control setting of Theorem~\ref{thm:weighted_stability}, although its $L^2_\rho(Q_T)$ approximation rate follows directly from the $H_\rho^{1,2}(Q_T)$ estimate. If $\rho$ satisfies Assumption~\ref{ass:weighted_stability}%
~\ref{ass:weighted_stability2} and the gradients of the approximants $v$ are uniformly bounded, the linearization
\[
	\widehat{b}=b+S(D_xv+D_xu),\qquad \widehat\Sigma=\overline\Sigma
\]
allows us to apply the energy argument of Theorem~\ref{thm:weighted_stability} with $D=0$ and a uniform bound on $\Vert\widehat{b} \Vert_\infty$. The $L^4_\rho$ gradient bounds from Appendix~\ref{app:pinn_barron_rate} alone are insufficient.

\section{Biased stochastic gradient descent}
\label{sec:SGD}

While the preceding consistency and stability results establish the existence and convergence of accurate PINN approximations under suitable assumptions, they do not address their numerical implementation. In this section, we combine FB splitting for Hamiltonian minimization with stochastic gradient descent (SGD) for PINN training. We quantify the bias arising from approximate Hamiltonian minimization and combine the resulting optimization estimate with generalization, consistency and stability estimates to obtain a bound on the total PINN error.

Throughout this section, we choose $\Theta_N \subseteq \mathbb{R}^{p_N}$ such that the residual and terminal mismatch admit jointly measurable, square-integrable versions under their respective sampling laws and the derivatives entering the empirical gradients exist at the evaluation points. We take $\mathcal{U}_N\subseteq\Theta_N$ and assume measurability of all data-dependent parameter regions, infima and suprema.

For $N \in \mathbb{N}$ and a parameter $\chi > 0$, we define the \emph{theoretical PINN loss} by
\begin{equation}
	\label{eq:pinn_loss}
	\mathcal{L}_N(\theta) := \frac{1}{2} \left( \Vert \mathcal{R}(u^\theta) \Vert_{L^2_\rho(Q_T)}^2 + \chi \Vert u^\theta(T)-g \Vert_{L^2_\rho(\mathbb{R}^d)}^2 \right), \quad \theta \in \Theta_N.
\end{equation}
For $M := (M_0,M_1) \in \mathbb{N}^2$, let $Z_1,\ldots,Z_{M_0}$ and $Y_1,\ldots,Y_{M_1}$ be i.i.d. samples from the probability measures $\frac{1}{T}\rho(x) \, \ud t \, \ud x$ on $Q_T$ and $\rho(x) \, \ud x$ on $\mathbb{R}^d$, respectively, with the two samples independent of each other. We define the \emph{empirical PINN loss} by
\begin{equation}
	\label{eq:pinn_empirical_loss}
	\mathcal{L}_{N,M}(\theta) := \frac{1}{2M_0} \sum_{m=1}^{M_0} \vert \mathcal{R}(u^\theta)(Z_m) \vert^2 + \frac{\chi}{2M_1} \sum_{m=1}^{M_1} \vert u^\theta(T,Y_m)-g(Y_m) \vert^2, \quad \theta \in \Theta_N.
\end{equation}
In particular, $\mathbb{E}[\mathcal{L}_{N,M}(\theta)] = \mathcal{L}_N(\theta)$ for any fixed $\theta\in\Theta_N$. For a prescribed parameter region $\mathcal{U}_N \subseteq \Theta_N$, we consider the SGD iteration
\begin{equation}
	\label{eq:pinn_sgd}
	\theta_{k+1} := \theta_k-\eta_k G_k, \qquad k \in \mathbb{N}_0,
\end{equation}
where $\eta_k > 0$ denotes the step size and $G_k$ approximates $\nabla_\theta \mathcal{L}_{N,M}(\theta_k)$ using the FB iterates introduced in Section~\ref{sec:cons}.

\subsection{Gradient approximation via FB splitting}

Assuming that the relevant mixed parameter and space-time derivatives exist and are continuous, we define the parameter gradient of the residual before Hamiltonian minimization by
\begin{equation*}
	q_\theta(z,a) := \partial_t \nabla_\theta u^\theta(z) + b^a(z) \cdot D_x \nabla_\theta u^\theta(z) + \frac{1}{2} \Sigma^a(z):D_x^2 \nabla_\theta u^\theta(z).
\end{equation*}
For a non-empty closed set $A$, under the usual Danskin conditions, including uniqueness of the Hamiltonian minimizer $a_\theta^\star(z)$, joint continuity of $h_\theta(z,a)$ and its parameter derivatives in $(\theta,a)$, and local uniform level-boundedness in the control variable on a parameter neighborhood, we have
\begin{equation*}
	\nabla_\theta \mathcal{R}(u^\theta)(z) = q_\theta(z,a_\theta^\star(z)).
\end{equation*}
Hence,
\begin{equation}
	\label{eq:pinn_empirical_gradient}
	\begin{aligned}
		\nabla_\theta \mathcal{L}_{N,M}(\theta)
		& = \frac{1}{M_0} \sum_{m=1}^{M_0} \mathcal{R}(u^\theta)(Z_m) q_\theta(Z_m,a_\theta^\star(Z_m))\\
		& \qquad + \frac{\chi}{M_1} \sum_{m=1}^{M_1} (u^\theta(T,Y_m)-g(Y_m)) \nabla_\theta u^\theta(T,Y_m).
	\end{aligned}
\end{equation}
For mini-batch sizes $B := (B_0,B_1) \in \mathbb{N}^2$, let $I_{k,j}^{(i)}$, $j \in \lbrace 1,\ldots,B_i \rbrace$, $i \in \lbrace 0,1 \rbrace$, be conditionally independent, uniformly distributed indices in $\lbrace 1,\ldots,M_i \rbrace$, sampled independently of the initialization and previous mini-batches conditional on the training samples. Replacing the exact Hamiltonian minimizers by their FB approximations from~\eqref{eq:pinn_fb_iteration}, the exact residual by~\eqref{eq:pinn_fb_residual} and the sample averages by mini-batch averages, we define
\begin{equation}
	\label{eq:pinn_fb_gradient}
	\begin{aligned}
		G_k & := \frac{1}{B_0} \sum_{j=1}^{B_0} \mathcal{R}_\ell^{\mathrm{FB}}(u^{\theta_k})(Z_{I_{k,j}^{(0)}}) q_{\theta_k}\big(Z_{I_{k,j}^{(0)}},a_{\theta_k,\ell}^{\mathrm{FB}}(Z_{I_{k,j}^{(0)}})\big)\\
		& \qquad + \frac{\chi}{B_1} \sum_{j=1}^{B_1} (u^{\theta_k}(T,Y_{I_{k,j}^{(1)}})-g(Y_{I_{k,j}^{(1)}})) \nabla_\theta u^{\theta_k}(T,Y_{I_{k,j}^{(1)}}).
	\end{aligned}
\end{equation}
Thus, the FB iterates are treated as fixed when evaluating the parameter derivatives, avoiding differentiation through the inner iterations. The resulting estimator uses an inexact envelope gradient and need not coincide with the gradient of the loss formed using the approximate FB residual.

To quantify the resulting bias, we strengthen the conditions of Assumption~\ref{ass:fb_splitting}.

\begin{assumption}
	\label{ass:pinn_fb}
	Let Assumption~\ref{ass:fb_splitting} and the above Danskin conditions hold for any $\theta \in \mathcal{U}_N$ at the considered collocation points. Suppose that the Hamiltonian minimizers and FB iterates are measurable in $(\theta,z)$ and that $L_F > 0$ can be chosen uniformly over $\theta \in \mathcal{U}_N$ and the collocation points.
	
	Fix $0 < \gamma < 2/L_F$ and a measurable initialization $a_{\theta,0}^{\mathrm{FB}}(z) \in A$. Suppose that there exist constants $C_q,C_R \geq 0$ and sequences $(\delta_\ell)_\ell, (\widetilde{\delta}_\ell)_\ell \geq 0$ such that, uniformly for $\theta \in \mathcal{U}_N$, $m \in \lbrace 1,\ldots,M_0 \rbrace$ and the considered values of $\ell$, it holds that
	\begin{equation*}
		\begin{aligned}
			\vert q_\theta(Z_m,a_{\theta,\ell}^{\mathrm{FB}}(Z_m)) \vert & \leq C_q,\\
			\vert \mathcal{R}(u^\theta)(Z_m) \vert & \leq C_R,\\
			0 \leq h_\theta(Z_m,a_{\theta,\ell}^{\mathrm{FB}}(Z_m))-h_\theta(Z_m,a_\theta^\star(Z_m)) & \leq \delta_\ell,\\
			\vert q_\theta(Z_m,a_{\theta,\ell}^{\mathrm{FB}}(Z_m))-q_\theta(Z_m,a_\theta^\star(Z_m)) \vert & \leq \widetilde{\delta}_\ell.
		\end{aligned}
	\end{equation*}
\end{assumption}

In contrast to~\eqref{eq:pinn_fb_value_error}, the Hamiltonian value error bound in Assumption~\ref{ass:pinn_fb} is only required at the collocation points, but uniformly over $\theta \in \mathcal{U}_N$. The additional error $\widetilde{\delta}_\ell$ accounts for the approximation of the envelope gradient.

\begin{remark}[Quadratic Hamiltonians]
    \label{rem:quad_ham}
	For $A = \mathbb{R}^m$ and $h_\theta(z,a) = c_{\theta,0}(z)+\frac{1}{2}\langle Q(z)a,a\rangle+\langle c_\theta(z),a\rangle$ with $0 < \mu \leq L$ and $\mu I_m \leq Q(z) \leq LI_m$, the splitting $F_{\theta,z}=h_\theta(z,\cdot)$, $G_{\theta,z}=0$ and $0<\gamma<2/L$ in Remark~\ref{rem:pinn_barron_fb_rate} yield
	\begin{equation*}
		\vert a_{\theta,\ell}^{\mathrm{FB}}(z)-a_\theta^\star(z) \vert
		\leq \varrho^\ell \vert a_{\theta,0}^{\mathrm{FB}}(z)-a_\theta^\star(z) \vert,
		\qquad \varrho := \max\lbrace \vert 1-\gamma\mu \vert,\vert 1-\gamma L \vert \rbrace < 1.
	\end{equation*}
	With uniformly bounded initial control errors and a uniformly Lipschitz dependence of $q_\theta(z,\cdot)$ on $a$, the estimates therein yield $\delta_\ell = \mathcal{O}(\varrho^{2\ell})$ and $\widetilde{\delta}_\ell = \mathcal{O}(\varrho^\ell)$. For a non-empty, closed and convex set $A$, the choice $G_{\theta,z} = \iota_A$ yields projected gradient descent with the same control-error rate. Under a uniform local Lipschitz bound for $h_\theta$ on the region containing the iterates and minimizers, one obtains $\delta_\ell = \mathcal{O}(\varrho^\ell)$.
\end{remark}

\begin{remark}[Constrained and sparsity-promoting controls]
	Suppose that $b^a(z) = b_0(z)+b_1(z)a$, $\Sigma^a(z) = \Sigma_0(z)+\sum_{i=1}^m a_i \Sigma_i(z)$ and $f^a(z) = f_0(z)+\frac{1}{2}\langle Q(z)a,a\rangle+\lambda\vert a\vert_1$, where $0 < \mu \leq L$, $\mu I_m \leq Q(z) \leq LI_m$, $\lambda \geq 0$, $A = \prod_{i=1}^m [\underline{a}_i,\overline{a}_i] \subseteq \mathbb{R}^m$, $\vert a \vert_1 := \sum_{i=1}^m \vert a_i \vert$ and $\Sigma^a(z) \in \mathbb{S}^d_+$, for all $a \in A$. Writing $d_{\theta,i}(z) := (b_1(z)^\top D_x u^\theta(z))_i+\frac{1}{2}\Sigma_i(z):D_x^2 u^\theta(z)$, the splitting
	\begin{equation*}
		\begin{aligned}
			F_{\theta,z}(a) & = b_0(z) \cdot D_x u^\theta(z)+\frac{1}{2}\Sigma_0(z):D_x^2 u^\theta(z)+f_0(z)
			+\frac{1}{2}\langle Q(z)a,a\rangle+\langle d_\theta(z),a\rangle,\\
			G_{\theta,z}(a) & = \lambda\vert a\vert_1+\iota_A(a)
		\end{aligned}
	\end{equation*}
	yields $\prox_{\gamma G_{\theta,z}} = \Pi_A \circ S_{\gamma\lambda}$, where $S_\tau$ denotes the coordinatewise soft-thresholding operator given by $(S_\tau(a))_i := \operatorname{sgn}(a_i)\max\lbrace \vert a_i \vert-\tau,0 \rbrace$. By non-expansiveness of the proximal operator, the FB iteration is contractive with factor $\varrho$ from Remark~\ref{rem:quad_ham}. Thus, the splitting accommodates control-dependent diffusion, non-smooth penalties and control constraints, even when the Hamiltonian minimizer is not available in closed form. More generally, control-dependent diffusion need not yield an inner objective that is convex in $a$, so the splitting must always be verified.
\end{remark}

\begin{remark}[FB error estimates and stopping criterion]
	If $h_\theta(z,\cdot)$ is uniformly $\mu$-strongly convex on $A$ and $q_\theta(z,\cdot)$ is uniformly $L_q$-Lipschitz on $A$, one may choose
	\begin{equation*}
		\widetilde{\delta}_\ell := L_q\sqrt{\frac{2\delta_\ell}{\mu}}.
	\end{equation*}
	Indeed, strong convexity bounds the squared control error by $2\delta_\ell/\mu$, so the envelope gradient error can be controlled by the Hamiltonian value error alone. Moreover, whenever the FB map is contractive with factor $\varrho < 1$, its fixed-point residual gives the a posteriori estimate
	\begin{equation*}
		\vert a_{\theta,\ell}^{\mathrm{FB}}(z)-a_\theta^\star(z) \vert
		\leq \frac{\vert a_{\theta,\ell+1}^{\mathrm{FB}}(z)-a_{\theta,\ell}^{\mathrm{FB}}(z) \vert}{1-\varrho}.
	\end{equation*}
	Combined with local Lipschitz bounds for $h_\theta$ and $q_\theta$, this provides a computable stopping criterion without knowing $a_\theta^\star(z)$.
\end{remark}

Let $\mathcal{F}_k := \sigma(Z_1,\ldots,Z_{M_0},Y_1,\ldots,Y_{M_1},\theta_0,I_{r,j}^{(i)}: 0 \leq r < k,\, i \in \lbrace 0,1 \rbrace,\, 1 \leq j \leq B_i)$ denote the $\sigma$-algebra generated by the training samples, the initialization and the mini-batch indices up to iteration $k-1$, and fix a deterministic FB iteration count $\ell$. Whenever $\theta_k \in \mathcal{U}_N$, Assumption~\ref{ass:pinn_fb} and conditional unbiasedness of the separate mini-batch averages yield
\begin{equation}
	\label{eq:pinn_fb_bias}
	\Vert \mathbb{E}[G_k \vert \mathcal{F}_k]-\nabla_\theta \mathcal{L}_{N,M}(\theta_k) \Vert \leq C_q\delta_\ell+C_R\widetilde{\delta}_\ell =: \beta_\ell.
\end{equation}
The bound is conditional on the training samples and initialization. Its constants need not be uniform in $N$ or $M$. Neither the terminal weight nor the terminal batch introduces an additional bias.

\subsection{Convergence and approximation error}

We first establish convergence of biased SGD under a Polyak--\L{}ojasiewicz (PL) inequality and then relate the empirical optimization error to the HJB solution.

\begin{assumption}
	\label{ass:pinn_sgd}
	Let $\mathcal{U}_N \subseteq \Theta_N$ be convex, fixed conditional on the training samples and initialization, and contain the iterates of~\eqref{eq:pinn_sgd} almost surely. Conditional on the training samples and initialization, suppose that there exist constants $L_{N,M},\kappa_{N,M} > 0$ and $\zeta_{N,M,0},\zeta_{N,M,1} \geq 0$ such that
	\begin{enumerate}
		\item $\mathcal{L}_{N,M}$ has an $L_{N,M}$-Lipschitz continuous gradient on $\mathcal{U}_N$.
		\item The PL inequality
		\begin{equation}
			\label{eq:pinn_pl}
			\frac{1}{2} \Vert \nabla_\theta \mathcal{L}_{N,M}(\theta) \Vert^2 \geq \kappa_{N,M} \left( \mathcal{L}_{N,M}(\theta) - \mathcal{L}_{N,M,\mathcal{U}_N}^\star \right), \qquad \theta \in \mathcal{U}_N,
		\end{equation}
		holds, where $\mathcal{L}_{N,M,\mathcal{U}_N}^\star := \inf_{\theta \in \mathcal{U}_N}\mathcal{L}_{N,M}(\theta)$.
		\item The stochastic gradients satisfy
		\begin{equation*}
			\mathbb{E}\left[ \Vert G_k-\mathbb{E}[G_k\vert \mathcal{F}_k] \Vert^2 \big\vert \mathcal{F}_k \right] \leq \mathcal{V}_{N,M,B}, \qquad k \in \mathbb{N}_0,
		\end{equation*}
		where $\mathcal{V}_{N,M,B} := \frac{\zeta_{N,M,0}^2}{B_0}+\frac{\chi^2\zeta_{N,M,1}^2}{B_1}$.
	\end{enumerate}
\end{assumption}

\begin{remark}[Mini-batch variance]
	By conditional independence of the two mini-batches, the conditional variance of $G_k$ is the sum of the variances of its two contributions. Thus, the variance condition follows if the conditional variances of the unweighted single-sample interior and terminal gradient contributions are bounded by $\zeta_{N,M,0}^2$ and $\zeta_{N,M,1}^2$, respectively. The former bound concerns the inexact envelope gradient and may depend on $\ell$. If $\ell$ is varied, the corresponding dependence must be accounted for in the variance contribution.
\end{remark}

\begin{remark}[Empirical smoothness]
	Write $r_{N,M}(\theta)$ for the vector containing $M_0$ residuals $\sqrt{1/M_0} \, \mathcal{R}(u^\theta)(Z_m)$ and $M_1$ terminal errors $\sqrt{\chi/M_1}(u^\theta(T,Y_m)-g(Y_m))$. Then, $\mathcal{L}_{N,M}(\theta) = \frac{1}{2} \Vert r_{N,M}(\theta) \Vert^2$. We use the Jacobian $\nabla_\theta r_{N,M}$ with rows indexed by residual components and equip it with the operator norm. If $\Vert r_{N,M}(\theta) \Vert \leq C_r$, $\Vert \nabla_\theta r_{N,M}(\theta) \Vert \leq C_J$ and $\nabla_\theta r_{N,M}$ is $L_J$-Lipschitz on $\mathcal{U}_N$, then one may take $L_{N,M} = C_J^2+C_rL_J$. Such estimates hold locally for sufficiently smooth network parametrizations and suitably regular Hamiltonian minimizers, including in the case of control-dependent diffusion. For instance, activation functions with bounded derivatives up to order four provide the required mixed parameter and spatial derivative bounds on bounded parameter regions at fixed collocation points. If $G_{\theta,z}$ is independent of $\theta$, $F_{\theta,z}$ is uniformly $\mu$-strongly convex in $a$, and $\nabla_a F_{\theta,z}(a)$ is uniformly $L_{\theta a}$-Lipschitz in $\theta$, then
	\begin{equation*}
		\Vert a_\theta^\star(z)-a_\vartheta^\star(z)\Vert
		\leq \frac{L_{\theta a}}{\mu}\Vert\theta-\vartheta\Vert.
	\end{equation*}
	This yields local Lipschitz continuity of the residual Jacobian if $q_\theta(z,a)$ is locally Lipschitz in $(\theta,a)$ at the relevant points. For instance, the preceding network derivative bounds suffice if $b^a(z)$ and $\Sigma^a(z)$ are locally Lipschitz in $a$.
\end{remark}

\begin{remark}[Empirical PL inequality]
	With $J_{N,M}(\theta) := \nabla_\theta r_{N,M}(\theta)$, let the empirical neural tangent kernel (NTK) satisfy $J_{N,M}(\theta)J_{N,M}(\theta)^\top \geq \kappa_{N,M}I_{M_0+M_1}$ for all $\theta \in \mathcal{U}_N$. Then, we have
	\begin{equation*}
		\frac{1}{2} \Vert\nabla_\theta\mathcal{L}_{N,M}(\theta)\Vert^2
		=\frac{1}{2} \Vert J_{N,M}(\theta)^\top r_{N,M}(\theta)\Vert^2
		\geq \kappa_{N,M}\mathcal{L}_{N,M}(\theta),
	\end{equation*}
	and~\eqref{eq:pinn_pl} therefore holds. This sufficient condition is motivated by the overparameterized NTK regime $p_N \geq M_0+M_1$ (see \cite{jacot18,wang22,gao23} for related results, including PINNs). When terminal conditions are imposed exactly, the terminal rows vanish identically and must be omitted from this rank condition. Verifying this condition for non-linear HJB residuals and establishing compatibility of the parameter neighborhoods with PINN consistency remain separate requirements.
\end{remark}

\begin{remark}[Iterate confinement]
	Almost-sure confinement to $\mathcal{U}_N$ does not follow from PL alone. For example, let $\eta_k = \eta > 0$ for all $k \in \mathbb{N}_0$. Suppose that $\mathcal{U}_N = \overline B_R(\vartheta)$, $\nabla_\theta\mathcal{L}_{N,M}(\vartheta) = 0$ and the gradient is $L_{N,M}$-Lipschitz on this ball. Assume that, for some $\mu>0$ and $D\geq0$, it holds that
    \begin{equation*}
        \langle\nabla_\theta\mathcal{L}_{N,M}(\theta),\theta-\vartheta\rangle \geq \mu\Vert\theta-\vartheta\Vert^2,
        \qquad\Vert G_k-\nabla_\theta\mathcal{L}_{N,M}(\theta_k)\Vert \leq D\quad\text{a.s.},
    \end{equation*}
    for any $\theta\in\mathcal U_N$ and whenever $\theta_k\in\mathcal U_N$, respectively. Then, $\Vert\theta_{k+1}-\vartheta \Vert \leq q \Vert\theta_k-\vartheta \Vert+\eta D$, where $q = \sqrt{1-2\eta\mu+\eta^2L_{N,M}^2}$. Thus, $q < 1$ and $\eta D \leq (1-q)R$ ensure invariance, provided $\theta_0 \in \mathcal{U}_N$. Under smoothness, this radial monotonicity implies a PL inequality and fails on a neighborhood of an exactly interpolating point when $p_N > M_0+M_1$. At such a point, the empirical-loss Hessian equals $J_{N,M}^\top J_{N,M}$ and cannot be positive definite. Alternatively, confinement may be studied over a finite training horizon, but a high-probability confinement result requires stopped-process or exceptional-event analysis to recover an expectation estimate.
\end{remark}

We write $\mathbb{E}_{\mathrm{SGD}}[\, \cdot\,] := \mathbb{E}[ \, \cdot\, \vert \mathcal{F}_0]$ for expectation over the mini-batch indices, conditional on the training samples and initialization.

\begin{theorem}[Biased SGD convergence]
	\label{thm:pinn_biased_sgd}
	Let Assumptions~\ref{ass:pinn_fb} and~\ref{ass:pinn_sgd} hold, and let $\eta_k := \eta \in (0,\min\lbrace 1/L_{N,M},1/\kappa_{N,M}\rbrace]$ be fixed. Then, for every $K\in\mathbb N$, we have
	\begin{equation}
		\label{eq:pinn_sgd_rate}
		\begin{aligned}
			\mathbb{E}_{\mathrm{SGD}}\left[ \mathcal{L}_{N,M}(\theta_K) - \mathcal{L}_{N,M,\mathcal{U}_N}^\star \right] & \leq (1-\kappa_{N,M}\eta)^K \left( \mathcal{L}_{N,M}(\theta_0) - \mathcal{L}_{N,M,\mathcal{U}_N}^\star \right) \\
			& \qquad + \frac{\beta_\ell^2}{2\kappa_{N,M}} + \frac{L_{N,M}\eta\mathcal{V}_{N,M,B}}{2\kappa_{N,M}}.
		\end{aligned}
	\end{equation}
\end{theorem}
\begin{proof}
	Write $g_k := \nabla_\theta\mathcal{L}_{N,M}(\theta_k)$ and $b_k := \mathbb{E}[G_k\vert \mathcal{F}_k]-g_k$, where $\Vert b_k \Vert \leq \beta_\ell$ by~\eqref{eq:pinn_fb_bias}. Since $\mathcal{L}_{N,M}$ has an $L_{N,M}$-Lipschitz continuous gradient on the convex set $\mathcal{U}_N$ containing the iterates, it follows that
	\begin{equation*}
		\begin{aligned}
			\mathbb{E}[\mathcal{L}_{N,M}(\theta_{k+1}) \vert \mathcal{F}_k] & \leq \mathcal{L}_{N,M}(\theta_k)
			- \eta \langle g_k, g_k+b_k \rangle + \frac{L_{N,M}\eta^2}{2} \left( \Vert g_k+b_k\Vert^2 + \mathcal{V}_{N,M,B} \right)\\
			& \leq \mathcal{L}_{N,M}(\theta_k) - \frac{\eta}{2} \Vert g_k \Vert^2 + \frac{\eta}{2} \beta_\ell^2 + \frac{L_{N,M}\eta^2\mathcal{V}_{N,M,B}}{2},
		\end{aligned}
	\end{equation*}
	where the last inequality uses $-\langle g_k, g_k+b_k \rangle = -\frac{1}{2} \Vert g_k \Vert^2 -\frac{1}{2} \Vert g_k+b_k \Vert^2 + \frac{1}{2} \Vert b_k \Vert^2$ and $\eta \leq 1/L_{N,M}$. Applying~\eqref{eq:pinn_pl}, taking conditional expectations given $\mathcal{F}_0$ and iterating the resulting inequality yields~\eqref{eq:pinn_sgd_rate}.
\end{proof}

If $\delta_\ell= \mathcal{O}(\varrho^{2\ell})$ and $\widetilde\delta_\ell= \mathcal{O}(\varrho^\ell)$ for some $\varrho \in (0,1)$, as in the unconstrained quadratic example, then $\beta_\ell= \mathcal{O}(\varrho^\ell)$. Consequently, the FB bias contribution to the upper bound is $\mathcal{O}(\varrho^{2\ell})$. A natural inner stopping rule balances the FB bias and mini-batch variance contributions, that is, $\beta_\ell^2\lesssim L_{N,M}\eta\mathcal{V}_{N,M,B}$. When suitable uniform bounds are available, the preceding FB error estimates allow this condition to be assessed using successive inner iterates. For the upper bound in~\eqref{eq:pinn_sgd_rate} to vanish, it suffices (for bounded initial gaps) that $K\kappa_{N,M}\eta\to\infty$, $\beta_\ell^2/\kappa_{N,M}\to0$ and $L_{N,M}\eta\mathcal{V}_{N,M,B}/\kappa_{N,M}\to0$. Across runs, this may require decreasing $\eta$ and increasing $\ell$, accounting for the dependence of the constants on $N$ and $M$.

Next, we relate the empirical optimization error to the theoretical PINN loss. For $\delta \in (0,1)$, suppose that there exists some $\varepsilon_{N,M}(\delta) \geq 0$ such that, with probability at least $1-\delta$ over the training samples and initialization, we have
\begin{equation}
	\label{eq:pinn_generalization}
	\sup_{\theta \in \mathcal{U}_N} \vert \mathcal{L}_{N,M}(\theta) - \mathcal{L}_N(\theta) \vert \leq \varepsilon_{N,M}(\delta).
\end{equation}

\begin{remark}[Uniform generalization]
	Let $\ell_{\theta,0}(z) := \frac{1}{2}\vert \mathcal{R}(u^\theta)(z) \vert^2$ and $\ell_{\theta,1}(y) := \frac{\chi}{2}\vert u^\theta(T,y)-g(y) \vert^2$. Suppose that $\mathcal{U}_N \subseteq \overline{B}_R(\bar\theta) \subseteq \Theta_N$ for a deterministic ball and that, for $i \in \lbrace 0,1 \rbrace$, we have $0 \leq \ell_{\theta,i} \leq H_i$ and $\vert \ell_{\theta,i}-\ell_{\vartheta,i} \vert \leq L_{\mathrm{loss},i} \Vert \theta-\vartheta \Vert$ uniformly over $\theta,\vartheta \in \overline{B}_R(\bar\theta)$ and on a common set of full measure for the corresponding sampling law, with deterministic constants $H_i$ and $L_{\mathrm{loss},i}$. Covering numbers and Hoeffding's inequality, applied separately to both samples, yield, for each fixed $s>0$ and $\delta\in(0,1)$, with probability at least $1-\delta$,
	\begin{equation*}
		\sup_{\theta \in \mathcal{U}_N} \vert \mathcal{L}_{N,M}(\theta)-\mathcal{L}_N(\theta) \vert \leq 2s\sum_{i=0}^1 L_{\mathrm{loss},i} + \sum_{i=0}^1 H_i \sqrt{\frac{p_N\log(1+2R/s)+\log(4/\delta)}{2M_i}}.
	\end{equation*}
	On unbounded domains, even bounded activations may give unbounded parameter derivatives through factors of $x$. Tail, truncation or concentration estimates may therefore be needed, particularly for coefficients and costs of polynomial growth. The estimate also applies to data-dependent classes $\mathcal{U}_N$ contained in such a deterministic ball. Otherwise, alternative generalization bounds may be needed. Moreover, this dimension-based estimate need not vanish in the overparameterized regime $p_N \geq M_0+M_1$, as required by the full-row-rank NTK condition above when all rows are retained. Thus, these sufficient conditions alone do not ensure simultaneous trainability and generalization in this regime, where sharper complexity estimates may be needed. In particular, the confinement, PL and generalization conditions must be verified on compatible parameter regions.
\end{remark}

To convert the theoretical PINN loss into a solution error, we assume that the $L^2$-stability estimate
\begin{equation}
	\label{eq:pinn_sgd_stability}
	\Vert u^\theta-u \Vert_{L^2_\rho(Q_T)} \leq C_{\mathrm{stab}} \left( \Vert \mathcal{R}(u^\theta) \Vert_{L^2_\rho(Q_T)} + \Vert u^\theta(T)-g \Vert_{L^2_\rho(\mathbb{R}^d)} \right), \qquad \theta \in \mathcal{U}_N,
\end{equation}
holds with a constant $C_{\mathrm{stab}} > 0$ independent of $N$, $M$ and $\theta$. Sufficient conditions are given by Corollaries~\ref{cor:pinn_stability_fb} and~\ref{cor:pinn_stability}, provided that the corresponding linearization conditions hold uniformly over the considered parameter regions, network widths and, for viscosity solutions, the recovery sequence. Using the weighted Cauchy--Schwarz inequality
$(a+b)^2 \leq (1+\chi^{-1})(a^2+\chi b^2)$ for $a,b\geq0$, we obtain
\begin{equation}
	\label{eq:pinn_sgd_solution_error}
	\mathbb{E}_{\mathrm{SGD}}\left[ \Vert u^{\theta_K}-u \Vert_{L^2_\rho(Q_T)}^2 \right] \leq 2(1+\chi^{-1})C_{\mathrm{stab}}^2 \, \mathbb{E}_{\mathrm{SGD}}[\mathcal{L}_N(\theta_K)].
\end{equation}
Combining empirical optimization, generalization and stability yields the following.

\begin{corollary}[Total PINN approximation error]
	\label{cor:pinn_total_error}
	Let Assumptions~\ref{ass:pinn_fb} and~\ref{ass:pinn_sgd} hold, suppose that~\eqref{eq:pinn_sgd_stability} is satisfied, and let $\eta_k := \eta \in (0,\min\lbrace 1/L_{N,M},1/\kappa_{N,M}\rbrace]$ be fixed. Write $\mathcal{L}_{N,\mathcal{U}_N}^\star := \inf_{\theta \in \mathcal{U}_N}\mathcal{L}_N(\theta)$. On the event~\eqref{eq:pinn_generalization}, for each $K\in\mathbb N$ we have
	\begin{equation}
		\label{eq:pinn_total_error}
		\begin{aligned}
			& \mathbb{E}_{\mathrm{SGD}}\left[ \Vert u^{\theta_K} - u\Vert_{L^2_\rho(Q_T)}^2 \right] \\
			& \leq 2(1+\chi^{-1})C_{\mathrm{stab}}^2 \Bigg( \underbrace{\mathcal{L}_{N,\mathcal{U}_N}^\star}_{\text{PINN approximation}} + \underbrace{(1-\kappa_{N,M}\eta)^K \left(\mathcal{L}_{N,M}(\theta_0)-\mathcal{L}_{N,M,\mathcal{U}_N}^\star\right)}_{\text{SGD optimization}} \\
			& \qquad\qquad\qquad\qquad\qquad + \underbrace{\frac{\beta_\ell^2}{2\kappa_{N,M}}}_{\text{FB gradient bias}} + \underbrace{\frac{L_{N,M}\eta\mathcal{V}_{N,M,B}}{2\kappa_{N,M}}}_{\text{mini-batch variance}} + \underbrace{2\varepsilon_{N,M}(\delta)}_{\text{generalization}} \Bigg).
		\end{aligned}
	\end{equation}
\end{corollary}
\begin{proof}
	By~\eqref{eq:pinn_generalization}, $\mathcal{L}_N(\theta_K) \leq \mathcal{L}_{N,M}(\theta_K)+\varepsilon_{N,M}(\delta)$ and $\mathcal{L}_{N,M,\mathcal{U}_N}^\star \leq \mathcal{L}_{N,\mathcal{U}_N}^\star+\varepsilon_{N,M}(\delta)$. Combining these inequalities with Theorem~\ref{thm:pinn_biased_sgd} and~\eqref{eq:pinn_sgd_solution_error} completes the proof.
\end{proof}

If the restricted parameter regions contain the approximants of Corollary~\ref{cor:pinn_consistency_classical} or~\ref{cor:pinn_consistency} under the natural width embeddings, then $\mathcal{L}_{N,\mathcal{U}_N}^\star\to0$. Similarly, inclusion of the approximants of Corollary~\ref{cor:pinn_barron_rate} yields $\mathcal{L}_{N,\mathcal{U}_N}^\star=\mathcal O(N^{-1})$. Neither inclusion of these approximants nor uniform stability~\eqref{eq:pinn_sgd_stability} is automatic for NTK neighborhoods.

If all terms in~\eqref{eq:pinn_total_error} vanish in probability for suitable $M_0$, $M_1$, $K$, $B_0$, $B_1$, $\ell$ and $\eta$ (with $\chi>0$ fixed) and the generalization-event probabilities tend to one, then the conditional mean-square $L^2_\rho(Q_T)$ errors converge to zero in probability. Uniform integrability of these errors yields unconditional mean-square convergence.

\section{Numerical experiments}
\label{sec:numerical_experiments}

In this section, we present three numerical examples illustrating the performance of PINNs with forward-backward splitting.\footnote{All numerical experiments were implemented in Python using \texttt{PyTorch} on a MacBook Pro (Apple M4 Pro chip, 48 GB of unified memory). The source code is available at \url{https://github.com/ciprianisamuele/pinn-hjb}.} We consider a bounded drift-control problem with a Cole--Hopf solution, a uniformly elliptic equation with control-dependent diffusion, and a Black--Scholes--Barenblatt (BSB) equation with controlled volatility. The first example satisfies the hypotheses of Corollary~\ref{cor:pinn_stability_fb}, the second uses Theorem~\ref{thm:weighted_stability} and the constrained class of Appendix~\ref{app:controlled_diffusion}, and the third lies outside the uniform ellipticity framework.

For training, we replace the exact HJB residual in the empirical PINN loss of Section~\ref{sec:SGD} by its FB approximation and obtain
\begin{equation}
	\label{eq:pinn_training_loss}
	\mathcal{L}_{N,M}^{\mathrm{FB}}(\theta) := \frac{1}{2M_0}\sum_{m=1}^{M_0}|\mathcal{R}_{\ell}^{\mathrm{FB}}(u^\theta)(Z_m)|^2 + \frac{\chi}{2M_1}\sum_{m=1}^{M_1}|u^\theta(T,Y_m)-g(Y_m)|^2.
\end{equation}
Before feedback-based refinement, we use the sampling laws of Section~\ref{sec:SGD} with the spatial densities specified below. We approximate the Hamiltonian minimizer by the FB iteration~\eqref{eq:pinn_fb_iteration} and hold the resulting control fixed when differentiating with respect to $\theta$, as in~\eqref{eq:pinn_fb_gradient}.

For all three benchmarks, we set $T=1$ and enforce the terminal condition exactly through the parametrization
\[
	u^\theta(t,x)=g(x)+(1-t)\phi^\theta(t,x),
\]
where $\phi^\theta$ is a fully connected neural network with activation function $\sigma := \tanh$. Under this hard terminal enforcement, the terminal penalty in~\eqref{eq:pinn_training_loss} vanishes and is omitted during training. We train the network using Adam followed by the limited-memory BFGS (L-BFGS) quasi-Newton method~\cite{liu1989lbfgs}. We retain the checkpoint with the lowest loss on a fixed validation set.

For the general test, we draw $J$ independent test points $Z_j^{\mathrm{test}}:=(t_j,x_j)$ from the test distribution for the corresponding benchmark. We define the mean squared error (MSE) and the relative $L^2$-error by
\begin{equation}
	\label{eq:numerical_metrics}
	\begin{aligned}
		\operatorname{MSE}(u^\theta) & := \frac{1}{J}\sum_{j=1}^J |u^\theta(Z_j^{\mathrm{test}})-u(Z_j^{\mathrm{test}})|^2, \\
		E_{L^2,\mathrm{rel}}(u^\theta) & := \left(\frac{\sum_{j=1}^J |u^\theta(Z_j^{\mathrm{test}})-u(Z_j^{\mathrm{test}})|^2}{\sum_{j=1}^J |u(Z_j^{\mathrm{test}})|^2}\right)^{1/2}.
	\end{aligned}
\end{equation}

\subsubsection*{Feedback-based refinement}

The accompanying code also implements a heuristic refinement procedure beyond the theoretical analysis of this paper. We use the feedback control obtained from the trained PINN to generate trajectories of the controlled diffusion. We then train the network on collocation points sampled along these trajectories and repeat the procedure with the updated feedback control.

This procedure focuses training on regions visited by the controlled process. We refer to the checkpoints before and after refinement as the \emph{warm} and \emph{refined} checkpoints, respectively. For the refined checkpoint, we simulate paths $X^\theta$ and $X^\star$ under the approximate and optimal feedback controls with common initial states and Brownian increments. At each evaluation time $t$, we compare $u^\theta(t,X_t^\theta)$ with $u(t,X_t^\star)$. We compute the corresponding mean squared and relative $L^2$ discrepancies as in~\eqref{eq:numerical_metrics}, replacing the evaluations at a common test point by these paired values. The decomposition
\begin{equation*}
	\begin{aligned}
		u^\theta(t,X_t^\theta)-u(t,X_t^\star)
		&=\bigl(u^\theta(t,X_t^\theta)-u(t,X_t^\theta)\bigr)\\
		&\quad+\bigl(u(t,X_t^\theta)-u(t,X_t^\star)\bigr)
	\end{aligned}
\end{equation*}
shows that the paired-path discrepancy reflects both the value-function error and the difference between the two states. Comparing this discrepancy with the general-test error of the warm checkpoint does not isolate the effect of refinement.

The main numerical settings are specified for each benchmark, while further implementation details and training budgets are described in Appendix~\ref{app:numerical_setup}.

\subsection{Bounded drift control with a Cole--Hopf solution}

In the first example, we consider the HJB equation
\[
\partial_t u+\frac12\Delta u+
\min_{a\in[-2,2]^d}
\left\{a\cdot D_xu+\frac{\lambda}{2}|a|^2\right\}=0,
\qquad u(1,x)=g(x),
\]
with terminal cost
\[
g(x)=\frac{\lambda}{k}\sum_{i=1}^d\sin(kx_i),
\qquad \lambda=0.25,\quad k=0.2.
\]
The reference solution is given by
\[
u(t,x)=-\lambda\sum_{i=1}^d
\log\mathbb{E}\left[
\exp\left(-\frac{1}{k}
\sin\left(k(x_i+\sqrt{T-t}Z)\right)\right)
\right],
\qquad Z\sim\mathcal{N}(0,1),
\]
with optimal feedback control $a^\star(t,x)=\Pi_{[-2,2]^d}(-D_xu(t,x)/\lambda)$. For FB splitting, we take
\[
F_{\theta,z}(a)=a\cdot D_xu^\theta(z)+\frac12\operatorname{tr}(D_x^2u^\theta(z)),
\qquad
G_{\theta,z}(a)=\frac{\lambda}{2}|a|^2+\iota_{[-2,2]^d}(a).
\]
We use the product hyperbolic-secant density $\rho(x)=\prod_{i=1}^d(\pi\cosh x_i)^{-1}$ and a neural network with four hidden layers of width $128$. We set $M_0=256$ for Adam and refinement and $M_0=8192$ for L-BFGS. For FB splitting, we use $\ell=20$ and $\gamma=1$.
\begin{figure}[ht]
	\centering
	\includegraphics[width=\linewidth]{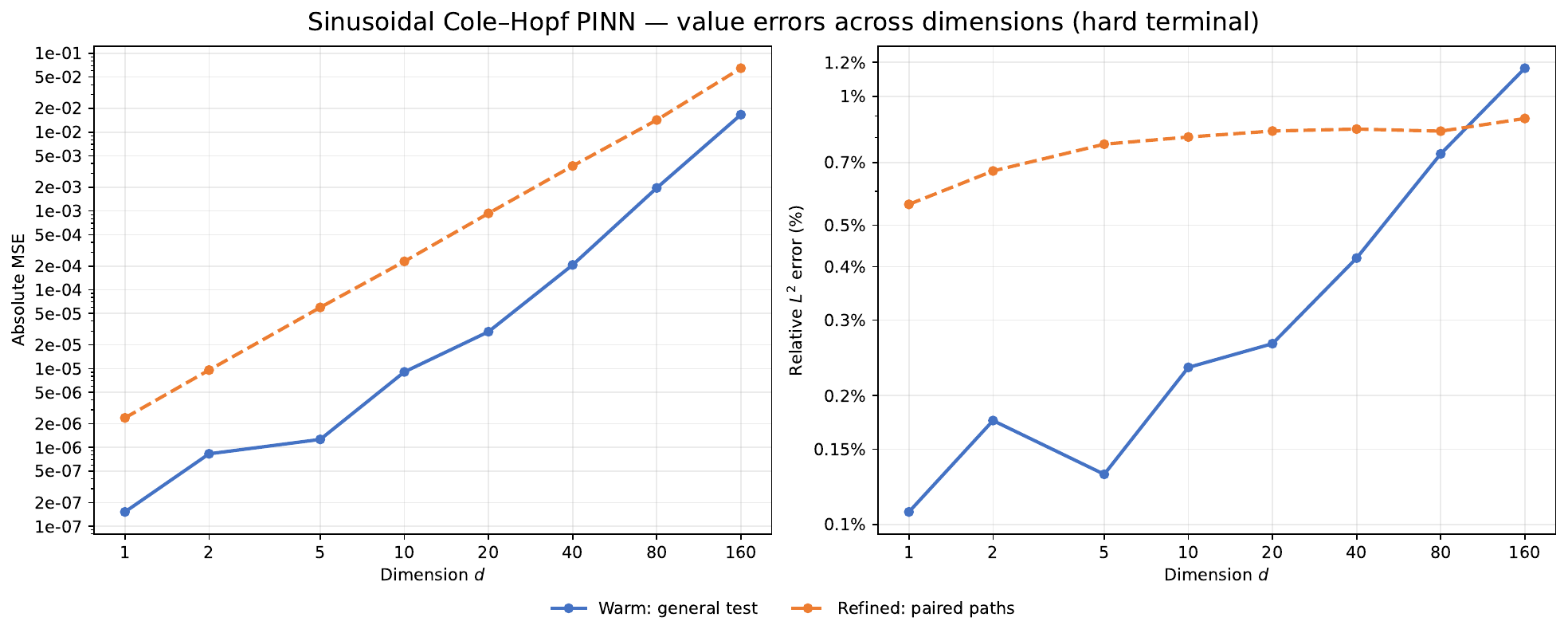}
	\caption{Cole--Hopf results under hard terminal enforcement. Solid lines show general-test errors (for the warm checkpoint) and dashed lines show paired-path discrepancies (for the refined checkpoint). The left and right panels report mean squared errors and relative $L^2$-errors, respectively.}
	\label{fig:cole-hopf-value}
\end{figure}

Figure~\ref{fig:cole-hopf-value} shows that the relative $L^2$-error of the warm checkpoint on the general test increases moderately with the dimension, reaching $1.16\%$ at $d=160$. The relative paired-path discrepancy after refinement remains below $0.9\%$ across all tested dimensions.
\subsubsection{Effect of the number of FB iterations}

For each $d\in\{1,5,10\}$, we train a separate warm PINN
$u^{\theta_\ell}$ for each $\ell\in\{1,\ldots,20\}$,
keeping the training budget fixed within each dimension.
Under hard terminal enforcement,
Corollary~\ref{cor:pinn_stability_fb} yields
\[
\|u^{\theta_\ell}-u\|_{L^2_\rho(Q_T)}
\leq C_{\mathrm{stab}}\left(
\|\mathcal{R}^{\mathrm{FB}}_\ell(u^{\theta_\ell})\|_{L^2_\rho(Q_T)}
+\Delta_\ell(\theta_\ell)\right).
\]
For each dimension, we use the same $8192$ general-test points for all values of $\ell$. Under the sampling law $\rho(x)\,\ud t\,\ud x$ on $Q_T$, the empirical mean squares estimate $\|u^{\theta_\ell}-u\|_{L^2_\rho(Q_T)}^2$, $\|\mathcal R_\ell^{\mathrm{FB}}(u^{\theta_\ell})\|_{L^2_\rho(Q_T)}^2$ and $\Delta_\ell(\theta_\ell)^2$.

\begin{figure}[ht]
    \centering
    \includegraphics[width=\linewidth]{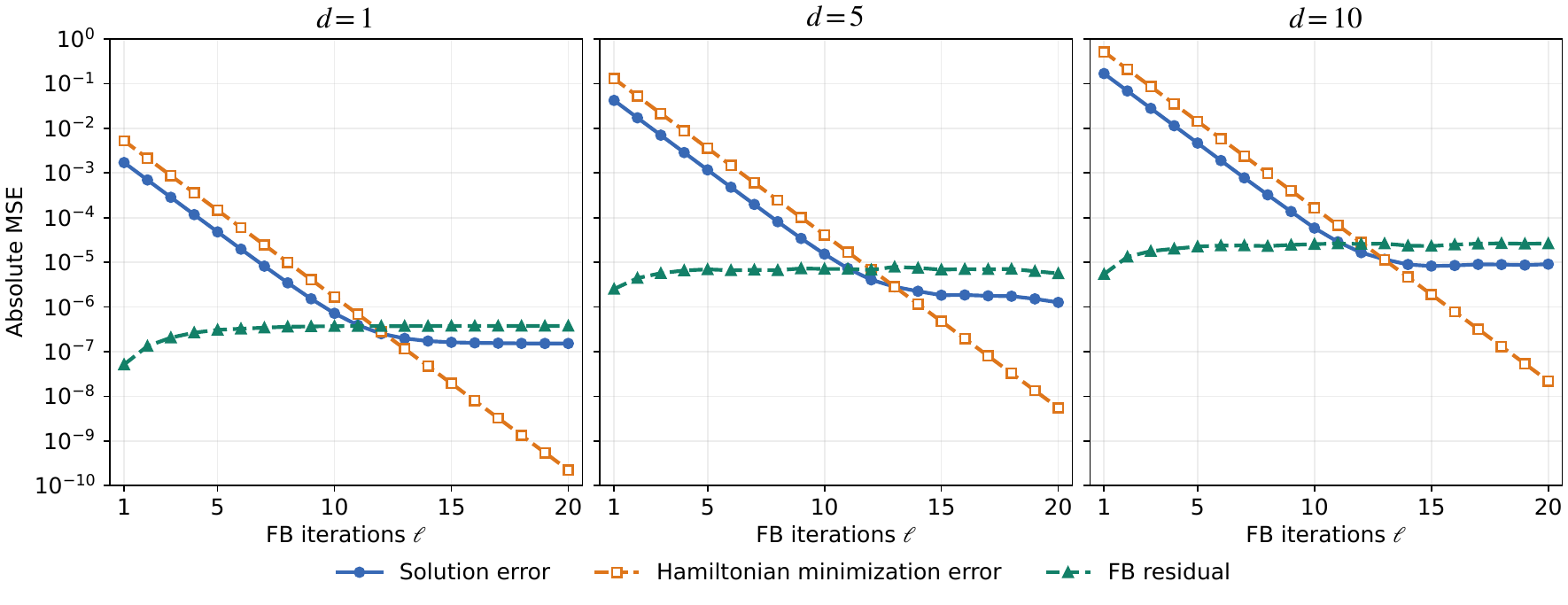}
    \caption{Cole--Hopf results for varying numbers of FB iterations. We report the mean squares of the solution error, the FB residual and the Hamiltonian minimization error.}
    \label{fig:cole-hopf-fb}
\end{figure}

Figure~\ref{fig:cole-hopf-fb} shows that the solution error
initially decreases at approximately the same geometric rate
as the Hamiltonian minimization error, before leveling off
as the FB residual becomes dominant.

\subsubsection{Comparison with finite differences}

We compare the warm PINN with a finite-difference (FD) scheme using implicit Euler time stepping and policy iteration. The FD grid is defined on $[-3,3]^d$, with $n$ interior nodes per coordinate, $N_t$ time steps and exact solution values imposed on the artificial boundary. Both methods are evaluated at the same points, with $t\sim\operatorname{Unif}([0,1])$ and $x\sim\operatorname{Unif}([-2,2]^d)$. Table~\ref{tab:cole-hopf-fd} reports the errors against the exact solution.

\begin{table}[ht]
	\centering
	\small
	\begin{tabular}{rccrrrr}
		\hline
		& & & \multicolumn{2}{c}{MSE} & \multicolumn{2}{c}{Relative $L^2$ (\%)}\\
		$d$ & $n$ & $N_t$ & FD & PINN & FD & PINN\\
		\hline
		1 & 2048 & 400 & $3.48\cdot 10^{-10}$ & $1.15\cdot 10^{-8}$ & 0.007 & 0.038 \\
2 & 256 & 160 & $2.30\cdot 10^{-8}$ & $1.10\cdot 10^{-7}$ & 0.037 & 0.080 \\
5 & 10 & 20 & $3.48\cdot 10^{-5}$ & $1.75\cdot 10^{-7}$ & 0.835 & 0.059 \\
10 & 2 & 20 & $6.65\cdot 10^{-4}$ & $8.02\cdot 10^{-7}$ & 2.329 & 0.081 \\
		\hline
	\end{tabular}
	\vspace{0.2cm}
	\caption{Cole--Hopf comparison between finite differences and the warm PINN.}
	\label{tab:cole-hopf-fd}
	\vspace{-0.5cm}
\end{table}

The FD scheme yields smaller errors for $d\in\{1,2\}$, while the warm PINN is more accurate for $d\in\{5,10\}$ on the grids considered. The FD grids become increasingly coarse as the dimension increases. In particular, for $d=10$, only two interior nodes per coordinate are retained. This illustrates the computational limitations of full tensor grids in higher dimensions.

\subsection{Uniformly elliptic controlled diffusion}

In the second example, we consider the control-dependent diffusion setting of Remark~\ref{rem:admissible_settings}~\ref{case:dependent}, with HJB equation
\[
\partial_tu+
\min_{a\in[-1,1]}
\left\{
\frac12\Sigma^a(t):D_x^2u+\frac12a^2
\right\}=0,
\qquad u(1,x)=g(x).
\]
Let
\[
B=\operatorname{diag}\bigl((-1)^1,\ldots,(-1)^d\bigr),\quad
P=\frac1d\left(I_d+\frac12B\right),\quad
\kappa(t)=\frac14\left(1+\frac12\sin(2\pi t)\right).
\]
The covariance and terminal cost are given by
\[
\Sigma^a(t)=I_d+\kappa(t)aB,\qquad
g(x)=x^\top P x.
\]
The drift vanishes and the diffusion coefficient is $\sigma^a(t)=\sqrt{\Sigma^a(t)}$. Since $1/8\leq\kappa(t)\leq3/8$, we have $\frac58I_d\leq\Sigma^a(t)\leq\frac{11}{8}I_d$ uniformly in $a$. With $c=B:P$, the reference solution and optimal feedback control are
\[
u(t,x)=x^\top P x+(1-t)\operatorname{tr}(P)
-\frac{c^2}{2}\int_t^1\kappa(s)^2\,\ud s,
\qquad a^\star(t)=-\kappa(t)c.
\]
For FB splitting, we take
\[
F_{\theta,z}(a)=\frac12\operatorname{tr}(D_x^2u^\theta(z))
+\frac{\kappa(t)a}{2}B:D_x^2u^\theta(z)+\frac12a^2,
\qquad G_{\theta,z}(a)=\iota_{[-1,1]}(a).
\]
The product hyperbolic-secant density $\rho$ used in the Cole--Hopf experiment has finite fourth moments. We use the same density here and train a neural network with one hidden layer of width $128$ subject to the constraint $\|D_x^3u^\theta\|_\infty\leq M$ with $M=10^4$, as in Remark~\ref{rem:admissible_settings}~\ref{case:dependent}. We set $M_0=256$ for Adam and refinement and $M_0=8192$ for L-BFGS. For FB splitting, we use $\ell=1$ and $\gamma=1$.

\begin{figure}[ht]
	\centering
	\includegraphics[width=\linewidth]{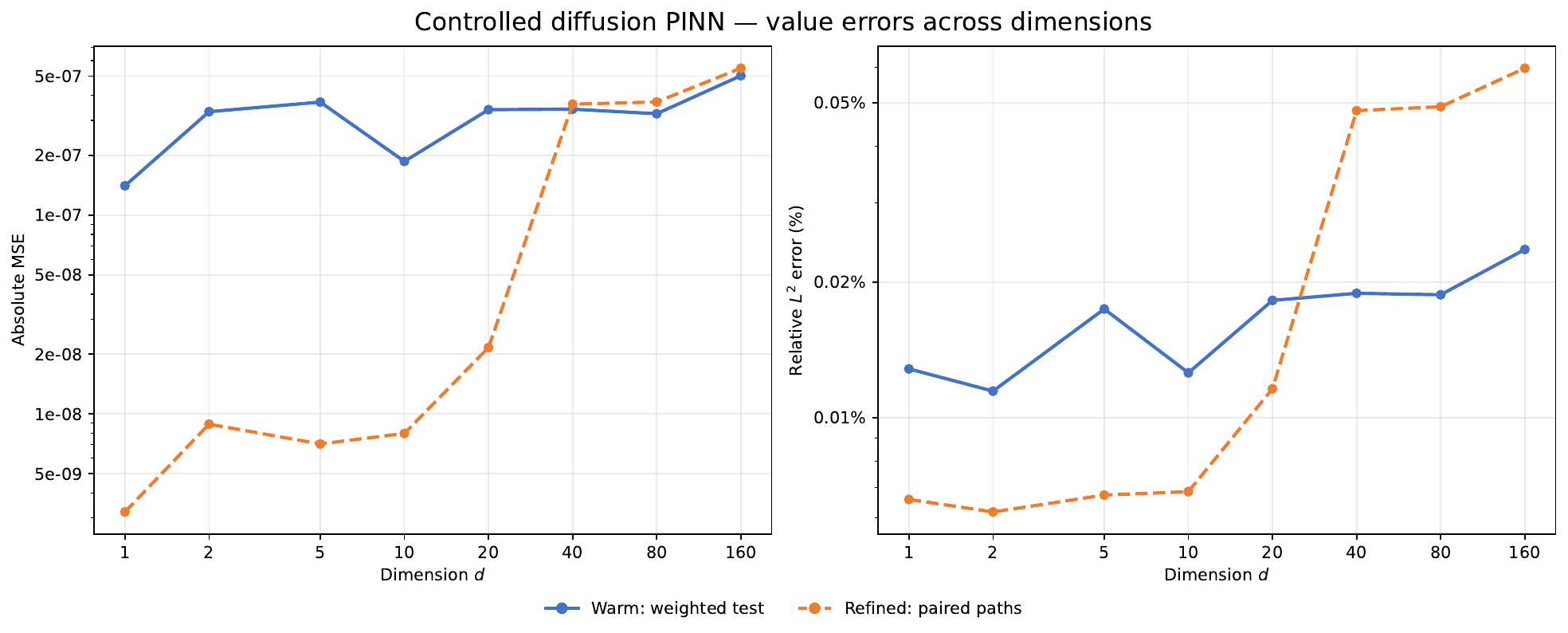}
	\caption{Controlled-diffusion results across dimensions. Solid lines show general-test errors (for the warm checkpoint) and dashed lines show paired-path discrepancies (for the refined checkpoint). The left and right panels report mean squared errors and relative $L^2$-errors, respectively.}
	\label{fig:controlled-diffusion-value}
\end{figure}

Figure~\ref{fig:controlled-diffusion-value} shows that both the general-test errors and the paired-path discrepancies remain small across all tested dimensions up to $d=160$. Since the hard terminal parametrization already captures the entire spatial dependence of the reference solution, the network needs to approximate only a function of time.

\subsection{Black--Scholes--Barenblatt benchmark}

In the third example, we consider the HJB equation
\[
\partial_tu+\frac12\sum_{i=1}^d
\min_{a_i\in[\sigma_{\min}^2,\sigma_{\max}^2]}
a_i x_i^2\,\partial_{x_ix_i}u=0,
\qquad u(1,x)=g(x),
\]
with $\sigma_{\min}=0.1$, $\sigma_{\max}=0.4$ and terminal cost
\[
g(x)=\sum_{i=1}^d x_i^3.
\]
The associated controlled diffusion is given by
\[
\ud X_s^i=X_s^i\sqrt{\alpha_s^i}\,\ud W_s^i,\qquad
\alpha_s^i\in[\sigma_{\min}^2,\sigma_{\max}^2],
\]
with zero drift and running cost. The reference solution and optimal variance control are given by
\[
u(t,x)=\sum_{i=1}^d x_i^3
\exp\bigl(3v^\star(x_i)(1-t)\bigr),\qquad
v^\star(z)=
\begin{cases}
	\sigma_{\min}^2,&z\geq0,\\
	\sigma_{\max}^2,&z<0.
\end{cases}
\]
For $x_i\neq0$, we have $\partial_{x_ix_i}u(t,x)=6x_i\exp(3v^\star(x_i)(1-t))$, whose sign determines the minimizing endpoint. At $x_i=0$, the first and second derivatives with respect to $x_i$ vanish, and every admissible variance is optimal. For FB splitting, we take
\[
F_{\theta,z}(a)=\frac12\sum_{i=1}^d a_i x_i^2\partial_{x_ix_i}u^\theta(z),
\qquad G_{\theta,z}(a)=\iota_{[\sigma_{\min}^2,\sigma_{\max}^2]^d}(a).
\]
The covariance matrix $\Sigma^a(x)=\operatorname{diag}(a_1x_1^2,\ldots,a_dx_d^2)$ is singular whenever at least one coordinate vanishes. Moreover, the inner objective is affine in the control, so the strong convexity assumption used for geometric FB convergence does not hold.

We draw the spatial training points from $\operatorname{Unif}([-3,3]^d)$ before refinement and the spatial test points from $\operatorname{Unif}([-2,2]^d)$. We use a neural network with five hidden layers of width $256$. We set $M_0=512$ for Adam and refinement and $M_0=8192$ for L-BFGS. For FB splitting, we use $\ell=30$ and $\gamma=1$.

\begin{figure}[ht]
	\centering
	\includegraphics[width=\linewidth]{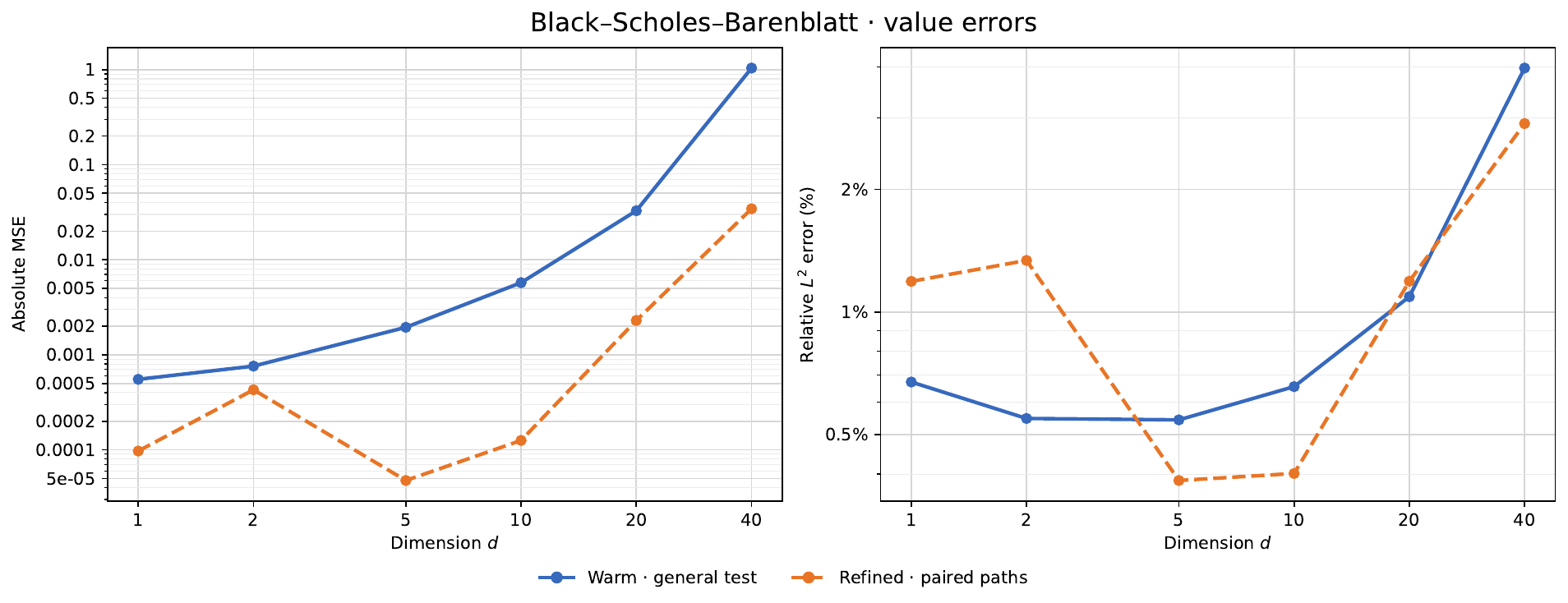}
	\caption{BSB results across dimensions. Solid lines show general-test errors (for the warm checkpoint) and dashed lines show paired-path discrepancies (for the refined checkpoint). The left and right panels report mean squared errors and relative $L^2$-errors, respectively.}
	\label{fig:bsb-box3-value}
\end{figure}

Figure~\ref{fig:bsb-box3-value} illustrates the performance of the method beyond the stability framework of Section~\ref{sec:stab}, since the covariance matrix fails to be uniformly elliptic and the spatial training density vanishes outside $[-3,3]^d$. The reported relative errors and discrepancies remain moderate, with a more pronounced increase at $d=40$.

\appendix

\section{PINN approximation rates}
\label{app:pinn_barron_rate}
	
\begin{proof}[Proof of Corollary~\ref{cor:pinn_barron_rate}]
    We divide the proof into three steps.
    
    \emph{Step 1. Spatial Barron regularity.} Let $(P_t)_{t \geq 0}$ denote the heat semigroup associated with $\frac{1}{2}\overline{\Sigma}:D_x^2$. Since $\overline{\Sigma}$ is positive definite, we have
    \begin{equation*}
        \widehat{P_t v}(\xi) = \exp\left(-\frac{t}{2}\xi^\top \overline{\Sigma}\xi\right)\widehat{v}(\xi).
    \end{equation*}
    Hence, there exists some $C_A > 0$ such that for every $t \in (0,\overline{T}]$ and $v \in \mathcal{B}^{2k+1}(\mathbb{R}^d)$, we have
    \begin{equation}
        \label{eq:pinn_barron_heat}
        \Vert P_t v \Vert_{\mathcal{B}^{2k+2}(\mathbb{R}^d)} \leq C_A(1+t^{-1/2})\Vert v \Vert_{\mathcal{B}^{2k+1}(\mathbb{R}^d)}.
    \end{equation}
    By explicit minimization in~\eqref{eq:barron_hjb}, the HJB equation is equivalent to
    \begin{equation*}
        \partial_t u+\frac{1}{2}\overline{\Sigma}:D_x^2 u+b^\top D_x u+f_0+(D_x u)^\top S D_x u = 0, \qquad u(T) = g.
    \end{equation*}
    Set $E_k := \mathcal{B}^{2k+2}(\mathbb{R}^d)$ and equip $C^0([0,T];E_k)$ with the supremum norm. For $s\geq0$, multiplication is continuous on $\mathcal{B}^s$ and differentiation maps $\mathcal{B}^{s+1}$ continuously into $\mathcal{B}^s$ (see, e.g., \cite[Proposition~3.3]{feng25} with the equivalent weight $(1+|\xi|)^s$). Thus, defining
    \begin{equation*}
        \Phi(v)(t) := P_{T-t}g+\int_t^T P_{r-t}\left(b(r)^\top D_x v(r)+f_0(r)+(D_x v(r))^\top S(r)D_x v(r)\right) \, \ud r,
    \end{equation*}
    and using~\eqref{eq:pinn_barron_heat}, we obtain for $v,w$ in the closed ball of radius $M$ in $C^0([0,T];E_k)$ that
    \begin{equation*}
        \begin{aligned}
            \Vert \Phi(v) \Vert_{C^0([0,T];E_k)} & \leq \Vert g \Vert_{E_k}+C(T+\sqrt{T})(1+M+M^2),\\
            \Vert \Phi(v)-\Phi(w) \Vert_{C^0([0,T];E_k)} & \leq C(T+\sqrt{T})(1+M)\Vert v-w \Vert_{C^0([0,T];E_k)},
        \end{aligned}
    \end{equation*}
    where $C > 0$ depends only on $d$, $\overline{\Sigma}$, $k$ and the corresponding Barron norms of $f_0$, $b$ and $S$ on $[0,\overline{T}]$. Strong continuity of the heat semigroup and the integrable bound in~\eqref{eq:pinn_barron_heat} give continuity in time, including at $T$. Choosing first $M > \Vert g \Vert_{E_k}$ and then $T_{0,k} \in (0,\overline{T}]$ sufficiently small, we obtain a contraction of this ball into itself for any $T \in (0,T_{0,k}]$ (see also \cite[Proposition~4.2 and Equations~(4.7)--(4.12)]{ji26}). By the Banach fixed-point theorem, there exists a mild solution
    \begin{equation}
        \label{eq:pinn_barron_spatial}
        u \in C^0([0,T];\mathcal{B}^{2k+2}(\mathbb{R}^d)).
    \end{equation}
    The semigroup equation gives $\partial_t u \in C^0([0,T];\mathcal{B}^{2k}(\mathbb{R}^d))$. Indeed, the generator acts boundedly from $E_k$ to $\mathcal{B}^{2k}(\mathbb{R}^d)$, and the integrand before application of $P_{r-t}$ is continuous in $\mathcal{B}^{2k+1}(\mathbb{R}^d)$. By~\eqref{eq:pinn_barron_heat}, the $\mathcal B^{2k}$-norm of the generator applied to the integrand after convolution is bounded by $C(1+(r-t)^{-1/2})$. This justifies differentiation of the mild equation. Since these Barron spaces embed continuously into the corresponding spaces of bounded continuously differentiable functions, $u$ is a bounded classical solution.
    
    \emph{Step 2. Space-time Barron regularity.} By the HJB equation, Assumption~\ref{ass:barron_hjb} and the algebra property, repeated differentiation in time yields
    \begin{equation}
        \label{eq:pinn_barron_time}
        \partial_t^j u \in C^0([0,T];\mathcal{B}^{2k+2-2j}(\mathbb{R}^d)), \qquad j \in \lbrace 0,\ldots,k+1 \rbrace.
    \end{equation}
    Indeed, each differentiation in time costs at most two spatial Barron orders. For the last differentiation of the equation, only derivatives of the coefficients up to order $k$ are required. More explicitly, this follows inductively by differentiating the identity for $\partial_t u$ in the progressively weaker Barron spaces and using the continuity of differentiation and multiplication between the respective spaces.
    
    Extend $u$ to a function $U$ on $\mathbb{R}\times\mathbb{R}^d$ with compact temporal support, preserving the regularities in~\eqref{eq:pinn_barron_time}. Such an extension can be constructed by finite linear combinations of rescaled reflections at each endpoint, matching derivatives up to order $k+1$, followed by multiplication by a smooth temporal cutoff. In particular, $U$ belongs to $C_c^{k+1}(\mathbb{R};\mathcal{B}^0(\mathbb{R}^d))$ and $C_c^2(\mathbb{R};\mathcal{B}^{2k-2}(\mathbb{R}^d))$. Integration by parts in the temporal Fourier transform yields
    \begin{equation*}
        \begin{aligned}
            \int_{\mathbb{R}^d} \vert \widehat{U}(\tau,\xi) \vert \, \ud \xi
            & \leq C(1+\vert \tau \vert)^{-k-1},\\
            \int_{\mathbb{R}^d} (1+\vert \xi \vert^{2k-2})\vert \widehat{U}(\tau,\xi) \vert \, \ud \xi
            & \leq C(1+\vert \tau \vert)^{-2},
        \end{aligned}
    \end{equation*}
    for some $C > 0$ independent of $\tau \in \mathbb{R}$. Since $(1+\vert \tau \vert^{k-1})(1+\vert \tau \vert)^{-k-1}$ and $(1+\vert \tau \vert)^{-2}$ are integrable on $\mathbb{R}$, we obtain
    \begin{equation*}
        \Vert u \Vert_{\mathcal{B}^{k-1,2k-2}(Q_T)} \leq \Vert U \Vert_{\mathcal{B}^{k-1,2k-2}(\mathbb{R}^{d+1})} < \infty.
    \end{equation*}
    This proves the asserted anisotropic Barron regularity (see also \cite{choi26}).
    
    \emph{Step 3. Neural network approximation.} To ensure that the quadratic gradient term in the HJB residual belongs to $L_\rho^2(Q_T)$, we work in the space
    \begin{equation*}
        E_\rho := \left\lbrace v \in H_\rho^{1,2}(Q_T): D_x v \in L_\rho^4(Q_T;\mathbb{R}^d) \right\rbrace,
    \end{equation*}
    equipped with the norm $\Vert v \Vert_{E_\rho} := \Vert v \Vert_{H_\rho^{1,2}(Q_T)}+\Vert D_x v \Vert_{L_\rho^4(Q_T)}$. The space $E_\rho$ is a Banach space of type $2$ as it is isomorphic to a closed subspace of the product of a Hilbert space and $L_\rho^4(Q_T;\mathbb{R}^d)$. Thus, Maurey's sampling argument applies to $E_\rho$ (see \cite[Theorem~1]{siegel24}). More precisely, for any Bochner representation $v = \int Z(y)\,\ud \nu(y)$ with $\nu$ a positive measure and $L := \int \Vert Z(y) \Vert_{E_\rho}\,\ud \nu(y) \in (0,\infty)$, sampling according to the probability measure $L^{-1}\Vert Z(y) \Vert_{E_\rho}\,\ud \nu(y)$ and normalizing the atoms gives an $n$-term approximation with error at most $CL/\sqrt{n}$ in $E_\rho$. This follows by symmetrization and the type-$2$ inequality, or directly by combining the Hilbert space second-moment estimate with the fourth-moment estimate in $L_\rho^4$. The case $L=0$ is trivial.
    
    Suppose first that $k=2$ and $\sigma = \cos$. Then, $u \in \mathcal{B}^{1,2}(Q_T)$. For a Fourier atom $(t,x) \mapsto \cos(t\tau+x^\top\xi+\beta)$, the $E_\rho$-norm is bounded by $C(1+\vert \tau \vert+\vert \xi \vert^2)$, uniformly in $\beta \in \mathbb{R}$, as $\int_{\mathbb{R}^d}\rho(x)\,\ud x = 1$. Moreover, the atoms depend continuously on their parameters in $E_\rho$ by dominated convergence. Applying Fourier inversion to a real-valued extension of $u$ and using the preceding sampling argument (see also \cite{barron93,siegel20,siegel24}), we obtain for every $N \in \mathbb{N}$ some $u^{\theta_N} \in \mathcal{NN}^\sigma_{[0,T]\times\mathbb{R}^d}$ with $N$ neurons satisfying
    \begin{equation}
        \label{eq:pinn_proof_rate}
        \Vert u^{\theta_N}-u \Vert_{E_\rho} \leq \frac{C}{\sqrt{N}}\Vert u \Vert_{\mathcal{B}^{1,2}(Q_T)}.
    \end{equation}
    Here and below, we choose real-valued extensions with norm at most twice the restriction norm and absorb this factor into $C$. We treat the zero function separately.
    
    Now, let $k=3$ and $\sigma = \tanh$, so that $u \in \mathcal{B}^{2,4}(Q_T)$. Following the non-periodic Fourier representation in \cite{siegel20}, set $\overline{\sigma}(z) := \tanh(z+1)-\tanh(z-1)$ for $z \in \mathbb{R}$. Since $\overline{\sigma}$ is non-zero and decays exponentially together with all its derivatives, there exists some $a \in \mathbb{R}\setminus\lbrace 0 \rbrace$ such that $\widehat{\overline{\sigma}}(a) \neq 0$. With our Fourier transform convention, a change of variables gives
    \begin{equation}
        \label{eq:pinn_tanh_fourier}
        e^{\mathrm{i}(t\tau+x^\top\xi)} = \frac{1}{\widehat{\overline{\sigma}}(a)}\int_{\mathbb{R}}\overline{\sigma}\left(\frac{t\tau+x^\top\xi}{a}+b\right)e^{-\mathrm{i}ab} \, \ud b.
    \end{equation}
    Choose an extension $U \in \mathcal{B}^{2,4}(\mathbb{R}^{d+1})$ of $u$ and define the ridge functions
    \begin{equation*}
        Z_{\tau,\xi,b}(t,x) := \overline{\sigma}\left(\frac{t\tau+x^\top\xi}{a}+b\right), \qquad (\tau,\xi,b) \in \mathbb{R}\times\mathbb{R}^d\times\mathbb{R}.
    \end{equation*}
    We first estimate their weighted Sobolev norms. By the chain rule and the Cauchy--Schwarz inequality in $b$, we obtain
    \begin{equation*}
        \begin{aligned}
            & \int_{\mathbb{R}} \Vert Z_{\tau,\xi,b} \Vert_{H_\rho^{1,2}(Q_T)} \, \ud b\\
            & \leq C(1 \!+\! \vert \tau \vert \!+\! \vert \xi \vert^2)\left(\int_{Q_T}\int_{\mathbb{R}}(1 \!+\! \vert b \vert)^2\sum_{j=0}^2\left\vert \overline{\sigma}^{(j)}\left(\frac{t\tau \!+\! x^\top\xi}{a}+b\right)\right\vert^2 \ud b\,\frac{\rho(x)}{T} \, \ud x \, \ud t\right)^{1/2}.
        \end{aligned}
    \end{equation*}
    By the change of variables $z := (t\tau+x^\top\xi)/a+b$, the inequality $1+\vert z-y \vert \leq (1+\vert z \vert)(1+\vert y \vert)$ and the exponential decay, the inner integral is bounded by $C(1+\vert t\tau+x^\top\xi \vert)^2$. Thus, the finite second moment of $\rho$ and Young's inequality yield
    \begin{equation}
        \label{eq:pinn_tanh_ridge}
        \int_{\mathbb{R}} \Vert Z_{\tau,\xi,b} \Vert_{H_\rho^{1,2}(Q_T)} \, \ud b \leq C(1+\vert \tau \vert+\vert \xi \vert^2)(1+\vert \tau \vert+\vert \xi \vert) \leq C(1+\vert \tau \vert^2+\vert \xi \vert^4).
    \end{equation}
    To estimate the gradients in $L_\rho^4(Q_T)$, we use H\"older's inequality in $b$ with exponents $4$ and $4/3$ to obtain
    \begin{equation*}
        \begin{aligned}
            & \int_{\mathbb{R}}\Vert D_x Z_{\tau,\xi,b} \Vert_{L_\rho^4(Q_T)} \, \ud b\\
            & \leq C\vert \xi \vert\left(\int_{Q_T}\int_{\mathbb{R}}(1+\vert b \vert)^4\left\vert \overline{\sigma}'\left(\frac{t\tau+x^\top\xi}{a}+b\right)\right\vert^4 \, \ud b\,\frac{\rho(x)}{T} \, \ud x \, \ud t\right)^{1/4}\\
            & \leq C\vert \xi \vert(1+\vert \tau \vert+\vert \xi \vert) \leq C(1+\vert \tau \vert^2+\vert \xi \vert^4),
        \end{aligned}
    \end{equation*}
    where we used the same change of variables, exponential decay and the fourth-moment condition on $\rho$. Combining this estimate with~\eqref{eq:pinn_tanh_ridge}, we have
    \begin{equation*}
        \int_{\mathbb{R}}\Vert Z_{\tau,\xi,b} \Vert_{E_\rho} \, \ud b \leq C(1+\vert \tau \vert^2+\vert \xi \vert^4).
    \end{equation*}
    Moreover, by dominated convergence, the mapping $(\tau,\xi,b) \mapsto Z_{\tau,\xi,b}$ is continuous in $E_\rho$ and hence strongly measurable. Combining Fourier inversion with~\eqref{eq:pinn_tanh_fourier} and taking real parts therefore gives a Bochner representation of $u$ in $E_\rho$, whose integral of the atom norms is bounded by
    \begin{equation*}
        C\int_{\mathbb{R}}\int_{\mathbb{R}^d}(1+\vert \tau \vert^2+\vert \xi \vert^4)\vert \widehat{U}(\tau,\xi) \vert \, \ud \xi \, \ud \tau = C\Vert U \Vert_{\mathcal{B}^{2,4}(\mathbb{R}^{d+1})}.
    \end{equation*}
    Applying the preceding sampling argument yields an $n$-term approximation with activation $\overline{\sigma}$ and error at most $Cn^{-1/2}\Vert U \Vert_{\mathcal{B}^{2,4}(\mathbb{R}^{d+1})}$ in $E_\rho$. Since $\overline{\sigma}$ is the difference of two translates of $\tanh$, this approximation can be represented by a $\tanh$ network with $2n$ neurons. Choosing $n := \lfloor N/2 \rfloor$ for $N \geq 2$, adding a zero-weight neuron if necessary and enlarging $C$ to cover $N=1$ by the zero network, we obtain
    \begin{equation}
        \label{eq:pinn_proof_rate_tanh}
        \Vert u^{\theta_N}-u \Vert_{E_\rho} \leq \frac{C}{\sqrt{N}}\Vert u \Vert_{\mathcal{B}^{2,4}(Q_T)}.
    \end{equation}
    Finally, by~\eqref{eq:pinn_proof_rate} and~\eqref{eq:pinn_proof_rate_tanh}, the gradients of the approximations are uniformly bounded in $L_\rho^4(Q_T)$, independently of $N$. Using symmetry of $S$ and H\"older's inequality, we obtain
    \begin{equation*}
        \begin{aligned}
            & \Vert (D_x u^{\theta_N})^\top S D_x u^{\theta_N}-(D_x u)^\top S D_x u \Vert_{L_\rho^2(Q_T)}\\
            & \leq \Vert S \Vert_\infty\left(\Vert D_x u^{\theta_N} \Vert_{L_\rho^4(Q_T)}+\Vert D_x u \Vert_{L_\rho^4(Q_T)}\right)\Vert D_x u^{\theta_N}-D_x u \Vert_{L_\rho^4(Q_T)}\\
            & \leq C\Vert u^{\theta_N}-u \Vert_{E_\rho},
        \end{aligned}
    \end{equation*}
    where $\Vert S \Vert_\infty := \sup_{(t,x)\in Q_T}\vert S(t,x)\vert_F$. Combining this estimate with the approximation of the linear terms in the HJB residual and the terminal trace estimate established in the proof of Theorem~\ref{thm:continuity}, which is independent of the Hamiltonian, we obtain
    \begin{equation*}
        \begin{aligned}
            & \Vert u^{\theta_N}-u \Vert_{H_\rho^{1,2}(Q_T)}+\Vert \mathcal{R}(u^{\theta_N}) \Vert_{L_\rho^2(Q_T)}+\Vert u^{\theta_N}(T)-g \Vert_{L_\rho^2(\mathbb{R}^d)}\\
            & \leq C\Vert u^{\theta_N}-u \Vert_{E_\rho} \leq \frac{C_T}{\sqrt{N}},
        \end{aligned}
    \end{equation*}
    which completes the proof.
\end{proof}

\section{Controlled diffusion with constrained approximations}
\label{app:controlled_diffusion}

We verify the linearization condition in Remark~\ref{rem:admissible_settings}~\ref{case:dependent} for a control-affine diffusion matrix and quadratic control costs. Let $A \subseteq \mathbb{R}^m$ be non-empty, compact and convex and consider
\begin{equation*}
	\Sigma^a(t) := \Sigma_0(t)+\sum_{j=1}^m a_j \Sigma_j(t), \qquad b^a(t,x) := b_0(t), \qquad f^a(t,x) := f_0(t)+\frac{\mu}{2}\vert a \vert^2,
\end{equation*}
where $\mu > 0$, the symmetric matrix-valued functions $\Sigma_0,\ldots,\Sigma_m$ and the drift $b_0$ are Lipschitz continuous on $[0,T]$, and $f_0$ is continuous. Suppose that $\lambda I_d \leq \Sigma^a(t) \leq \Lambda I_d$ for all $(t,a) \in [0,T] \times A$ and some $\lambda,\Lambda > 0$. We take $\sigma^a(t) := \sqrt{\Sigma^a(t)}$ and the quadratic terminal cost $g(x) := x^\top P_T x+r_T^\top x+s_T$, where $P_T$ is symmetric. Let Assumption~\ref{ass:weighted_stability}~\ref{ass:weighted_stability2} hold and suppose that $\int_{\mathbb{R}^d}(1+\vert x \vert^4)\rho(x) \, \ud x < \infty$.

For $M > 0$, we define the constrained approximation class
\begin{equation*}
	\mathcal{N}_M := \left\lbrace v \in H_\rho^{1,2}(Q_T): D_x^3 v \in L^\infty(Q_T), \, \Vert D_x^3 v \Vert_\infty \leq M \right\rbrace.
\end{equation*}
Then, the value function $u$ is a classical solution of~\eqref{eq:HJB} belonging to $H_\rho^{1,2}(Q_T)$ with $D_x^3 u = 0$, and for every $v \in \mathcal{N}_M$ there exists a linearization between $v$ and $u$ satisfying
\begin{equation}
	\label{eq:controlled_divergence}
	\Vert \operatorname{div}_x \widehat{\Sigma} \Vert_\infty \leq \frac{\sqrt{d}L_B^2}{4\mu} M, \qquad L_B := \sup_{t \in [0,T]} \sup_{\vert a \vert \leq 1} \left\vert \sum_{j=1}^m a_j \Sigma_j(t) \right\vert_F.
\end{equation}
Note that the terminal cost need not be bounded. Nevertheless, the weighted stability estimate of Theorem~\ref{thm:weighted_stability} applies directly since its hypotheses do not require boundedness of $g$.

\begin{proof}[Proof of Remark~\ref{rem:admissible_settings}~\ref{case:dependent}]
	For $t \in [0,T]$, set
	\begin{equation*}
		q(t) := \int_t^T b_0(s) \, \ud s, \qquad k(t) := \min_{a \in A} \left\lbrace P_T:\Sigma^a(t)+\frac{\mu}{2}\vert a \vert^2 \right\rbrace.
	\end{equation*}
	By It\^o's isometry and the zero mean of the stochastic integral, the cost associated with any $\alpha \in \mathcal{A}_t$ is given by
	\begin{equation*}
		J(t,x,\alpha) = g(x+q(t))+\int_t^T f_0(s) \, \ud s+\mathbb{E}\left[\int_t^T \left(P_T:\Sigma^{\alpha_s}(s)+\frac{\mu}{2}\vert \alpha_s \vert^2\right) \, \ud s\right].
	\end{equation*}
	Pointwise minimization (using a measurable deterministic minimizing control) yields
	\begin{equation*}
		u(t,x) = g(x+q(t))+\int_t^T (f_0(s)+k(s)) \, \ud s.
	\end{equation*}
	Since $k$ is continuous, we have $u \in C^{1,2}([0,T]\times\mathbb{R}^d)$, $D_x^2 u = 2P_T$ and $D_x^3 u = 0$. Direct substitution shows that $\mathcal{R}(u) = 0$ and $u(T) = g$. Moreover, the fourth-moment condition on $\rho$ implies $u \in H_\rho^{1,2}(Q_T)$.
	
	For $Q \in \mathbb{S}^d$, define
	\begin{equation*}
		\Phi_t(a,Q) := \frac{1}{2} \Sigma^a(t):Q+\frac{\mu}{2}\vert a \vert^2, \qquad a^\star(t,Q) := \argmin_{a \in A} \Phi_t(a,Q).
	\end{equation*}
	Completing the square and using non-expansiveness of the metric projection $\Pi_A$ onto $A$, we obtain
	\begin{equation*}
		a^\star(t,Q) = \Pi_A\left(-\frac{1}{2\mu}(\Sigma_j(t):Q)_{j=1}^m\right), \qquad \vert a^\star(t,Q)-a^\star(t,\widetilde{Q}) \vert \leq \frac{L_B}{2\mu}\vert Q-\widetilde{Q} \vert_F.
	\end{equation*}
	Moreover, $\vert \Sigma^a(t)-\Sigma^{\widetilde{a}}(t) \vert_F \leq L_B \vert a-\widetilde{a} \vert$. By Danskin's theorem, the map $Q \mapsto \min_{a \in A}\Phi_t(a,Q)$ is continuously differentiable with derivative $\frac{1}{2} \Sigma^{a^\star(t,Q)}(t)$. Thus, for $v \in \mathcal{N}_M$, setting $Q_s := (1-s)D_x^2 u+sD_x^2 v$ for $s \in [0,1]$, the fundamental theorem of calculus yields a measurable linearization with
	\begin{equation*}
		\widehat{b}(t,x) := b_0(t), \qquad \widehat{\Sigma}(t,x) := \int_0^1 \Sigma^{a^\star(t,Q_s(t,x))}(t) \, \ud s.
	\end{equation*}
	In particular, $\lambda I_d \leq \widehat{\Sigma} \leq \Lambda I_d$ a.e.~on $Q_T$. By the preceding Lipschitz estimates, the map $Q \mapsto \Sigma^{a^\star(t,Q)}(t)$ is $L_B^2/(2\mu)$-Lipschitz continuous, uniformly in $t$. Since $D_x Q_s = sD_x^3 v$ in the weak sense, the weak chain rule and differentiation under the integral yield
	\begin{equation*}
		\begin{aligned}
			\Vert \operatorname{div}_x \widehat{\Sigma} \Vert_\infty
			& \leq \sqrt{d}\Vert D_x \widehat{\Sigma} \Vert_\infty \leq \frac{\sqrt{d}L_B^2}{2\mu} \int_0^1 \Vert D_x Q_s \Vert_\infty \, \ud s\\
			& = \frac{\sqrt{d}L_B^2}{4\mu} \Vert D_x^3 v \Vert_\infty \leq \frac{\sqrt{d}L_B^2}{4\mu} M,
		\end{aligned}
	\end{equation*}
	which completes the proof.
\end{proof}

\section{Recovery sequence by mollification}
\label{app:mollification}

\begin{proof}[Proof of Proposition~\ref{prop:mollification}]
	Let $(\epsilon_k)_{k \in \mathbb{N}} \subseteq (0,\infty)$ be a sequence with $\epsilon_k \rightarrow 0$, let $\eta_{\epsilon_k}$ denote standard non-negative mollifiers of unit mass in the respective dimensions and set
	\begin{equation*}
		b^{a,k} := \eta_{\epsilon_k} *_{t,x} b^a, \qquad f^{a,k} := \eta_{\epsilon_k} *_{t,x} f^a, \qquad g^k := \eta_{\epsilon_k} *_x g,
	\end{equation*}
	where we extend the coefficients constantly in time beyond the endpoints of $[0,T]$. By uniform continuity,
	\begin{equation*}
		\delta_b^k := \sup_{a \in A}\Vert b^{a,k}-b^a \Vert_\infty, \qquad \delta_f^k := \sup_{a \in A}\Vert f^{a,k}-f^a \Vert_\infty, \qquad \delta_g^k := \Vert g^k-g \Vert_\infty
	\end{equation*}
	converge to zero as $k \rightarrow \infty$. Moreover, for $B := \sup_{a \in A}\Vert b^a \Vert_\infty$, $F := \sup_{a \in A}\Vert f^a \Vert_\infty$ and $G := \Vert g \Vert_\infty$, we have
	\begin{equation*}
		\Vert b^{a,k} \Vert_\infty \leq B, \qquad \Vert f^{a,k} \Vert_\infty \leq F, \qquad \Vert g^k \Vert_\infty \leq G.
	\end{equation*}
	The mollified drifts also retain the common spatial Lipschitz constant $L_b$ of the original drifts.
	
	Consider the regularized HJB equation
	\begin{equation*}
		\left\lbrace
		\begin{aligned}
			\partial_t u_k + \frac{1}{2}\overline{\Sigma}:D_x^2 u_k + \inf_{a \in A} \left\lbrace b^{a,k}\cdot D_x u_k+f^{a,k}\right\rbrace & = 0,\\
			u_k(T,x) & = g^k(x).
		\end{aligned}
		\right.
	\end{equation*}
	For each $k \in \mathbb{N}$, the regularized coefficients satisfy Assumption~\ref{ass:class_sol}. Hence, by Theorem~\ref{thm:class_sol}, the corresponding value function satisfies $u_k \in C_b^{1,2}([0,T]\times\mathbb{R}^d) \subseteq H_\rho^{1,2}(Q_T)$.
	
	To verify Assumption~\ref{ass:recovery}~\ref{rec:state}, fix $(t,x) \in [0,T]\times\mathbb{R}^d$ and $\alpha \in \mathcal{A}_t$ and let $X^{t,x,\alpha}$ and $X^{t,x,\alpha,k}$ denote the state processes associated with the original and regularized drifts, driven by the same Brownian motion and control. Let $L_\sigma$ be a common spatial Lipschitz constant of the diffusion coefficients with respect to the Frobenius norm. By the Cauchy--Schwarz inequality, Doob's $L^2$-inequality and It\^o's isometry, writing $Y := X^{t,x,\alpha,k}-X^{t,x,\alpha}$, we obtain for $s \in [t,T]$ that
	\begin{equation*}
		\mathbb{E}\left[\sup_{r \in [t,s]}\vert Y_r \vert^2\right] \leq 4T^2(\delta_b^k)^2+(4TL_b^2+8L_\sigma^2)\int_t^s \mathbb{E}\left[\sup_{q \in [t,r]}\vert Y_q \vert^2\right] \, \ud r.
	\end{equation*}
	Thus, Gronwall's inequality yields
	\begin{equation*}
		\mathbb{E}\left[\sup_{s \in [t,T]}\vert Y_s \vert^2\right] \leq C_X(\delta_b^k)^2, \qquad C_X := 4T^2 \exp\left((4TL_b^2+8L_\sigma^2)T\right).
	\end{equation*}
	In particular, this estimate is uniform in $(t,x)$, $\alpha$ and $k$.
	
	Let $\omega_f$ and $\omega_g$ denote uniform spatial moduli of continuity of the running and terminal costs, respectively. By Markov's inequality, $\mathbb{P}(\sup_{s \in [t,T]}\vert Y_s \vert > r) \leq C_X(\delta_b^k)^2/r^2$ for every $r > 0$. Splitting the cost differences according to this event and its complement and taking the infimum over controls, we obtain
	\begin{equation*}
		\Vert u_k-u \Vert_\infty \leq T\delta_f^k+\delta_g^k+T\omega_f(r)+\omega_g(r)+2(TF+G)C_X\frac{(\delta_b^k)^2}{r^2}.
	\end{equation*}
	Letting first $k \rightarrow \infty$ and then $r \rightarrow 0$ yields $\Vert u_k-u \Vert_\infty \rightarrow 0$. Since $\rho$ is a probability density function, it follows that $\Vert u_k-u \Vert_{L^2_\rho(Q_T)} \leq \Vert u_k-u \Vert_\infty \rightarrow 0$.
	
	To verify Assumption~\ref{ass:recovery}~\ref{rec:residual}--\ref{rec:terminal}, let $\mathcal{R}^k$ denote the residual associated with the regularized HJB equation. Since $\mathcal{R}^k(u_k) = 0$ and the diffusion matrix is unchanged, we have
	\begin{equation*}
		\vert \mathcal{R}(u_k) \vert = \vert \mathcal{R}(u_k)-\mathcal{R}^k(u_k) \vert \leq \delta_b^k\vert D_x u_k \vert+\delta_f^k.
	\end{equation*}
	Consequently, we obtain
	\begin{equation*}
		\Vert \mathcal{R}(u_k) \Vert_{L^2_\rho(Q_T)} \leq \delta_b^k \Vert D_x u_k \Vert_{L^2_\rho(Q_T)}+\delta_f^k, \qquad \Vert u_k(T)-g \Vert_{L^2_\rho(\mathbb{R}^d)} \leq \delta_g^k \rightarrow 0.
	\end{equation*}
	It remains to establish a uniform bound on $\Vert D_x u_k \Vert_{L^2_\rho(Q_T)}$. By the stochastic control representation and the uniform coefficient bounds, $\Vert u_k \Vert_\infty \leq M := G+TF$. Moreover, we have
	\begin{equation*}
		\left\vert \inf_{a \in A}\left\lbrace b^{a,k}(t,x)\cdot p+f^{a,k}(t,x) \right\rbrace \right\vert \leq B\vert p \vert+F.
	\end{equation*}
	Setting $D := \Vert \operatorname{div}_x \overline{\Sigma} \Vert_\infty$ and $K := B+\frac{1}{2}D+\frac{1}{2}\Lambda M_\rho$, multiplying the regularized equation by $u_k(t)\rho$ and arguing as in the proof of Theorem~\ref{thm:weighted_stability} yields for a.e.~$t \in (0,T)$ that
	\begin{equation*}
		\begin{aligned}
			\frac{1}{2}\frac{\ud}{\ud t}\Vert u_k(t) \Vert_{L^2_\rho(\mathbb{R}^d)}^2
			& \geq \frac{\lambda}{2}\Vert D_x u_k(t) \Vert_{L^2_\rho(\mathbb{R}^d)}^2-K\Vert u_k(t) \Vert_{L^2_\rho(\mathbb{R}^d)}\Vert D_x u_k(t) \Vert_{L^2_\rho(\mathbb{R}^d)}\\
			& \qquad -F\Vert u_k(t) \Vert_{L^2_\rho(\mathbb{R}^d)}\\
			& \geq \frac{\lambda}{4}\Vert D_x u_k(t) \Vert_{L^2_\rho(\mathbb{R}^d)}^2-\frac{K^2}{\lambda}\Vert u_k(t) \Vert_{L^2_\rho(\mathbb{R}^d)}^2-F\Vert u_k(t) \Vert_{L^2_\rho(\mathbb{R}^d)},
		\end{aligned}
	\end{equation*}
	where the last inequality follows from Young's inequality. Integrating over $[0,T]$ and using $u_k(T) = g^k$ and the uniform bound on $u_k$, we obtain
	\begin{equation*}
		\frac{\lambda T}{4}\Vert D_x u_k \Vert_{L^2_\rho(Q_T)}^2 \leq \frac{1}{2}\Vert g^k \Vert_{L^2_\rho(\mathbb{R}^d)}^2+\frac{K^2}{\lambda}TM^2+FTM \leq \frac{G^2}{2}+\frac{K^2}{\lambda}TM^2+FTM.
	\end{equation*}
	In particular, we have
	\begin{equation*}
		\sup_{k \in \mathbb{N}}\Vert D_x u_k \Vert_{L^2_\rho(Q_T)} \leq C_{\mathrm{grad}} := \frac{2}{\sqrt{\lambda}}\left(\frac{G^2}{2T}+\frac{K^2}{\lambda}M^2+FM\right)^{1/2} < \infty.
	\end{equation*}
	Hence, $\Vert \mathcal{R}(u_k) \Vert_{L^2_\rho(Q_T)} \leq C_{\mathrm{grad}}\delta_b^k+\delta_f^k \rightarrow 0$. Finally, since $\Sigma^a = \overline{\Sigma}$ for all $a \in A$, the linearization between every $z \in H_\rho^{1,2}(Q_T)$ and $u_k$ can be chosen with $\widehat{\Sigma} = \overline{\Sigma}$ and $D$ independent of $z$ and $k$, which completes the proof.
\end{proof}

\section{Additional numerical settings}
\label{app:numerical_setup}

We collect the remaining implementation details and dimension-dependent training budgets for the numerical experiments of Section~\ref{sec:numerical_experiments}. Table~\ref{tab:common-hyperparameters} reports the input transformations, initial learning rates and random seeds.

\begin{table}[ht]
	\centering
	\small
	\setlength{\tabcolsep}{5pt}
	\begin{tabular}{lcccc}
		\hline
		Benchmark & Network input & Adam LR & Refinement LR & Seed\\
		\hline
		Cole--Hopf
		& $(2t-1,x/\pi)$
		& $5\cdot10^{-4}$
		& $2\cdot10^{-4}$
		& $7$\\
		Controlled diffusion
		& $(2t-1,x)$
		& $5\cdot10^{-4}$
		& $2\cdot10^{-4}$
		& $7$\\
		BSB ($d\leq20$)
		& $(2t-1,x/2)$
		& $7\cdot10^{-4}$
		& $5\cdot10^{-5}$
		& $47$\\
		BSB ($d=40$)
		& $(2t-1,x/2)$
		& $2\cdot10^{-3}$
		& $5\cdot10^{-5}$
		& $47$\\
		\hline
	\end{tabular}
	\caption{Input transformations, initial learning rates (LR) and random seeds.}
	\label{tab:common-hyperparameters}
	\vspace{0.2cm}
\end{table}

Adam uses cosine learning rate decay for the Cole--Hopf and controlled-diffusion benchmarks and a constant learning rate for the BSB benchmark. Refinement uses cosine learning rate decay in all experiments.
For all benchmarks, L-BFGS uses a strong Wolfe line search and a learning rate of $0.5$, with a fixed validation set of $4096$ samples. During feedback-based refinement, trajectory pools are generated using $1024$ Euler--Maruyama paths with $40$ time steps and regenerated every $2000$ parameter updates. Parameter gradients are clipped to a maximum norm of $10$.

The dimension-dependent training budgets are reported in Tables~\ref{tab:cole-hopf-budgets}--\ref{tab:bsb-box3-budgets}. Adam and refinement entries denote the number of parameter updates, while L-BFGS entries are the number of cycles times the maximum number of iterations per cycle.

\begin{table}[ht]
	\centering
	\small
	\setlength{\tabcolsep}{4pt}
	\begin{tabular}{rccccc}
		\hline
		$d$ & Adam soft & Adam hard & L-BFGS
		& Refinement soft & Refinement hard\\
		\hline
		$1,2$      & $6000$  & $6000$ & $5\times100$  & $6000$  & $6000$\\
		$5$        & $8000$  & $6000$ & $6\times100$  & $6000$  & $6000$\\
		$10$       & $10000$ & $6000$ & $8\times100$  & $8000$  & $8000$\\
		$20,40,80$ & $10000$ & $8000$ & $10\times100$ & $10000$ & $8000$\\
		$160$      & $10000$ & $6000$ & $10\times100$ & $10000$ & $8000$\\
		\hline
	\end{tabular}
	\vspace{0.2cm}
	\caption{Cole--Hopf training budgets under soft and hard terminal enforcement.}
	\label{tab:cole-hopf-budgets}
\end{table}

\begin{table}[ht]
	\vspace{-0.5cm}
	\centering
	\small
	\begin{tabular}{rccc}
		\hline
		$d$ & Adam & L-BFGS & Refinement\\
		\hline
		$1,2$          & $6000$  & $5\times100$  & $6000$\\
		$5$            & $8000$  & $6\times100$  & $6000$\\
		$10$           & $8000$  & $8\times100$  & $8000$\\
		$20,40,80,160$ & $10000$ & $10\times100$ & $8000$\\
		\hline
	\end{tabular}
	\vspace{0.2cm}
	\caption{Controlled-diffusion training budgets.}
	\label{tab:controlled-diffusion-budgets}
\end{table}

\begin{table}[ht]
	\vspace{-0.5cm}
	\centering
	\small
	\begin{tabular}{rccc}
		\hline
		$d$ & Adam & L-BFGS & Refinement\\
		\hline
		$1,2$ & $6000$  & $5\times100$  & $4000$\\
		$5$   & $6000$  & $6\times100$  & $6000$\\
		$10$  & $6000$  & $8\times100$  & $8000$\\
		$20$  & $8000$  & $10\times100$ & $8000$\\
		$40$  & $14000$ & $10\times100$ & $8000$\\
		\hline
	\end{tabular}
	\vspace{0.2cm}
	\caption{Black--Scholes--Barenblatt training budgets.}
	\label{tab:bsb-box3-budgets}
\end{table}

Further implementation details are available in the accompanying source code.

\bibliographystyle{alpha}
\bibliography{mybib}

@book{fleming06,
    author = {Fleming, Wendell H. and Soner, H. Mete},
    address = {New York},
    booktitle = {Controlled Markov processes and viscosity solutions},
    edition = {2nd},
    publisher = {Springer-Verlag},
    series = {Stochastic modelling and applied probability},
    volume = {25},
    title = {Controlled Markov processes and viscosity solutions},
    year = {2006},
}

@article{hornik91,
	title = {Approximation capabilities of multilayer feedforward networks},
	journal = {Neural Networks},
	volume = {4},
	number = {2},
	pages = {251-257},
	year = {1991},
	author = {Hornik, Kurt}
}

@article{neufeld26,
    author = {Neufeld, Ariel and Schmocker, Philipp},
    title = {Universal approximation results for neural networks with non-polynomial activation function over non-compact domains},
    journal = {Analysis and Applications},
    volume = {24},
    number = {05},
    pages = {1123-1173},
    year = {2026}
}

@article{feng25,
    author = {Ye Feng and Jianfeng Lu},
    title = {Solution Theory of {Hamilton--Jacobi--Bellman} Equations in Spectral {Barron} Spaces},
    journal = {Preprint arXiv:2503.18656},
    year = {2025}
}

@book{evans2010partial,
  author    = {Evans, Lawrence C.},
  title     = {Partial Differential Equations},
  series    = {Graduate Studies in Mathematics},
  volume    = {19},
  edition   = {2nd},
  publisher = {American Mathematical Society},
  year      = {2010}
}

@book{bauschke17,
  author    = {Bauschke, Heinz H. and Combettes, Patrick L.},
  title     = {Convex Analysis and Monotone Operator Theory in Hilbert Spaces},
  edition   = {2nd},
  publisher = {Springer},
  year      = {2017}
}

@inproceedings{jacot18,
  author    = {Jacot, Arthur and Gabriel, Franck and Hongler, Cl{\'e}ment},
  title     = {Neural Tangent Kernel: Convergence and Generalization in Neural Networks},
  booktitle = {Advances in Neural Information Processing Systems},
  volume    = {31},
  year      = {2018},
  pages     = {8571-8580}
}

@article{wang22,
  author  = {Wang, Sifan and Yu, Xinling and Perdikaris, Paris},
  title   = {When and Why {PINN}s Fail to Train: A Neural Tangent Kernel Perspective},
  journal = {Journal of Computational Physics},
  volume  = {449},
  pages   = {110768},
  year    = {2022}
}

@inproceedings{gao23,
  author    = {Gao, Yihang and Gu, Yiqi and Ng, Michael K.},
  title     = {Gradient Descent Finds the Global Optima of Two-Layer Physics-Informed Neural Networks},
  booktitle = {Proceedings of the 40th International Conference on Machine Learning},
  series    = {Proceedings of Machine Learning Research},
  volume    = {202},
  pages     = {10676-10707},
  year      = {2023},
  publisher = {PMLR},
}

@article{mishra23,
  author  = {Mishra, Siddhartha and Molinaro, Roberto},
  title   = {Estimates on the Generalization Error of Physics-Informed Neural Networks for Approximating {PDE}s},
  journal = {IMA Journal of Numerical Analysis},
  volume  = {43},
  number  = {1},
  pages   = {1-43},
  year    = {2023}
}

@book{pham09,
  author    = {Pham, Huy{\^e}n},
  title     = {Continuous-Time Stochastic Control and Optimization with Financial Applications},
  series    = {Stochastic Modelling and Applied Probability},
  volume    = {61},
  publisher = {Springer},
  address   = {Berlin},
  year      = {2009}
}

@book{touzi13,
  author    = {Touzi, Nizar},
  title     = {Optimal Stochastic Control, Stochastic Target Problems, and Backward {SDE}},
  series    = {Fields Institute Monographs},
  volume    = {29},
  publisher = {Springer},
  address   = {New York},
  year      = {2013}
}

@article{sirignano18,
  author  = {Sirignano, Justin and Spiliopoulos, Konstantinos},
  title   = {{DGM}: A deep learning algorithm for solving partial differential equations},
  journal = {Journal of Computational Physics},
  volume  = {375},
  pages   = {1339-1364},
  year    = {2018}
}

@article{e18,
  author  = {E, Weinan and Yu, Bing},
  title   = {The Deep {Ritz} Method: A deep learning-based numerical algorithm for solving variational problems},
  journal = {Communications in Mathematics and Statistics},
  volume  = {6},
  number  = {1},
  pages   = {1-12},
  year    = {2018}
}

@article{raissi19,
  author  = {Raissi, Maziar and Perdikaris, Paris and Karniadakis, George Em},
  title   = {Physics-informed neural networks: A deep learning framework for solving forward and inverse problems involving nonlinear partial differential equations},
  journal = {Journal of Computational Physics},
  volume  = {378},
  pages   = {686-707},
  year    = {2019}
}

@article{hure20,
  author  = {Hur{\'e}, C{\^o}me and Pham, Huy{\^e}n and Warin, Xavier},
  title   = {Deep backward schemes for high-dimensional nonlinear {PDE}s},
  journal = {Mathematics of Computation},
  volume  = {89},
  number  = {324},
  pages   = {1547-1579},
  year    = {2020}
}

@inproceedings{nakamura20,
  author    = {Nakamura-Zimmerer, Tenavi and Gong, Qi and Kang, Wei},
  title     = {A causality-free neural network method for high-dimensional {Hamilton--Jacobi--Bellman} equations},
  booktitle = {Proceedings of the 2020 American Control Conference},
  pages     = {787-793},
  publisher = {IEEE},
  year      = {2020}
}

@article{grohs21,
  author  = {Grohs, Philipp and Herrmann, Lukas},
  title   = {Deep neural network approximation for high-dimensional parabolic {Hamilton--Jacobi--Bellman} equations},
  year    = {2021},
  journal = {Preprint arXiv:2103.05744}
}

@article{nusken21,
  author  = {N{\"u}sken, Nikolas and Richter, Lorenz},
  title   = {Solving high-dimensional {Hamilton--Jacobi--Bellman PDE}s using neural networks: Perspectives from the theory of controlled diffusions and measures on path space},
  journal = {Partial Differential Equations and Applications},
  volume  = {2},
  number  = {4},
  pages   = {48},
  year    = {2021}
}

@article{zhou21,
  author  = {Zhou, Mo and Han, Jiequn and Lu, Jianfeng},
  title   = {Actor-critic method for high dimensional static {Hamilton--Jacobi--Bellman} partial differential equations based on neural networks},
  journal = {SIAM Journal on Scientific Computing},
  volume  = {43},
  number  = {6},
  pages   = {A4043-A4066},
  year    = {2021}
}

@article{blessing26,
  author  = {Blessing, Jonas and Schmocker, Philipp and Sgarabottolo, Alessandro},
  title   = {Neural operators approximate strongly continuous convex monotone semigroups},
  year    = {2026},
  journal = {Preprint arXiv:2609.02727}
}

@article{shin20,
  author  = {Shin, Yeonjong and Darbon, J{\'e}r{\^o}me and Karniadakis, George Em},
  title   = {On the convergence of physics informed neural networks for linear second-order elliptic and parabolic type {PDE}s},
  journal = {Communications in Computational Physics},
  volume  = {28},
  number  = {5},
  pages   = {2042-2074},
  year    = {2020}
}

@article{doumeche25,
  author  = {Doum{\`e}che, Nathan and Biau, G{\'e}rard and Boyer, Claire},
  title   = {On the convergence of {PINN}s},
  journal = {Bernoulli},
  volume  = {31},
  number  = {3},
  pages   = {2127-2151},
  year    = {2025}
}

@article{deryck22kolmogorov,
  author  = {De Ryck, Tim and Mishra, Siddhartha},
  title   = {Error analysis for physics-informed neural networks ({PINN}s) approximating {Kolmogorov PDE}s},
  journal = {Advances in Computational Mathematics},
  volume  = {48},
  pages   = {79},
  year    = {2022}
}

@article{derycklanthaler21,
  author  = {De Ryck, Tim and Lanthaler, Samuel and Mishra, Siddhartha},
  title   = {On the approximation of functions by tanh neural networks},
  journal = {Neural Networks},
  volume  = {143},
  pages   = {732-750},
  year    = {2021}
}

@inproceedings{deryck22generic,
  author    = {De Ryck, Tim and Mishra, Siddhartha},
  title     = {Generic bounds on the approximation error for physics-informed (and) operator learning},
  booktitle = {Advances in Neural Information Processing Systems},
  volume    = {35},
  pages     = {10945-10958},
  year      = {2022}
}

@article{zeinhofer25,
  author  = {Zeinhofer, Marius and Masri, Rami and Mardal, Kent-Andr\'e},
  title   = {A unified framework for the error analysis of physics-informed neural networks},
  journal = {IMA Journal of Numerical Analysis},
  volume  = {45},
  number  = {5},
  pages   = {2988-3025},
  year    = {2025}
}

@article{deryckmishra24,
  author  = {De Ryck, Tim and Mishra, Siddhartha},
  title   = {Numerical analysis of physics-informed neural networks and related models in physics-informed machine learning},
  journal = {Acta Numerica},
  volume  = {33},
  pages   = {633-713},
  year    = {2024}
}

@article{cai25,
  author  = {Cai, Wei and Fang, Shuixin and Zhou, Tao},
  title   = {{SOC-MartNet}: A martingale neural network for the {Hamilton--Jacobi--Bellman} equation without explicit {$\inf_{u\in U} H$} in stochastic optimal controls},
  journal = {SIAM Journal on Scientific Computing},
  volume  = {47},
  number  = {4},
  pages   = {C795-C819},
  year    = {2025}
}

@article{dupret26,
  author  = {Dupret, Jean-Loup and Hainaut, Donatien},
  title   = {Deep learning for high-dimensional continuous-time stochastic optimal control without explicit solution},
  journal = {Operations Research},
  volume  = {74},
  number  = {3},
  pages   = {1241-1262},
  year    = {2026}
}

@article{barron93,
  author  = {Barron, Andrew R.},
  title   = {Universal approximation bounds for superpositions of a sigmoidal function},
  journal = {IEEE Transactions on Information Theory},
  volume  = {39},
  number  = {3},
  pages   = {930-945},
  year    = {1993}
}

@article{siegel20,
  author  = {Siegel, Jonathan W. and Xu, Jinchao},
  title   = {Approximation rates for neural networks with general activation functions},
  journal = {Neural Networks},
  volume  = {128},
  pages   = {313-321},
  year    = {2020}
}

@article{ji26,
  author  = {Ji, Shaolin and Wang, Xianrui},
  title   = {Finite-horizon {Hamilton--Jacobi--Bellman} equations with state-dependent diffusion in spectral {Barron} spaces},
  journal = {Preprint arXiv:2609.00529},
  year    = {2026}
}

@article{choi26,
  author  = {Choi, Jae-Hwan and Lim, Hyojae and Seo, Jinsol and Sim, Young-Jin and Song, Changhoon},
  title   = {Fractional Parabolic Partial Differential Equations in Anisotropic Spectral {Barron} Spaces: Regularity and Neural Approximation},
  journal = {Preprint arXiv:2607.27781},
  year    = {2026}
}

@article{dissanayake94,
  author  = {Dissanayake, M. W. M. G. and Phan-Thien, N.},
  title   = {Neural-network-based approximations for solving partial differential equations},
  journal = {Communications in Numerical Methods in Engineering},
  volume  = {10},
  number  = {3},
  pages   = {195-201},
  year    = {1994}
}

@article{lagaris98,
  author  = {Lagaris, Isaac E. and Likas, Aristidis and Fotiadis, Dimitrios I.},
  title   = {Artificial neural networks for solving ordinary and partial differential equations},
  journal = {IEEE Transactions on Neural Networks},
  volume  = {9},
  number  = {5},
  pages   = {987-1000},
  year    = {1998}
}

@article{kharazmi21,
  author  = {Kharazmi, Ehsan and Zhang, Zhongqiang and Karniadakis, George Em},
  title   = {$hp$-{VPINN}s: Variational physics-informed neural networks with domain decomposition},
  journal = {Computer Methods in Applied Mechanics and Engineering},
  volume  = {374},
  pages   = {113547},
  year    = {2021}
}

@inproceedings{rathore24,
  author    = {Rathore, Pratik and Lei, Weimu and Frangella, Zachary and Lu, Lu and Udell, Madeleine},
  title     = {Challenges in training {PINN}s: A loss landscape perspective},
  booktitle = {Proceedings of the 41st International Conference on Machine Learning},
  series    = {Proceedings of Machine Learning Research},
  volume    = {235},
  pages     = {42159-42191},
  publisher = {PMLR},
  year      = {2024}
}

@article{jiang26,
  author  = {Jiang, Deqing and Sirignano, Justin and Cohen, Samuel N.},
  title   = {Global convergence of deep {Galerkin} and {PINN} methods for solving partial differential equations},
  journal = {SIAM Journal on Financial Mathematics},
  volume  = {17},
  number  = {2},
  pages   = {620-645},
  year    = {2026}
}

@article{ling26,
  author  = {Ling, Leevan and Ma, Shu and Sun, Yizhong},
  title   = {Stable admissible neural classes and convergent physics-informed neural networks},
  journal = {Preprint arXiv:2611.24355},
  year    = {2026}
}

@book{bochev09,
  author    = {Bochev, Pavel B. and Gunzburger, Max D.},
  title     = {Least-Squares Finite Element Methods},
  series    = {Applied Mathematical Sciences},
  volume    = {166},
  publisher = {Springer},
  address   = {New York},
  year      = {2009}
}

@article{siegel23,
    author = {Siegel, Jonathan W. and Hong, Qingguo and Jin, Xianlin and Hao, Wenrui and Xu, Jinchao},
    title = {Greedy training algorithms for neural networks and applications to {PDE}s},
    journal = {Journal of Computational Physics},
    volume = {484},
    pages = {112084},
    year = {2023}
}

@article{wang21gradient,
  author  = {Wang, Sifan and Teng, Yujun and Perdikaris, Paris},
  title   = {Understanding and Mitigating Gradient Flow Pathologies in Physics-Informed Neural Networks},
  journal = {SIAM Journal on Scientific Computing},
  volume  = {43},
  number  = {5},
  pages   = {A3055-A3081},
  year    = {2021}
}

@inproceedings{deryck24precond,
  author    = {De Ryck, Tim and Bonnet, Florent and Mishra, Siddhartha and de B{\'e}zenac, Emmanuel},
  title     = {An Operator Preconditioning Perspective on Training in Physics-Informed Machine Learning},
  booktitle = {International Conference on Learning Representations},
  year      = {2024}
}

@article{gazoulis25,
    author = {Gazoulis, Dimitrios and Gkanis, Ioannis and Makridakis, Charalambos G},
    title = {On the stability and convergence of physics informed neural networks},
    journal = {IMA Journal of Numerical Analysis},
    volume = {46},
    number = {6},
    pages = {2755-2783},
    year = {2026}
}

@article{liu1989lbfgs,
  author  = {Liu, Dong C. and Nocedal, Jorge},
  title   = {On the limited memory {BFGS} method for large scale optimization},
  journal = {Mathematical Programming},
  volume  = {45},
  number  = {1-3},
  pages   = {503-528},
  year    = {1989}
}

@article{lions83,
    author = {Lions, P.-L.},
    title = {Optimal control of diffusion processes and {Hamilton--Jacobi--Bellman} equations. Part 2: Viscosity solutions and uniqueness},
    journal = {Communications in Partial Differential Equations},
    volume = {8},
    number = {11},
    pages = {1229-1276},
    year = {1983}
}

@article{crandall92,
    author = {Crandall, M. G. and Ishii, H. and Lions, P.-L.},
    title = {User's guide to viscosity solutions of second order partial differential equations},
    journal = {Bulletin of the American Mathematical Society},
    volume = {27},
    number = {1},
    pages = {1-67},
    year = {1992}
}

@book{krylov80,
    author = {Krylov, N. V.},
    title = {Controlled Diffusion Processes},
    series = {Applications of Mathematics},
    volume = {14},
    publisher = {Springer},
    address = {New York},
    year = {1980}
}

@article{cohen25,
    title   = {Neural Actor-Critic Methods for {Hamilton--Jacobi--Bellman PDEs}: Asymptotic Analysis and Numerical Studies},
    author  = {Samuel N. Cohen and Jackson Hebner and Deqing Jiang and Justin Sirignano},
    journal = {Preprint arXiv:2507.06428},
    year    = {2025}
}

@article{liu26,
  author  = {Liu, Jun},
  title   = {Verifiable Error Bounds for Physics-Informed Neural Network Solutions of {Lyapunov} and {Hamilton--Jacobi--Bellman} Equations},
  journal = {IEEE Control Systems Letters},
  volume  = {10},
  pages   = {403-408},
  year    = {2026}
}

@article{nakano26,
  author  = {Nakano, Yumiharu},
  title   = {Convergence of Kernel and Neural-Network Methods for {Hamilton--Jacobi--Bellman} Equations on Unbounded Domains},
  journal = {Preprint arXiv:2610.09299},
  year    = {2026}
}

@article{jimenez26,
  author  = {Jimenez, Raul and Tejerina-P{\'e}rez, Pablo and Sarieddine, Leonid and Taranc{\'o}n-{\'A}lvarez, Pedro and Traforetti, Marisol and Sol{\'e}-Vilar{\'o}, Pau and Ignatenko, Oleksii and Tkach, Nazar and Protopapas, Pavlos},
  title   = {Low Residuals, Wrong Value: Learning the Viscosity Solution of {Hamilton--Jacobi--Isaacs} Equations with {PINN}s},
  journal = {Preprint arXiv:2610.27193},
  year    = {2026}
}

@article{kim25,
    author = {Kim, Yeongjong and Kim, Minseok and Kim, Yeoneung and Cho, Namkyeong},
    title = {Physics-Informed Policy Iteration for High-Dimensional {Hamilton--Jacobi--Bellman} Equations: Interior Error Bounds without Boundary Data},
    journal = {Preprint arXiv:2508.01718},
    year = {2025}
}

@article{wang26,
  author  = {Wang, Zihua and Jiao, Xiaopei and Cai, Yunfeng},
  title   = {Physics-Informed Optimal Control by Control-Only Supervision with Error Guarantees on Value and Policy},
  journal = {Preprint arXiv:2611.37139},
  year    = {2026}
}

@book{beck17,
    author    = {Beck, Amir},
    title     = {First-Order Methods in Optimization},
    series    = {MOS-SIAM Series on Optimization},
    volume    = {25},
    publisher = {Society for Industrial and Applied Mathematics},
    address   = {Philadelphia},
    year      = {2017}
}

@article{reisinger24,
    author = {Reisinger, Christoph and Stockinger, Wolfgang and Zhang, Yufei},
    title = {A Fast Iterative {PDE}-Based Algorithm for Feedback Controls of Nonsmooth Mean-Field Control Problems},
    journal = {SIAM Journal on Scientific Computing},
    volume = {46},
    number = {4},
    pages = {A2737-A2773},
    year = {2024}
}

@article{siegel24,
    author = {Siegel, Jonathan W. and Xu, Jinchao},
    title = {Sharp Bounds on the Approximation Rates, Metric Entropy, and {$n$}-Widths of Shallow Neural Networks},
    journal = {Foundations of Computational Mathematics},
    volume = {24},
    number = {2},
    pages = {481-537},
    year = {2024}
}

@article{dalio06,
    author  = {Da Lio, Francesca and Ley, Olivier},
    title   = {Uniqueness results for second-order {Bellman--Isaacs} equations under quadratic growth assumptions and applications},
    journal = {SIAM Journal on Control and Optimization},
    volume  = {45},
    pages   = {74-106},
    year    = {2006}
}

\end{document}